\documentclass[11pt,a4paper]{article}
\usepackage[margin=2.5cm]{geometry}
\usepackage[T1]{fontenc}
\usepackage{placeins}
\usepackage{amsmath,amssymb,booktabs,longtable,array,xcolor,graphicx}
\usepackage[toc,page]{appendix}
\usepackage{tikz}
\usetikzlibrary{calc}
\usepackage[colorlinks,bookmarksopen,bookmarksnumbered,citecolor=red,urlcolor=red,linkcolor=blue]{hyperref}
\usepackage{amsthm}
\theoremstyle{plain}
\newtheorem{lemma}{Lemma}
\newtheorem{proposition}{Proposition}
\theoremstyle{definition}
\newtheorem{definition}{Definition}
\theoremstyle{remark}
\newtheorem{remark}{Remark}
\usepackage{xspace}
\newcommand{\featflow}{{\sc FeatFlow}\xspace}
\newcommand{\eps}{\varepsilon}
\newcommand{\bb}{\mathbf b}
\makeatletter\AtEndDocument{\clearpage\immediate\write\@auxout{\string\newlabel{TrueLastPage}{{}{\the\numexpr\c@page-1\relax}{}{}{}}}}\makeatother

\begin{document}
\title{Algebraic flux correction and jump stabilization on the nonconforming Rannacher--Turek element:
a conforming reconstruction for a bounded field and for the smoothness sensor}
\author{Abderrahim Ouazzi\\[2pt]
\small Institute for Applied Mathematics, LSI\!I\!I, TU Dortmund University\\ Vogelpothsweg 87, D-44227 Dortmund, Germany}
\date{}
\maketitle
\begin{abstract}
We study algebraic flux correction (AFC) and jump stabilization (JMP) on the nonconforming Rannacher--Turek element
$\tilde Q_1$, the stress element of our viscoelastic flow solver. Its smoothness sensor stalls, even for the exact
interpolant, except on uniform square meshes, the only test meshes on which the jump matrix annihilates all
quadratics; and since its basis functions take negative values, AFC bounds the edge means but not the field,
which overshoots by about 10\,\% at unresolved layers on every level. We
repair both with the conforming reconstruction R1, whose vertex values are convex combinations of the edge means:
R1 inherits their bounds and lets the
sensor tend to zero at smooth extrema. We assess AFC + R1 and a hybrid scheme (HYB), AFC with the jump-stabilized
matrix as target, whose bounds the sensor relaxes toward the global ones at smooth extrema.
We prove that, at a converged solution and under a connectivity condition, HYB with monolithic convex limiting keeps
the edge means and R1 within the bounds of the data without a source, and one bound for a load vector of one sign. In
scalar tests and on the DFG benchmark, AFC + R1 loses accuracy at smooth extrema, whereas
HYB keeps the accuracy of JMP on fine meshes and does not blow up in time under a reaction of the wrong sign, though
it grows slowly on the coarsest mesh. Where bounds are required, we recommend HYB; for the log-conformation stress,
positive definite by construction, component-wise JMP remains the natural choice.
\end{abstract}

\section{Introduction}\label{sec:intro}
We are concerned with the transport of bounded quantities on the nonconforming rotated bilinear element $\tilde Q_1$ of
Rannacher and Turek~\cite{RT92}, the velocity element of the \featflow flow solvers~\cite{TB98}, paired with the piecewise constant
pressure $Q_0$. In the solvers of projection type~\cite{Tur99}, every additional transported field is discretized with
$\tilde Q_1$ as well: the temperature, the concentration and, in our viscoelastic solver, the log-conformation stress
(to be reported separately); in the coupled solvers the stress is discretized with $Q_2$~\cite{DHOT10}. In either case
it is stabilized by edge-oriented stabilization (EOFEM)~\cite{OT06,TO07}, the nonconforming counterpart of continuous
interior penalty (CIP)~\cite{BH04,BH06}, which penalizes the jump of the gradient across the interior edges (faces in
3D); we call it JMP. The degrees of freedom of $\tilde Q_1$ are edge means, and its basis functions take negative
values, so that a discrete maximum principle for the degrees of freedom is not one for the field, as is known for
Crouzeix--Raviart~\cite{MZ26} and $P_2$~\cite{HM81} elements; see also~\cite[Section~9.2]{BJK24}. We give the sharp
bound for $\tilde Q_1$ in Subsection~\ref{sec:elem}. M\"oller~\cite{Moe13}, applying
algebraic flux correction (AFC) to nonconforming elements, concludes that AFC on low-order nonconforming elements is
not to be recommended for practical applications. We ask what AFC on $\tilde Q_1$ needs to deliver a bounded
\emph{field}, and how it then compares with the jump stabilization under identical conditions.

Linear stabilizations such as CIP keep near-optimal accuracy for smooth solutions~\cite{BH04,EG13}, but, as Godunov's
theorem requires, their over- and undershoots at unresolved layers stay bounded away from zero under
refinement~\cite{EG13}. AFC~\cite{BJK16,K20,LKSM17} obtains discrete maximum principles from a low-order M-matrix
operator and a nonlinear limiter, at the price of a nonlinear problem and of accuracy at smooth
extrema~\cite{BJK16,BJK17}, which smoothness indicators try to avoid~\cite{HKKTTS20,KS13,LKSM17}; accurate
discretizations respecting the discrete maximum principle are nonlinear~\cite{BJK24}. Of the comparisons of the two
families~\cite{ACFFJLU11,JJ19,JPAK22,JN12,JS08}, Augustin et al.~\cite{ACFFJLU11} found AFC free of over- and
undershoots but smeared, CIP smeared or oscillating depending on its weight, and no favored method. We have not found a
comparison of CIP with both Zalesak's flux-corrected transport (FCT) and monolithic convex limiting (MCL)~\cite{K20} on
the same tests, for a nonconforming element.

Combining a stabilized high-order scheme with a monotone low-order one is an established
idea~\cite{BBK17b,BBK17,EG13,KHV26,KQ20,Naz26}. Our hybrid scheme (HYB) limits the pairwise couplings of the jump
matrix with FCT or MCL, the latter applying to steady problems and implicit time stepping~\cite{K20}, so that it
\emph{is} JMP where nothing is limited (Subsection~\ref{sec:hybmeth}). To keep the limiter away from smooth extrema, we
use the ratio indicator of Guermond and Popov~\cite{GP17,GPT19} (related forms in~\cite{BB17,BBK17,Bur07}) with the
jump matrix as weights, computed once from a lightly stabilized solution; since these weights have both signs, the
maximum-principle results of~\cite{GP17,GPT19} do not apply. The motivation is that of the sensor-steered targets of
Kuzmin and coworkers~\cite{KHV26,KV22,VRK24}: limiting against local bounds clips smooth extrema~\cite{KQ20}, so where
the sensor detects a smooth solution, the local bounds are relaxed toward the global ones, which are
kept~\cite{KQ20}. HYB differs in its target (the linear jump stabilization), its sensor (from the jump matrix, not from
the deviations of weighted essentially non-oscillatory (WENO) reconstructions) and its element. On conforming $Q_1$
the sensor tends to zero at smooth extrema under refinement, but on $\tilde Q_1$ it does not
(Subsection~\ref{sec:stall}).

The repair that we propose is a conforming $Q_1$ field R1 reconstructed from the edge means, whose vertex values are
convex combinations of the means of the edges meeting there, with the mean value coordinates of Floater~\cite{Flo03} at
interior vertices, so that R1 reproduces affine functions there. As convex combinations, they inherit the bounds of the
edge means, so that AFC on the edge means gives a bounded field; as a conforming field, R1 lets the sensor tend to zero
at smooth extrema; and the clip-and-assured-sum correction of Bradley et al.~\cite{BBGTB19} gives it the mass of $u_h$
within the same bounds. The usual vertex average of the element functions~\cite{CBJ02,Osw93} is not a convex
combination of the degrees of freedom, and Mao and Zhang~\cite{MZ26} recover a bounded $P_1$ field for
Crouzeix--Raviart elements as a post-processing; here, in contrast, R1 is the state on which the bound is read and the
sensor acts, in every step. R1 is meant for scalars with a maximum principle; the velocity has none, and in the DFG
benchmark~\cite{ST96} R1 changes nothing. For the stress we keep component-wise JMP: the conformation tensor recovered
from the log-conformation is positive definite by construction~\cite{DHOT10,FK04}, component-wise limiting is frame
dependent (Subsection~\ref{sec:limits}), and bound-preserving tensor schemes~\cite{ABP26,Loh17,Loh19} do not address a
viscoelastic constitutive equation. Its stretching terms act as a reaction of the wrong sign, which removes the
coercivity and the sign conditions of the analysis of AFC~\cite[Equations~(3), (6) and (8), Section~7]{BJK16} and is
not the balanced source of well-balanced MCL~\cite{KKJ24}; Test~D models this in the scalar setting
(Section~\ref{sec:prod}).

This paper is an assessment and a repair, not a new limiter: FCT and MCL are used unchanged~\cite{K20}, with the
relaxed bounds of~\cite{KQ20}. Firstly, we measure the gap between degrees of
freedom and field on $\tilde Q_1$: with edge means in $[0,1]$, $u_h$ over- and undershoots by 8--10\,\% at an
unresolved layer, independently of the level (Subsection~\ref{sec:q1tB}). Secondly, we show that the sensor stalls at
about 0.1 on $\tilde Q_1$, also on the exact interpolant, so that the stall is a property of the space on
our meshes (Remark~\ref{rem:uniform}). Thirdly, we introduce R1 as the state of AFC and of the sensor on $\tilde Q_1$
(Subsections~\ref{sec:r1} and \ref{sec:afcq1t}), and prove that HYB-MCL + R1 + sensor keeps the edge means and the R1
field in the bounds of the data without a source, and one of the bounds for a load vector of one sign
(Proposition~\ref{prop:hyb}). Lastly, we assess the schemes on R1, steady, in time and in a flow
(Sections~\ref{sec:all}, \ref{sec:prod}, \ref{sec:dfg} and \ref{sec:cost}): AFC + R1 is bound-preserving without
further parameters but loses accuracy at smooth extrema, whereas the hybrid has the accuracy of JMP on fine meshes;
under a production term it does not blow up in time but is not bounded, and with the limiter iterated in every implicit
time step it costs tens of times JMP, against 1.3--1.5 times inside the flow solver.

The paper is structured as follows. Section~\ref{sec:methods} introduces the model problem, the schemes and four scalar
tests, from a smooth solution (Test~A) over a layer (Test~B) and a narrow smooth ridge, the model of a stress layer and
a wake (Test~C), to a reaction of the wrong sign, the model of the production terms (Test~D). Section~\ref{sec:q1tR1}
measures the stall of the sensor and introduces R1. Sections~\ref{sec:scalar}--\ref{sec:q1t} present the scalar
results, Sections~\ref{sec:time} and \ref{sec:prod} the stability in time and Test~D, and Section~\ref{sec:dfg} the
DFG benchmark 2D-2, where we check that the stabilization does not damp the physics. Section~\ref{sec:guarantee}
states what is guaranteed, Section~\ref{sec:cost} the performance and the limitations, and Section~\ref{sec:sum}
summarizes; Appendix~\ref{app:levels} lists the per-level data of Tests~A and B.

\section{Methods}\label{sec:methods}
In this section, we introduce the scalar model problem and the tests, the finite element spaces, the schemes that we
compare, the hybrid scheme with the sensor, the nonlinear solver, the measured quantities, and the protocol that
makes the comparison fair.

\subsection{Scalar model problem}
On the channel with a cylinder (channel $2.5\times0.41$, cylinder center $(0.5,0.2)$, radius
$R=0.05$), we solve the convection--diffusion--reaction problem
\begin{equation}\label{eq:cd}
  -\eps\Delta u + \bb\cdot\nabla u - c\,u = f ,
\end{equation}
where $\bb$ is the potential flow past the cylinder, so that $\operatorname{div}\bb=0$ and $\bb\cdot\mathbf n=0$ on the
cylinder. We consider $\eps$ set equal to $10^{-3}$, for which the layers are resolved on the fine levels, and to
$10^{-6}$, for which the problem is convection dominated on every level. The reaction coefficient is $c=0$ except in
Test~D. All tests use
the same meshes, the same velocity $\bb$ and the same matrices; they differ only in the exact solution, the boundary
conditions and $c$.

\subsection{The tests}\label{sec:tests}
\begin{figure}[!htbp]\centering
\input{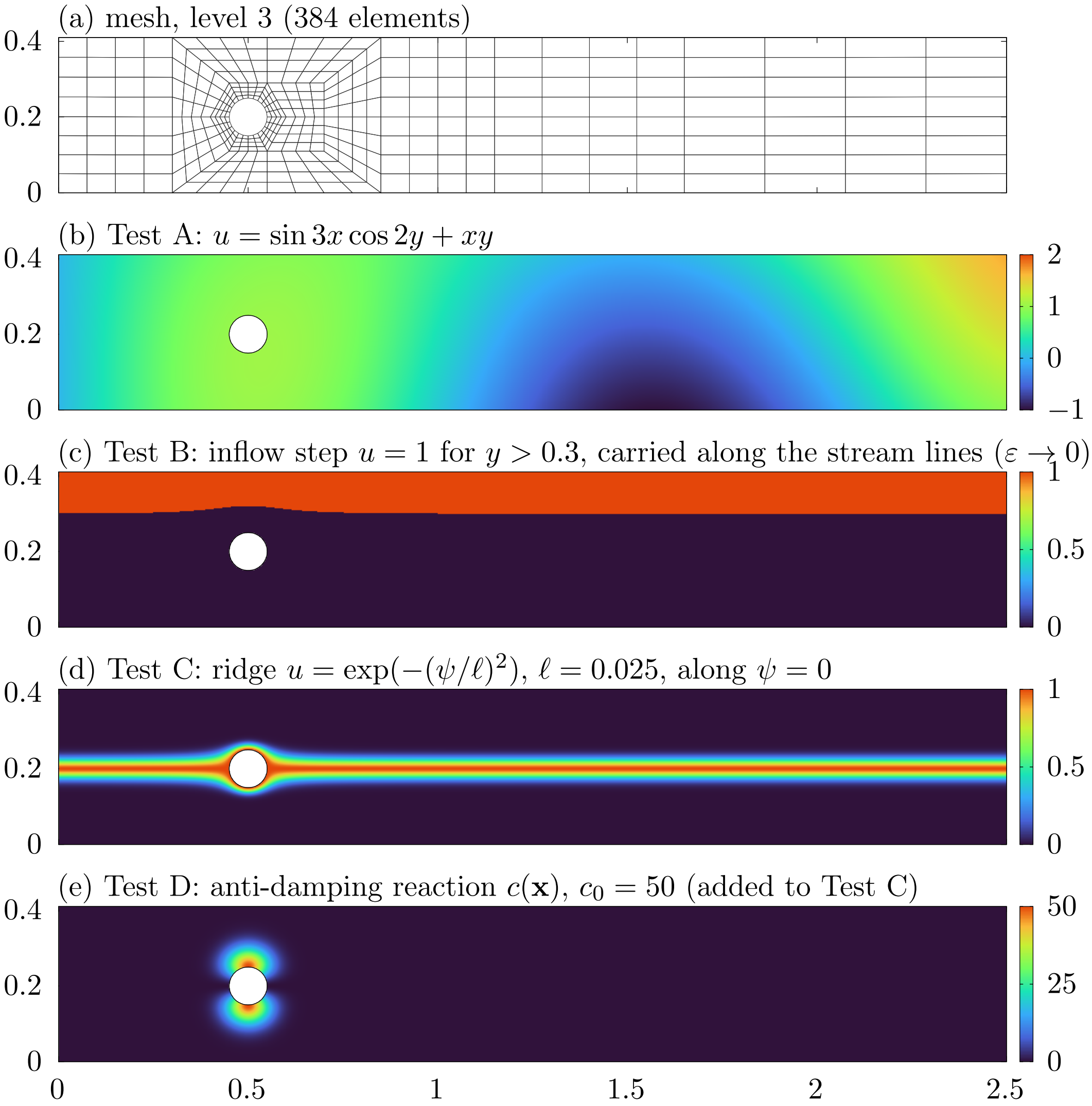}
\caption{{\bf Scalar tests:} mesh and exact data on the channel: (a)~the mesh, level 3; (b)~the smooth solution
of Test~A; (c)~the limit $\eps\to0$ of Test~B, the inflow step carried along the stream lines of $\bb$; (d)~the ridge of
Test~C on the stream line $\psi=0$, also the exact solution of Test~D; (e)~the reaction $c(\mathbf x)$ of Test~D for
$c_0=50$ ($c_0=20$: scaled by $2/5$).}\label{fig:setup}
\end{figure}

Each test asks one question, and a scheme suitable for the extra stress has to pass all of them.
Table~\ref{tab:tests} lists the tests with their exact solutions, the questions and the measured quantities, and
Figure~\ref{fig:setup} shows the mesh and the exact data of the four scalar tests.
\begin{table}[!htbp]\centering\small
\caption{{\bf Tests:} exact solution, question and measured quantities of Tests A--D and of the DFG
benchmark.}\label{tab:tests}
\begin{tabular}{p{0.9cm}>{\raggedright\arraybackslash}p{3.6cm}>{\raggedright\arraybackslash}p{3.4cm}>{\raggedright\arraybackslash}p{4.0cm}}
\toprule
test & exact solution & question & measured\\
\midrule
A & smooth, $\sin 3x\cos 2y+xy$ & accurate on smooth data? & $L^2$, $H^1$ error and rates (best approximation for reference)\\
B & step $u\in\{0,1\}$ at the inflow & over- and undershoots at a sharp layer? & range of $u_h$ (exact $[0,1]$), smearing $W$\\
C & narrow smooth ridge along a stream line & is a smooth peak kept? & $L^2$ error, peak ratio, minimum\\
D & as C, plus an anti-damping reaction $-cu$ & robust where the operator is not coercive? & as C (steady); blow-up or steady state (in time)\\
DFG & Navier--Stokes, cylinder at $\mathrm{Re}=100$ & does the stabilization damp the physics? & $c_{D,\max}$, $c_{L,\max}$, Strouhal number\\
\bottomrule
\end{tabular}
\end{table}

The coarse mesh of Figure~\ref{fig:setup}(a) is refined uniformly, every element being divided into four, so that
one level halves the mesh size, and the curved boundary of the cylinder is followed on every level. We list in
Table~\ref{tab:mesh} the number of elements, of vertices, the degrees of freedom of $Q_1$ and of the R1 field, and of
edges, the degrees of freedom of $\tilde Q_1$, per level.
\begin{table}[!htbp]\centering\small
\caption{{\bf Mesh levels:} channel with a cylinder (Figure~\ref{fig:setup}): number of elements, vertices
(degrees of freedom of $Q_1$ and of the R1 field), edges (degrees of freedom of $\tilde Q_1$) and boundary vertices
per level.}\label{tab:mesh}
\begin{tabular}{rrrrr}
\toprule
level & elements & vertices ($Q_1$, R1) & edges ($\tilde Q_1$) & boundary vertices\\
\midrule
1 & 24 & 35 & 59 & 22\\
2 & 96 & 118 & 214 & 44\\
3 & 384 & 428 & 812 & 88\\
4 & 1536 & 1624 & 3160 & 176\\
5 & 6144 & 6320 & 12464 & 352\\
6 & 24576 & 24928 & 49504 & 704\\
\bottomrule
\end{tabular}

\end{table}

Firstly, Test~A checks the accuracy for the smooth solution
\begin{equation}\label{eq:testA}
  u(x,y)=\sin 3x\cos 2y+xy ,
\end{equation}
with $f$ computed from it and Dirichlet data on the whole boundary. Nothing needs to be limited here, so any loss
against Galerkin and against the $L^2$ projection, the best approximation printed for every level, is a side effect of
the stabilization. At $\eps=10^{-6}$ the Galerkin solution itself is already poor on
coarse meshes (no streamline control), so the best approximation is the reference, not Galerkin.

Secondly, Test~B checks the boundedness and the smearing at a layer. We take $f=0$ and the inflow data
\begin{equation}\label{eq:testB}
  u(0,y)=\begin{cases}1,& y>0.3,\\ 0,& y\le0.3,\end{cases}
\end{equation}
with Dirichlet conditions at the inflow $x=0$ only and natural boundary conditions elsewhere, including the cylinder.
The exact solution satisfies the maximum principle, $0\le u\le1$. For $\eps=10^{-3}$ it is a layer of width
$\sim\sqrt{\eps x}$ that the fine levels resolve, and for $\eps=10^{-6}$ a step that no mesh resolves. We report the
range of $u_h$ at the cubature points (anything outside $[0,1]$ is an over- or undershoot), the range of the degrees of
freedom (edge means), which is what AFC bounds, and the smearing
\begin{equation}\label{eq:W}
  W=\int_\Omega 4v(1-v)\,dx,\qquad v=\min(1,\max(0,u_h)),
\end{equation}
that is, the area of the transition zone, weighted so that $v=\tfrac12$ counts fully. A sharp step gives $W\to0$; for
$\eps=10^{-3}$ the exact layer gives $W\approx0.267$ (the Galerkin value on level 5). Smaller $W$ is better only as
long as the range stays in $[0,1]$.

Thirdly, Test~C checks whether a smooth peak is kept, as a scalar model of the stress layer and the wake. The
manufactured solution is a ridge of height 1 along the stream line $\psi=0$,
\begin{equation}\label{eq:ridge}
  u=\Phi(\psi)=\exp\bigl(-(\psi/\ell)^2\bigr),\qquad \ell=0.025,
\end{equation}
where $\psi$ is the stream function of the potential flow $\bb$. The line $\psi=0$ is the upstream center line, the
cylinder surface and the wake center line, so the ridge is the scalar analogue of the stress boundary layer on the
cylinder and of the stress wake. Since $\bb\cdot\nabla\psi=0$, we have $\bb\cdot\nabla u=0$ and
\begin{equation}\label{eq:ridgef}
  f=-\eps\, \Phi''(\psi)\,|\bb|^2
\end{equation}
exactly, for every $\eps$, with Dirichlet data on the whole boundary (the edge means of the exact solution). The ridge is smooth but narrow (on level 3 it
spans about two elements), and it is a local maximum transverse to the flow. Hence, a limiter that only checks for
local extrema cuts it although nothing overshoots. Besides the $L^2$ error, we report $\min u_h$ (exact $\ge0$) and the
\emph{peak ratio}
\begin{equation}\label{eq:peak}
  \frac{\max_{x\ge1}u_h}{\max u}
\end{equation}
over the cubature points in the wake $x\ge1$; its exact value is 1, a value below 1 means that the peak is cut, and a
value above 1 an overshoot.

Lastly, Test~D adds anti-damping to Test~C through the reaction coefficient
\begin{equation}\label{eq:reac}
  c(\mathbf x)=c_0\exp\bigl(-((r-R)/\delta)^2\bigr)\sin^2\varphi,\qquad \delta=0.05,\quad c_0\in\{20,50\},
\end{equation}
where $r,\varphi$ are polar coordinates about the cylinder center, and $f$ is changed by $-c\,u$ so that the exact
solution is still the ridge \eqref{eq:ridge}. The term mimics the stretching term of the upper-convected derivative,
which acts like a negative reaction on the cylinder surface and in the gap. With $c_0>0$ the problem is not coercive in
the usual sense, since
\begin{equation}\label{eq:indef}
  a(u,u)=\eps|u|_1^2-(c\,u,u)
\end{equation}
is indefinite for our $\eps$. It stays well posed, because the reaction acts in a bounded band that the flow leaves:
along every stream line the amplification is bounded by $\exp\bigl(\int c\,dt\bigr)$, and this integral stays finite
also on the stream line $\psi=0$ through the two stagnation points on the cylinder, since $c\propto\sin^2\varphi$ vanishes
there. (The usual route to a weighted norm, a weight $e^{-\kappa\chi}$ with $\bb\cdot\nabla\chi\ge1$ everywhere, is not
available, since $\bb$ vanishes at the stagnation points.) This is the setting of
Burman's analysis of stabilized methods for transport without coercivity~\cite{Bur14}. Without the condition
$\inf(\varrho-\tfrac12\nabla\cdot\bb)>0$ on his reaction coefficient $\varrho$ ($\varrho=-c$ here) and with exponentially weighted test functions, he proves existence and
optimal convergence for Galerkin least-squares (GLS), CIP and discontinuous Galerkin (DG) methods under a problem-dependent condition on the mesh size, and notes that no such
result, ``even suboptimal'', is available for the standard Galerkin method. The weight is
$\eta=(1+\|2\varrho-\nabla\cdot\bb\|_{L^\infty})\eta_0$ and the stability constant $\tfrac12\inf e^{-\eta}$, so the mesh
condition tightens exponentially with the strength of the anti-damping. His CIP term reads
\begin{equation}\label{eq:burcip}
  \sum_F\gamma\,h_F^2\,\|\bb_h\cdot\mathbf n_F\|_{L^\infty(F)}\int_F[\nabla u_h]\cdot[\nabla w_h]\,ds ,
\end{equation}
ours is the same without the factor $\|\bb\cdot\mathbf n\|$ (JMP, Subsection~\ref{sec:schemes}). The AFC theory~\cite{BJK16} uses the unweighted form, so Test~D with $c_0>0$ is outside it: a discrete scheme inherits the weighted
stability only once the mesh resolves the reaction region, and a stabilization that is fine for $c=0$ can fail on
coarse meshes. We measure as in Test~C. \emph{We therefore separate the tests}: Tests A, B and C, the last also in time,
are coercive and carry the comparison; the bound guarantee is tested in Test~B, whose source
vanishes, while in Tests A and C the source changes sign and the range is an observation
(Section~\ref{sec:guarantee}), and Test~D with $c_0>0$ is reported on its
own (Section~\ref{sec:prod}), as robustness and behavior under refinement, not as a test of bounds.

In time, Test~D marches the same operator from $u=0$ (with the Dirichlet values),
\begin{equation}\label{eq:td}
  M\dot u + S u = f,\qquad S=\eps A+K+\gamma J-R,
\end{equation}
where $M$ is the consistent mass matrix, $R$ the reaction matrix of $c$, and $\gamma=0$ for Galerkin. The time scheme
is the fractional-step $\theta$-scheme of the viscoelastic solver, with $\theta=1-\tfrac{\sqrt2}{2}$, the substeps
$\theta k$, $(1-2\theta)k$, $\theta k$ and $\alpha=\tfrac{1-2\theta}{1-\theta}$, so that all substeps use the same
matrix $M+\alpha\theta kS$; implicit Euler is used for comparison. A run ends when
$\max|u|>10^6$ (\emph{blow-up}; we report the time and the growth rate of $\log\max|u|$ over the last time unit), when
$\max|\dot u|<10^{-8}$ (\emph{steady}; then the errors are those of the steady scheme), or at $t=30$ ($t=50$ for the
limited hybrid, Subsection~\ref{sec:tdh}). The question is not accuracy but growing modes: the
steady test only asks whether $S$ is invertible, the time-dependent one whether all eigenvalues of $M^{-1}S$ have
positive real part. Consequently, a growth time converging in $k$ is a property of the spatial operator, not of the
time step.

Finally, the DFG benchmark 2D-2 is the Navier--Stokes flow around a cylinder at $\mathrm{Re}=100$ on the benchmark mesh, with
vortex shedding (Section~\ref{sec:dfg}). Too much diffusion damps the shedding: the lift amplitude
drops or the flow becomes steady. The reference values are taken from~\cite{ST96}.

\subsection{Elements}\label{sec:elem}
The main element is $\tilde Q_1$, the nonconforming
rotated bilinear element of Rannacher and Turek~\cite{RT92}, which is the element of the
stress in our viscoelastic solver. It has one degree of freedom per edge, the integral mean over the edge, in the
nonparametric version as in our flow solvers; the local space is
\begin{equation}\label{eq:q1tspace}
  \tilde Q_1(T)=\operatorname{span}\{1,x,y,x^2-y^2\}
\end{equation}
in element-adapted coordinates, and only the edge means are continuous across edges. The conforming bilinear element
$Q_1$, with a nonnegative basis so that the degrees of freedom bound the function, is used in the sensor
measurements, in the solid body rotation, and as the conforming reconstruction on which the sensor is
evaluated for $\tilde Q_1$ (Subsection~\ref{sec:r1}).

Two properties of $\tilde Q_1$ matter below. On the one hand, its basis functions take negative values, so bounds on the
degrees of freedom do \emph{not} bound $u_h$. For Crouzeix--Raviart elements the sharp bound in terms of the smallest
and the largest degree of freedom reads~\cite{MZ26}
\begin{equation}\label{eq:crbound}
  2u_{\min}-u_{\max}\;\le\;u_h\;\le\;2u_{\max}-u_{\min},
\end{equation}
and for $\tilde Q_1$ on a parallelogram the corner values \eqref{eq:corner} give the analogous sharp bound
\begin{equation}\label{eq:q1tbound}
  \tfrac32u_{\min}-\tfrac12u_{\max}\;\le\;u_h\;\le\;\tfrac32u_{\max}-\tfrac12u_{\min},
\end{equation}
attained at a corner whose two edges carry $u_{\max}$ and the other two $u_{\min}$. The bounded low-order scheme keeps the coefficients in $[0,1]$ in Test~B,
but $u_h$ ranges over $[-0.10,1.10]$ on level 2, at the inflow, where the layer is a jump narrower than one element
(Section~\ref{sec:guarantee}); this holds for every AFC on $\tilde Q_1$, including the FCT of the flow solver. On the
other hand, since $u_h$ is discontinuous, the elementwise convection form is not energy-neutral: for
$\operatorname{div}\bb=0$,
\begin{equation}\label{eq:energy}
  \sum_T\int_T(\bb\cdot\nabla u_h)\,u_h\,dx=\tfrac12\int_{\partial\Omega}(\bb\cdot\mathbf n)u_h^2\,ds
  +\tfrac12\sum_E\int_E(\bb\cdot\mathbf n_E)[u_h^2]\,ds ,
\end{equation}
and the interior edge terms have either sign. For continuous elements only the boundary term remains, which damps at
the outflow.

\subsection{Schemes}\label{sec:schemes}
Let $A$ be the stiffness, $K$ the convection and $R$ the reaction matrix. Then
\begin{equation}\label{eq:gal}
  G=\eps A+K-R
\end{equation}
is the Galerkin matrix, with $R=0$ except in Test~D, and the Galerkin scheme (GAL) solves $Gu=f$.

The jump scheme JMP is the edge-oriented stabilization EOFEM~\cite{OT06,TO07}, the form used in \featflow for
nonconforming and conforming elements of the gradient-jump stabilization of~\cite{BH04}. It solves $(G+\gamma J)u=f$ with the jump weight $\gamma$ and
\begin{equation}\label{eq:jump}
  J_{ij}=\sum_{E}h_E^2\int_E[\nabla\varphi_j]\cdot[\nabla\varphi_i]\,ds
\end{equation}
over the interior edges $E$ (faces in 3D), where $h_E$ is the edge length and $[\cdot]$ the jump across $E$; it is linear and needs
one solve. It penalizes the jumps of the gradient across edges, which vanish for the exact solution, so the scheme is
consistent. The jump term of the \featflow codes assembles
$2h_E^2\int_E[\nabla u]\cdot[\nabla v]\,ds$, so that their jump parameter equals $\gamma/2$; its default value
$10^{-2}$ corresponds to $\gamma=2\cdot10^{-2}$ here.

The low-order scheme LOW is discrete upwinding, $Lu=f$ with $L=G-D$ and
\begin{equation}\label{eq:low}
  d_{ij}=\max(0,g_{ij},g_{ji})\quad(i\ne j),\qquad d_{ii}=-\sum_{j\ne i}d_{ij}.
\end{equation}
The matrix $L$ has no positive off-diagonal entries and the row sums of $G$, which vanish for $c=0$ outside the
Dirichlet rows. Provided every node is linked to a Dirichlet node by a chain of nonzero off-diagonal entries, $L$ is
weakly chained diagonally dominant, hence a nonsingular M-matrix, and it satisfies a discrete maximum principle: the degrees of freedom stay within the bounds of the data on every mesh and for every
$\eps$. It is first order and very diffusive (Test~B, $\tilde Q_1$, level 6, $\eps=10^{-6}$: $W=0.30$, JMP $0.056$).
Hence, LOW is not a competitor; it is the safe end of every limited scheme.

Algebraic flux correction (AFC) writes the difference between a high-order \emph{target} and LOW as fluxes between pairs
of nodes,
\begin{equation}\label{eq:afc}
  Lu=f+\sum_{j}\alpha_{ij}f_{ij},\qquad f_{ij}=d_{ij}(u_i-u_j)=-f_{ji},
\end{equation}
and a limiter chooses $\alpha_{ij}=\alpha_{ji}\in[0,1]$: $\alpha\equiv1$ gives the target, and $\alpha\equiv0$ gives LOW.
The target is Galerkin for AFC and the jump scheme for the hybrid HYB (Subsection~\ref{sec:hybmeth}). We use two limiters.
The first one is Zalesak's FCT. With the local bounds $u_i^{\max},u_i^{\min}$ over the stencil of $i$, it sets
\begin{equation}\label{eq:fct}
  \begin{gathered}
  P_i^+=\sum_j\max\{0,f_{ij}\},\quad P_i^-=\sum_j\min\{0,f_{ij}\},\qquad Q_i^\pm=c_Q\Bigl(\sum_{j\ne i} d_{ij}\Bigr)(u_i^{\max/\min}-u_i),\\
  R_i^\pm=\min\{1,Q_i^\pm/P_i^\pm\},\qquad
  \alpha_{ij}=\begin{cases}\min\{R_i^+,R_j^-\},& f_{ij}>0,\\ \min\{R_i^-,R_j^+\},& f_{ij}\le0,\end{cases}
  \end{gathered}
\end{equation}
with $c_Q=1$. The second one is monolithic convex limiting (MCL)~\cite[Equations~(45)--(47)]{K20}. Its low-order operator uses
$\hat d_{ij}=\max(|g_{ij}|,|g_{ji}|)\ge d_{ij}$, so that every \emph{bar state}
\begin{equation}\label{eq:bar}
  \bar u_{ij}=\tfrac12(u_i+u_j)-\frac{g_{ij}(u_j-u_i)}{2\hat d_{ij}}
\end{equation}
is a convex combination of $u_i$ and $u_j$. Each flux is clipped so that the bar state with the flux added stays within
the local bounds,
\begin{equation}\label{eq:mcl}
  f^*_{ij}=\begin{cases}\min\{f_{ij},\,2\hat d_{ij}u_i^{\max}-q_{ij},\,q_{ji}-2\hat d_{ij}u_j^{\min}\},& f_{ij}>0,\\
  \max\{f_{ij},\,2\hat d_{ij}u_i^{\min}-q_{ij},\,q_{ji}-2\hat d_{ij}u_j^{\max}\},& f_{ij}\le0,\end{cases}
  \qquad q_{ij}=2\hat d_{ij}\bar u_{ij}.
\end{equation}
In contrast to FCT, the bounds act on every flux separately, not through nodal factors. MCL is the limiter in current
use for continuous finite elements, hence the fair opponent for JMP; its low-order operator is more diffusive than
LOW. In both cases the limited fluxes depend on $u$, so AFC is a nonlinear scheme.

We name the limited schemes as follows, and Table~\ref{tab:schemes} lists all of them. AFC-FCT is AFC with Zalesak's FCT limiter and AFC-MCL AFC with monolithic convex
limiting, both with the Galerkin target; HYB-FCT and HYB-MCL are the same with the jump target (the hybrid,
Subsection~\ref{sec:hybmeth}); ``+ sensor'' adds the sensor. On $\tilde Q_1$ every limited scheme carries ``+ R1'': the
conforming reconstruction R1 is its bounded field (Subsection~\ref{sec:afcq1t}), and the sensor is evaluated on it
(Subsection~\ref{sec:r1}). On $\tilde Q_1$
the limiters are used as described in Subsection~\ref{sec:afcq1t}, and AFC alone means the family. AFC and JMP with shock capturing (JSC) are used in their
original form (AFC on $\tilde Q_1$ as AFC + R1), and the sensor is part of the hybrid only. The AFC of the flow solver is AFC-FCT or AFC-MCL,
applied to each velocity component. The hybrid HYB, JSC and the sensor are introduced in
Subsection~\ref{sec:hybmeth}. All linear systems are solved with the same banded direct solver.
\begin{table}[!htbp]\centering\small
\caption{{\bf The schemes:} target ($\alpha=1$ in \eqref{eq:afc}), low-order operator, limiter and bounds (local:
over the stencil of a node; global: relaxed toward the bounds of the data where the sensor \eqref{eq:theta} on the R1
field of $u_S$ detects a smooth solution, without the global ones in the DFG and rotated-frame runs,
Subsection~\ref{sec:limits}). JSC is solved by Picard iteration, the limited schemes as in Subsection~\ref{sec:nlsolve};
on $\tilde Q_1$ they carry ``+ R1'' (Subsection~\ref{sec:afcq1t}).}\label{tab:schemes}
\setlength{\tabcolsep}{4pt}
\begin{tabular}{@{}lllll@{}}
\toprule
scheme & target & low-order operator & limiter & bounds\\
\midrule
GAL \eqref{eq:gal} & $G$ & -- & -- & none\\
JMP \eqref{eq:jump} & $G+\gamma J$ & -- & -- & none\\
JSC \eqref{eq:jsc} & $G+\gamma J$ + shock capt. & -- & indicator $\xi$ & none\\
LOW \eqref{eq:low} & -- & $L=G-D$ & -- & data\\
\midrule
AFC-FCT + R1 & $G$ & $L$ & FCT \eqref{eq:fct} & local\\
AFC-MCL + R1 & $G$ & $G-\hat D$ & MCL \eqref{eq:mcl} & local\\
HYB-FCT + R1 & $G_J$ \eqref{eq:gj} & $L$ + diffusive part of $\gamma J$ & FCT & local\\
HYB-MCL + R1 & $G_J$ & $\hat L=G_J-\hat D$ & MCL & local\\
HYB-$\ast$ + R1 + sensor & $G_J$ & as without sensor & FCT or MCL & global \eqref{eq:release}\\
\bottomrule
\end{tabular}
\end{table}

\subsection{The hybrid scheme and the sensor}\label{sec:hybmeth}
The hybrid HYB changes only the target of AFC (Table~\ref{tab:schemes}): both use discrete upwinding as the
low-order scheme, but the target of HYB is the Galerkin-plus-jump matrix
\begin{equation}\label{eq:gj}
  G_J=G+\gamma J .
\end{equation}

Where the limiter is inactive, the hybrid solution \emph{is} the JMP solution, with all its accuracy; where the limiter
acts (at a layer), it falls back toward the bounded low-order scheme. In AFC the limiter lets go toward Galerkin,
which is unstable without stabilization, whereas in the hybrid it lets go toward JMP, which is stable. So the limiter
should only be needed at real layers. The combination of a linear gradient-jump stabilization with a nonlinear
invariant-preserving one, switched by an indicator, is that of Burman~\cite{Bur23}; HYB is an algebraic realization of
this idea, with AFC (FCT or MCL) as the nonlinear part and the sensor as the switch.

The jump matrix $J$ is symmetric with zero row sums, so it fits the flux form with the coefficients
\begin{equation}\label{eq:cij}
  c_{ij}=d_{ij}+\gamma j_{ij},
\end{equation}
where $d_{ij}$ are the discrete-upwinding coefficients \eqref{eq:low} of $G$. The jump couples all nodes of the two
elements at an edge, and its couplings come in two kinds. The \emph{diffusive} ones ($c_{ij}<0$) only smooth and cannot
create an overshoot; they are put into the low-order operator, unlimited, and it remains an M-matrix. The
\emph{antidiffusive} ones ($c_{ij}>0$) sharpen and may overshoot, and only these are limited. Limiting all couplings, our
first attempt, makes the limiter cut almost everything, and the nonlinear iteration diverged. Putting the low-order
operator on the whole jump stencil, a second variant, works but, with the FCT limiter, is about twice as diffusive.
\emph{The tables use the compact version for HYB-FCT; HYB-MCL uses the discrete upwinding of $G_J$ on the jump stencil},
$\hat L=G_J-\hat D$, because MCL needs a low-order operator for every limited flux.

The weakness of both limiters is that they only see whether a node is a local maximum or minimum. At a \emph{smooth}
peak (Test~C) it is, so the limiter acts there too and cuts the peak, although there is no overshoot to prevent. The
same holds for the indicator of edge-based nonlinear diffusion. The scheme JSC adds this shock capturing of~\cite{BBK17} to
JMP, that is, it solves $(G+\gamma J)u=f$ with the additional diffusion
\begin{equation}\label{eq:jsc}
  \beta_{ij}d_{ij}(u_i-u_j),\qquad \beta_{ij}=\min\bigl(1,\max(\xi_i,\xi_j)^p\bigr),\qquad
  \xi_i=\frac{|\sum_j(u_i-u_j)|}{\sum_j|u_i-u_j|},
\end{equation}
with $p=4$, solved by Picard iteration as in~\cite{BBK17}.

The limiters and the indicator $\xi$ cannot tell a smooth peak from an overshoot. We use the jump matrix itself to tell
them apart; gradient jumps as a measure of smoothness are classical, in linear~\cite{BH04} and in nonlinear,
maximum-principle-preserving stabilization~\cite{BE05}. The sensor reads
\begin{equation}\label{eq:theta}
  \theta_i=\frac{\bigl|\sum_j J_{ij}(u_j-u_i)\bigr|}{\sum_j |J_{ij}|\,|u_j-u_i|}\in[0,1].
\end{equation}
This is the ratio indicator of~\cite{GP17,GPT19} with the weights $\beta_{ij}=J_{ij}$; with positive weights it equals one
at every discrete extremum~\cite{BB17,GP17}, with $J$ it does not. Indeed, $J$ annihilates every global polynomial contained in the
finite element space (it has no gradient jumps), on a general mesh the affine functions, so $\theta_i$ is small where
$u$ is smooth over the stencil, also at a smooth extremum, and $\theta_i=O(1)$ at a layer or an oscillation. (We measure in Subsection~\ref{sec:stall} that $\theta$
tends to zero at smooth extrema for conforming $Q_1$, but stalls on the nonconforming $\tilde Q_1$.) The limiter is
switched off where the sensor says ``smooth'', with the continuous ramp
\begin{equation}\label{eq:ramp}
  w_i=\min\Bigl\{1,\max\Bigl\{0,\frac{2\theta_0-\theta_i}{\theta_0}\Bigr\}\Bigr\},
\end{equation}
that is, $w_i=1$ for $\theta_i\le\theta_0$, $w_i=0$ for $\theta_i\ge2\theta_0$, and linear in between. Releasing the
limiter does not mean removing every bound. Following Kuzmin and Quezada de Luna~\cite[Section~7]{KQ20}, the local bounds
of node $i$ are relaxed toward the global bounds $U^{\min}$, $U^{\max}$ of the data (the range of the Dirichlet
values),
\begin{equation}\label{eq:release}
  \begin{aligned}
  u_i^{\max,w}&=w_i\max\{U^{\max},u_i^{\max}\}+(1-w_i)\,u_i^{\max},\\
  u_i^{\min,w}&=w_i\min\{U^{\min},u_i^{\min}\}+(1-w_i)\,u_i^{\min}.
  \end{aligned}
\end{equation}
The sensor is used in the hybrid only: there
the limiter, FCT or MCL, uses $u_i^{\max,w},u_i^{\min,w}$ in place of $u_i^{\max},u_i^{\min}$, whereas AFC-FCT, AFC-MCL
and the hybrid without the sensor keep the local bounds. A released node ($w_i=1$) is limited by $\max\{U^{\max},u_i^{\max}\}$, the range of the data wherever the local
bounds lie within it, so a smooth extremum is not clipped; that a converged solution stays within the range of the
data, with or without the sensor, is Proposition~\ref{prop:hyb} (Section~\ref{sec:guarantee}).

The remaining question is from which solution the sensor is computed. Computed from the current iterate, the sensor is
blind: the jump term minimizes exactly the gradient jumps it measures, so a jump-stabilized solution looks smooth even
where it oscillates. Computed from GAL, it fires everywhere on coarse meshes, where GAL is
globally unstable. We therefore compute it once from a \emph{lightly} stabilized solution, with the small jump weight $\gamma_S$,
\begin{equation}\label{eq:us}
  (G+\gamma_S J)\,u_S=f,\qquad \gamma_S=10^{-3},
\end{equation}
and keep it fixed during the nonlinear iteration. The tiny jump removes the global Galerkin instability but hardly
touches the layer wiggles (which barely depend on $\gamma$), so the sensor still sees the layer. Freezing it also keeps
the nonlinear iteration from switching.

\subsection{Nonlinear solver}\label{sec:nlsolve}
The limited schemes are solved by the fixed-point iteration
\begin{equation}\label{eq:fp}
  Lu^{m+1}=f+F(u^m),
\end{equation}
where $F$ collects the limited fluxes of \eqref{eq:afc}, started from the LOW solution, with Anderson acceleration (depth
10), until the residual has dropped by $10^{-10}$ or lies below $10^{-13}\|f\|$ (at most 5000 iterations). In the
time-dependent runs the same iteration is used in every time step, started from the previous time level, with at most
1000 iterations per step; a step that reaches this cap is accepted and counted. With the
relaxed bounds \eqref{eq:release} a released edge stays limited by the global bounds, so every edge takes part in the
iteration. (Releasing the local bounds only, the edges whose two end nodes are both marked smooth would have
$\alpha_{ij}=1$ for every iterate, and their fluxes could be moved into the matrix.) If the residual grows by $10^{20}$, the iteration is stopped as diverged.

\subsection{Measured quantities}\label{sec:read}
For every scheme, test, $\eps$ and level we measure the quantities of Table~\ref{tab:read}; the results tables use
the symbols of its first column.
\begin{table}[!htbp]\centering\small
\caption{{\bf Measured quantities:} symbols of the results tables and their definitions.}\label{tab:read}
\begin{tabular}{l>{\raggedright\arraybackslash}p{9.8cm}}
\toprule
symbol & definition\\
\midrule
$L^2$, $H^1$ (rate) & error against the exact solution ($H^1$ elementwise for $\tilde Q_1$); rate $=\log_2$ of the error ratio to the previous level\\
dofs $[\min,\max]$ & range of the degrees of freedom (edge means)\\
$[\min u_h,\max u_h]$ & range of $u_h$ at the cubature points\\
$u_h^{\mathrm{R1}}$ & range of the R1 field (Subsection~\ref{sec:r1})\\
$W$ & smearing \eqref{eq:W} of the step (Test~B)\\
peak, $\min u_h$ & peak ratio \eqref{eq:peak} and minimum of $u_h$ (Tests C, D)\\
iterations, residual & nonlinear iterations and final residual relative to $\|f\|$; $^\dagger$: 5000 iterations reached before $10^{-10}$\\
wall/JMP & wall time (serial) over that of JMP in the same comparison\\
in time & blow-up time, or steady state reached, or still running at the end time; growth rate of $\log\max|u_h|$\\
\bottomrule
\end{tabular}
\end{table}

\subsection{Fairness protocol}\label{sec:fair}
To make the comparison fair, we follow four rules. Firstly, all schemes of one comparison use the same finite element
space and the same banded LU, so differences come only from the stabilization. Secondly, AFC is solved, not truncated:
AFC-FCT is run with Anderson acceleration to $\|r\|/\|f\|\le10^{-10}$ (at most 5000 iterations), and where 5000
iterations do not reach $10^{-10}$ this is marked with $^\dagger$. Such results are not converged: the final residual
ranges from about $10^{-7}$ (AFC-FCT + R1, level 6) to $5\cdot10^{-4}$ (HYB-FCT + R1 + sensor), and we draw no conclusion
from them beyond the non-convergence itself.

Thirdly, we do not tune $\gamma$ per case. The headline tables use $\gamma=10^{-2}$, half the default weight of our flow solver,
$\gamma=2\cdot10^{-2}$ (Subsection~\ref{sec:schemes}). The newer runs (the all-schemes tables,
Test~D in time, the hybrid in time) contain both values, and the assessment holds for both: the differences between
$\gamma=10^{-2}$ and $2\cdot10^{-2}$ are small against those between the schemes. The half weight is slightly more
accurate on steady smooth solutions. In time, both weights are stable from level 2 on, also under the strongest
anti-damping: on levels 2 and 3, at $c_0=20$ and 50 and both $\eps$, $M^{-1}S$ has no eigenvalue in the left half-plane
(Section~\ref{sec:prod}). On level 1 at $c_0=50$ both have a growing mode: $\gamma=10^{-2}$ blows up at $t=3.7$, and $2\cdot10^{-2}$ grows to $2\cdot10^{5}$ at $t=50$ with implicit Euler and blows up at $t=27.8$ with the fractional-step $\theta$-scheme of our solver. The weight $\gamma=2\cdot10^{-2}$ is the default of our $\tilde Q_1$
solvers, where we raise it if the mesh does not resolve a region of strong anti-damping. The full range $\gamma\in\{10^{-3},10^{-2},10^{-1},1\}$ is swept in
Subsection~\ref{sec:gamma}. Lastly, the AFC parameters are kept at their defaults ($c_Q=1$), without tuning either.

The methods being set, we proceed in Section~\ref{sec:q1tR1} with the element $\tilde Q_1$: we measure the stall of
the sensor and introduce the reconstruction R1 that repairs both the sensor and the bound of AFC.

\section{The element \texorpdfstring{$\tilde Q_1$}{Q1\textasciitilde}: the stall of the sensor and the repair R1}\label{sec:q1tR1}
In this section, we measure the stall of the sensor on $\tilde Q_1$ (Subsection~\ref{sec:stall}), introduce the
conforming reconstruction R1 and evaluate the sensor on it (Subsection~\ref{sec:r1}), and use R1 as the bounded field of
AFC on $\tilde Q_1$, which completes the hybrid scheme (Subsection~\ref{sec:afcq1t}).

\subsection{The stall of the sensor on \texorpdfstring{$\tilde Q_1$}{Q1\textasciitilde}}\label{sec:stall}
\begin{figure}[!htbp]\centering
\input{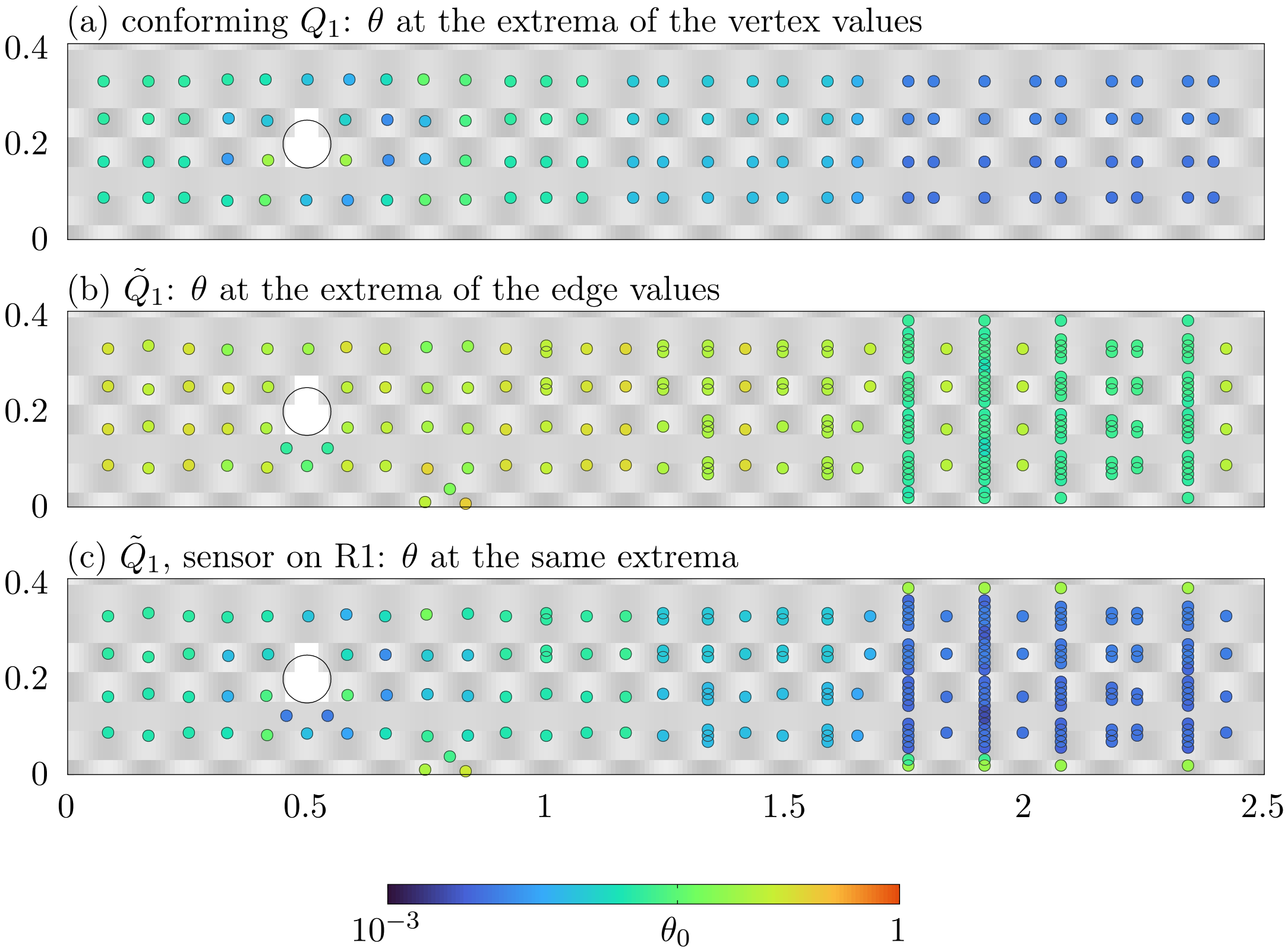}
\caption{{\bf Sensor at smooth extrema:} $\theta$ (color, logarithmic scale) at the interior local extrema of the
$L^2$ projection of \eqref{eq:sfield} (gray background) on the channel mesh, level 5; blue: released
($\theta\le\theta_0=0.05$), yellow: limited; (a)~conforming $Q_1$, 114 extrema at vertices; (b)~$\tilde Q_1$, edge
values, 222 extrema at edge midpoints, edges with a boundary vertex excluded; (c)~$\tilde Q_1$, the sensor on R1 (Subsection~\ref{sec:r1}) at the extrema of (b).}\label{fig:sfield}
\end{figure}

A smooth extremum should give $\theta\le\theta_0=0.05$, so that the limiter is released there. To check this, we
evaluate the sensor \eqref{eq:theta} at all interior local extrema of the $L^2$ projection of the smooth field
\begin{equation}\label{eq:sfield}
  u(x,y)=\cos(12\pi x)\cos(12\pi y)
\end{equation}
on the channel mesh (16--114 extrema per level on $Q_1$ and 29--248 on $\tilde Q_1$, levels 2--6), and at the single
interior extremum of the Test~A projection. Boundary degrees of freedom are excluded, and on $\tilde Q_1$ also the edges
with a vertex on the boundary, so that both elements count the same interior extrema; the edges on the stretched
downstream cells that are extrema of their two-cell stencil are counted, since the limiter acts there as well.
Figure~\ref{fig:sfield} shows the extrema on level 5, colored by $\theta$.

On $Q_1$ (a) 96\,\% of the extrema lie below $\theta_0$, on the edge values of $\tilde Q_1$ (b) half of them lie
above it, at about 0.1, and on R1 (c) 95\,\% return below it. Table~\ref{tab:sextr} follows
this under refinement, together with two quadratic reconstructions from the same data, R2 (Bernstein $Q_2$) and R3
(Lagrange $Q_2$), built from the vertex means, the edge values at the midpoints and their mean at the center.
\begin{table}[!htbp]\centering\small
\caption{{\bf Sensor at smooth extrema against the level:} mean $\theta$ and share with $\theta\le\theta_0=0.05$
(released) at the interior local extrema of the $L^2$ projection of \eqref{eq:sfield}, levels 4--6, for conforming $Q_1$
and for $\tilde Q_1$ with the sensor on the edge values and on the reconstructions R1, R2 and R3.}\label{tab:sextr}
\begin{tabular}{l|ccc|ccc}
\toprule
 & \multicolumn{3}{c|}{mean $\theta$ at the smooth extrema} & \multicolumn{3}{c}{share with $\theta\le0.05$}\\
element (sensor) & level 4 & level 5 & level 6 & level 4 & level 5 & level 6\\
\midrule
$Q_1$ (conforming) & 0.061 & 0.016 & 0.005 & 56\,\% & 96\,\% & 99\,\%\\
\midrule
$\tilde Q_1$, edge values & 0.150 & 0.097 & \textbf{0.101} & 18\,\% & 51\,\% & \textbf{2.8\,\%}\\
$\tilde Q_1$, R1 ($Q_1$ reconstruction) & 0.064 & 0.016 & \textbf{0.007} & 58\,\% & 95\,\% & \textbf{96\,\%}\\
$\tilde Q_1$, R2 (Bernstein $Q_2$ reconstruction) & 0.358 & 0.165 & 0.093 & 0.6\,\% & 14\,\% & 14\,\%\\
$\tilde Q_1$, R3 (Lagrange $Q_2$ reconstruction) & 0.294 & 0.170 & 0.108 & 0.6\,\% & 6\,\% & 11\,\%\\
\bottomrule
\end{tabular}
\end{table}

\begin{figure}[!htbp]\centering
\input{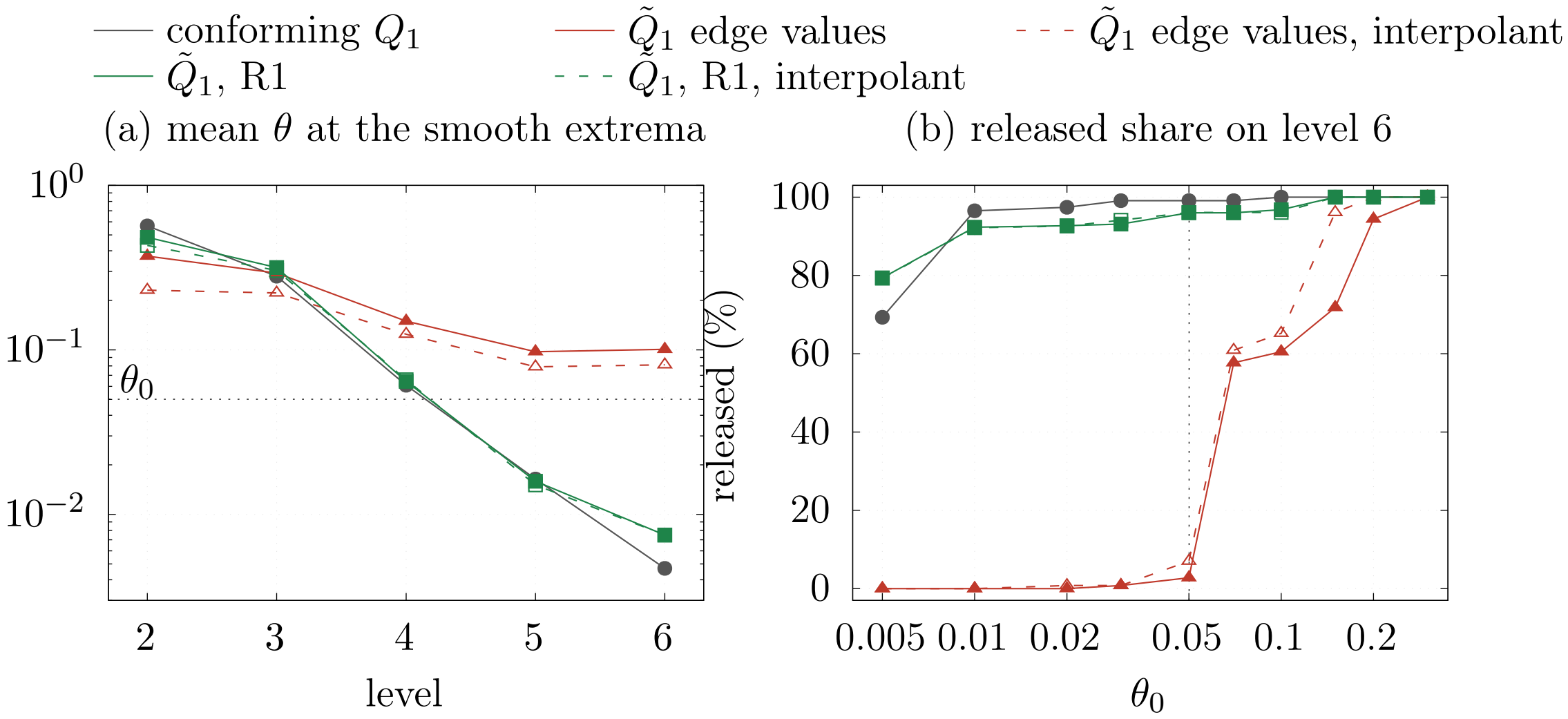}
\caption{{\bf Stall of the sensor:} the sensor at the smooth extrema of the $L^2$ projection of
\eqref{eq:sfield}; dashed: the interpolant with the exact edge means; dotted: $\theta_0=0.05$; (a)~mean
$\theta$ against the level for conforming $Q_1$, the edge values of $\tilde Q_1$ and R1; (b)~released share
($\theta\le\theta_0$) on level 6 against the threshold $\theta_0$.}\label{fig:stall}
\end{figure}

On the conforming element $\theta$ tends to zero, at about second order. On $\tilde Q_1$ the sensor of the edge values
decays only while the field is being resolved and then stalls at about $0.1>\theta_0$, so that on level 6 it releases
2.8\,\% of the smooth extrema against 99\,\% on $Q_1$; at the Test~A extremum it stays at 0.20--0.23 on levels 2--6,
whereas on $Q_1$ it falls from 0.11 to 0.002. The failure is specific to $\tilde Q_1$, not to the polynomial degree: the
quadratic reconstructions R2 and R3 stall as well, since their vertex and center values are averages, only
second-order accurate, which the $Q_2$ jump reads as roughness. Only R1 decays like conforming $Q_1$.
Figure~\ref{fig:stall} shows the mean $\theta$ against the level, also on the interpolant with the exact edge means,
and the released share on level 6 against the threshold.

The stall is a property of the $\tilde Q_1$ space, not of the discrete error: on the interpolant with the exact edge
means the sensor stalls as well (mean 0.081 on level 6, 7.0\,\% released). Loosely speaking, smooth $\tilde Q_1$
functions themselves have gradient jumps that the sensor reads as roughness. The verdict does not hinge on the threshold: for
$\theta_0\in[0.01,0.05]$, $Q_1$ releases 97--99\,\%, R1 92--96\,\% and the edge values at most 2.8\,\%, which are
released only above 0.05 (58\,\% at 0.07).

\begin{remark}[Stall and mesh]\label{rem:uniform}
On a uniform mesh of squares the stall disappears. On axis-parallel meshes of the unit square
(Table~\ref{tab:stallsq}), the sensor of the edge values decays at second order like that of $Q_1$ (mean 0.0011
for $h=1/256$), whereas for the same $h$ it stalls at 0.20, 0.13 and 0.09--0.11 on rectangles of aspect ratio 2, on a
graded mesh and on cells of random size, also on the interpolant (0.16, 0.09 and 0.06--0.08). R1 stays small on all
four meshes (at most 0.016 on a single mesh for $h=1/256$, released at all extrema); on the random meshes it levels off at
about 0.015, and so does conforming $Q_1$, at about 0.025. The jump matrix accounts for this. In the
interior, that of $\tilde Q_1$ annihilates the interpolants of all quadratics only on squares, on rectangles only $xy$
and $x^2-y^2$, on the graded and random cells only $x^2-y^2$; that of $Q_1$ annihilates all of them except on the random
mesh. At a smooth extremum $u$ is locally quadratic, so the sensor tends to zero only where its quadratic part is
annihilated.
\end{remark}
\begin{table}[!htbp]\centering\small
\caption{{\bf Sensor at smooth extrema on axis-parallel meshes of the unit square:} mean $\theta$ at the interior local
extrema of the $L^2$ projection of \eqref{eq:sfield}; squares $h\times h$, rectangles $h\times h/2$, graded nodes
$(e^{ih}-1)/(e-1)$, sides drawn from $[0.7h,1.3h]$ and rescaled (mean over three meshes); $\tilde Q_1$ nonparametric \eqref{eq:q1tspace} with the main code, R1 as in Definition~\ref{def:r1}, $Q_1$ with a separate code.}\label{tab:stallsq}
{\setlength{\tabcolsep}{3.8pt}\begin{tabular}{l|ccc|ccc|ccc}
\toprule
 & \multicolumn{3}{c|}{$Q_1$ (conforming)} & \multicolumn{3}{c|}{$\tilde Q_1$, edge values} & \multicolumn{3}{c}{$\tilde Q_1$, R1}\\
mesh & 1/64 & 1/128 & 1/256 & 1/64 & 1/128 & 1/256 & 1/64 & 1/128 & 1/256\\
\midrule
squares & 0.040 & 0.010 & 0.0025 & 0.017 & 0.0043 & \textbf{0.0011} & 0.040 & 0.010 & 0.0025\\
rectangles $h\times h/2$ & 0.0067 & 0.0017 & 0.00043 & 0.20 & 0.20 & \textbf{0.20} & 0.0067 & 0.0017 & 0.00043\\
graded & 0.038 & 0.0094 & 0.0023 & 0.14 & 0.14 & \textbf{0.13} & 0.036 & 0.011 & 0.0023\\
random sizes & 0.044 & 0.025 & 0.026 & 0.083 & 0.092 & \textbf{0.10} & 0.044 & 0.017 & 0.014\\
\bottomrule
\end{tabular}}
\end{table}

\subsection{A conforming reconstruction for the sensor}\label{sec:r1}
We reconstruct from the degrees of freedom of $\tilde Q_1$ a function of the conforming $Q_1$ space on the same mesh,
with convex weights. Let $u_e$ denote the degree of freedom of $\tilde Q_1$ on the edge $e$, i.e.\ its edge mean, and
for a vertex $v$ let $\mathcal E_v$ be the set of edges meeting at $v$; at a boundary vertex, $\mathcal E_v$ contains
the boundary edges meeting at $v$ only.

\begin{definition}[R1 reconstruction]\label{def:r1}
R1 is the conforming $Q_1$ function $u_h^{\mathrm{R1}}$ on the mesh of $\tilde Q_1$, bilinear in each element through
the bilinear element map, with the vertex values
\begin{equation}\label{eq:r1}
  u_h^{\mathrm{R1}}(\mathbf x_v)=\sum_{e\in\mathcal E_v}\lambda_{v,e}\,u_e,\qquad
  \lambda_{v,e}=\frac{w_{v,e}}{\sum_{e'\in\mathcal E_v}w_{v,e'}}.
\end{equation}
At an interior vertex the weights are the mean value weights
\begin{equation}\label{eq:mvw}
  w_{v,e}=\frac{\tan(\alpha_{v,e}^-/2)+\tan(\alpha_{v,e}^+/2)}{|e|},
\end{equation}
where $\alpha_{v,e}^-$ and $\alpha_{v,e}^+$ are the corner angles at $v$ of the two elements that share $e$; at a
boundary vertex $w_{v,e}=|e|^{-1}$. At a vertex on a Dirichlet edge the vertex value is the boundary datum, $u_h^{\mathrm{R1}}(\mathbf x_v)=g(\mathbf x_v)$,
except on an artificial outflow boundary, where \eqref{eq:r1} is kept.
\end{definition}

\begin{figure}[!htbp]
\centering
\begin{tikzpicture}[
  dof/.style={circle,fill=black,inner sep=1.4pt},
  vtx/.style={circle,draw=black,fill=white,inner sep=1.8pt},
  used/.style={line width=1.4pt},
  unused/.style={dashed,gray},
  sktxt/.style={font=\small,align=center,text width=3.9cm},
  ttl/.style={font=\small}]
\begin{scope}[shift={(0,1.1)}]
  \coordinate (V) at (0,0);
  \coordinate (E) at (2.0,0.1); \coordinate (W) at (-1.3,-0.05); \coordinate (N) at (0.05,1.6); \coordinate (S) at (-0.05,-1.2);
  \draw[gray] (E)--++(0,1.5)--(N); \draw[gray] (N)--++(-1.3,0)--(W); \draw[gray] (W)--++(0,-1.15)--(S); \draw[gray] (S)--++(2.05,0)--(E);
  \draw[used] (V)--(E); \draw[used] (V)--(W); \draw[used] (V)--(N); \draw[used] (V)--(S);
  \node[dof,label={[font=\small]below:{$u_{e_1}$}}] at ($(V)!0.5!(E)$) {};
  \node[dof,label={[font=\small]right:{$u_{e_2}$}}] at ($(V)!0.5!(N)$) {};
  \node[dof,label={[font=\small]above:{$u_{e_3}$}}] at ($(V)!0.5!(W)$) {};
  \node[dof,label={[font=\small]right:{$u_{e_4}$}}] at ($(V)!0.5!(S)$) {};
  \node[vtx,label={[font=\small,inner sep=1pt]below left:{$v$}}] at (V) {};
  \node[ttl] at (0.35,1.9) {(a) interior vertex};
  \draw[gray] ($(V)+(2.86:0.45)$) arc[start angle=2.86,end angle=88.2,radius=0.45];
  \node[font=\footnotesize] at ($(V)+(45:0.68)$) {$\alpha$};
  \node[sktxt] at (0.35,-2.4) {$u_h^{\mathrm{R1}}(\mathbf x_v)=\sum_e\lambda_{v,e}u_e$,\\ mean value weights, convex};
\end{scope}
\begin{scope}[shift={(5.4,0.4)}]
  \coordinate (V) at (0,0); \coordinate (L) at (-1.3,0); \coordinate (R) at (1.7,0); \coordinate (U) at (0.1,1.8);
  \fill[gray!20] (-1.5,0) rectangle (1.9,-0.25);
  \draw[gray] (L)--++(0,1.8)--(U)--++(1.6,0)--(R);
  \draw[unused] (V)--(U);
  \draw[used] (V)--(L); \draw[used] (V)--(R);
  \node[dof,label={[font=\small]above:{$u_{e_1}$}}] at ($(V)!0.5!(L)$) {};
  \node[dof,label={[font=\small]above:{$u_{e_2}$}}] at ($(V)!0.5!(R)$) {};
  \node[circle,draw=gray,fill=white,inner sep=1.4pt] at ($(V)!0.5!(U)$) {};
  \node[vtx,label={[font=\small]below:{$v$}}] at (V) {};
  \node[ttl] at (0.2,2.6) {(b) boundary vertex};
  \node[sktxt] at (0.2,-1.7) {boundary edges only\\ (dashed edge not used)};
\end{scope}
\end{tikzpicture}
\caption{{\bf The R1 reconstruction:} (a)~R1 at an interior vertex $v$, the convex combination \eqref{eq:r1} of
the edge means of the edges at $v$ (thick) with the mean value weights \eqref{eq:mvw}, built from the edge lengths
and the corner angles $\alpha$ of the elements at $v$; (b)~R1 at a boundary vertex without data, the boundary edges
only (dashed edge not used), with the weights $1/|e|$.}
\label{fig:r1sketch}
\end{figure}
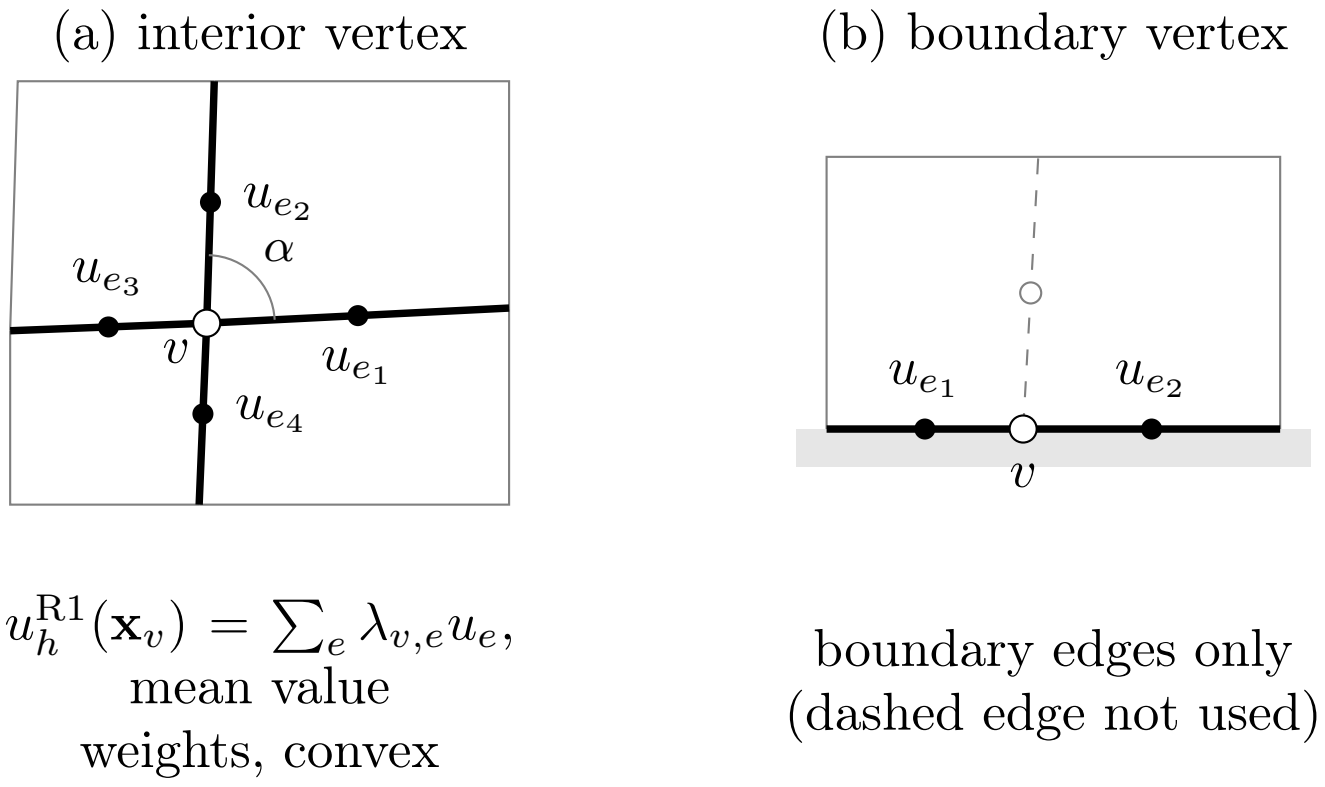

The outflow boundary of Tests~A and C is artificial, its data being imposed only because the exact solution is known,
so R1 does not take them; the vertex at the jump of the Test~B inflow data keeps \eqref{eq:r1} as well. Since the edge
mean sits at the midpoint $\mathbf x_e$ and the angle at $v$ between two neighbouring midpoints is the corner angle of
the element between them, the weights $\lambda_{v,e}$ are the mean value coordinates of Floater~\cite{Flo03} of
$\mathbf x_v$ with respect to the polygon of the midpoints. Where the edges at $v$ come in straight opposite pairs, they
reduce to the inverse-distance (Shepard) weights $1/|e|$~\cite{She68}; at the vertices on the kinked lines of the
channel mesh they do not, which motivates \eqref{eq:mvw}. By contrast, the value of a $\tilde Q_1$ element function at a
corner of the reference square reads, in its edge means $m_1,m_2$ on the two edges at that corner and $m_3,m_4$ on the
other two,
\begin{equation}\label{eq:corner}
  u_h|_T(\text{corner})=\tfrac34(m_1+m_2)-\tfrac14(m_3+m_4),
\end{equation}
which is not a convex combination; the usual vertex averaging~\cite{CBJ02,Osw93} averages these values over the
elements at the vertex and inherits the negative weights. Figure~\ref{fig:r1sketch} sketches both rules, and the
following lemma states the two properties of R1 that we need.

\begin{lemma}[Bounds and affine exactness of R1]\label{lem:r1}
Let $T$ be an element and $\mathcal E_T=\bigcup_{v\in T}\mathcal E_v$. Then the following holds.\par\noindent
\textup{(a)} $u_h^{\mathrm{R1}}(\mathbf x)$ lies between the smallest and the largest of the $u_e$, $e\in\mathcal E_T$,
  and of the data $g(\mathbf x_v)$ at the Dirichlet vertices $v$ of $T$, for every $\mathbf x\in T$. In particular,
  degrees of freedom and boundary data in $[a,b]$ give $u_h^{\mathrm{R1}}\in[a,b]$ on $\Omega$.\par\noindent
\textup{(b)} At an interior vertex the vertex value \eqref{eq:r1} is exact for affine functions:
  $u_e=\frac1{|e|}\int_e u\,ds$ for an affine $u$ gives $u_h^{\mathrm{R1}}(\mathbf x_v)=u(\mathbf x_v)$. At a boundary
  vertex the same holds if $\sum_{e\in\mathcal E_v}\mathbf t_e=0$, with $\mathbf t_e$ the unit vector along $e$ pointing
  away from $v$, i.e.\ on a straight part of the boundary, whatever the lengths of the two edges; at a Dirichlet vertex
  the value $g(\mathbf x_v)$ is exact by definition.
\end{lemma}
\begin{proof}
\textup{(a)} The weights $\lambda_{v,e}$ are positive and sum to one, since every corner angle of a convex element
lies in $(0,\pi)$, so that $\tan(\alpha/2)>0$ in \eqref{eq:mvw}; hence each vertex value of $T$ lies between the
smallest and the largest $u_e$, $e\in\mathcal E_T$, or is a datum $g(\mathbf x_v)$; in $T$ the bilinear basis functions are non-negative and sum to
one, so every value of $u_h^{\mathrm{R1}}$ in $T$ is a convex combination of the four vertex values.\par\noindent
\textup{(b)} For an affine
$u$ the edge mean is the value at the midpoint, $u_e=u(\mathbf x_e)$. At an interior vertex, the mean value
coordinates reproduce linear functions~\cite{Flo03}, $\sum_e\lambda_{v,e}\mathbf x_e=\mathbf x_v$, so that
$u_h^{\mathrm{R1}}(\mathbf x_v)=\sum_e\lambda_{v,e}u(\mathbf x_e)=u(\mathbf x_v)$. At a boundary vertex,
$u_e=u(\mathbf x_v)+\tfrac12|e|\,\nabla u\cdot\mathbf t_e$ and the weights $1/|e|$ give
$u_h^{\mathrm{R1}}(\mathbf x_v)=u(\mathbf x_v)+\tfrac12\,\nabla u\cdot\sum_{e}\mathbf t_e\big/\sum_{e'}|e'|^{-1}$.
\end{proof}
Any positive normalized weights give (a); the choice is fixed by (b). The weights $1/|e|$ at every vertex would give (b)
only where the edges come in straight opposite pairs, so that R1 would be first order at the kinked vertices of the
channel mesh; the mean value weights remove this condition at interior vertices. At a boundary vertex without data, the
rule over the boundary edges is the interior rule on a mesh continued straight beyond the boundary, with the means of
the affine continuation
\begin{equation}\label{eq:cont}
  u_{e'}=2u_b-u_e,
\end{equation}
where $u_b$ is \eqref{eq:r1} over the two boundary edges; the interior edges then cancel. Only at a convex corner
between two boundaries without data, in our tests the outflow corners of Test~B, is no convex vertex rule exact for
affine functions.

We evaluate the sensor on R1: $\theta$ is computed by \eqref{eq:theta} at every vertex with the jump matrix of
conforming $Q_1$, applied to the vertex values \eqref{eq:r1} (before the mass correction \eqref{eq:caas} below), and each
edge receives the larger value of its two end vertices,
\begin{equation}\label{eq:thetae}
  \theta_e=\max\{\theta_v,\theta_{v'}\},\qquad e=[v,v'].
\end{equation}
Everything else (frozen sensor from $u_S$, $\gamma_S=10^{-3}$, $\theta_0=0.05$, relaxed bounds \eqref{eq:release}) is
unchanged. R1 is a weighted Oswald interpolant~\cite{CBJ02,Osw93}, and the $Q_1$ jump matrix annihilates its affine
functions. On R1 the sensor decays like on conforming $Q_1$ (Table~\ref{tab:sextr}), on the interpolant as well (0.007
on level 6), and at the Test~A extremum on level 6 it gives 0.007 against 0.21 on the edge values. Kuzmin and Quezada de
Luna~\cite{KQ20} compute their sensor on the $P_1$/$Q_1$ interpolant of a conforming Bernstein solution; here the reason
is the stall on the nonconforming space, and we have not found the sensor of a nonconforming solution evaluated on its
conforming reconstruction in the literature. At layers, R1 still marks the degrees of freedom that need the limiter: of
those of $u_S$ that violate $[0,1]$ in Test~B ($\eps=10^{-6}$, levels 2--6), 90--100\,\% have $\theta>\theta_0$ in
their stencil (edge values: 82--100\,\%). The largest violation that R1 misses is at most 0.065 on levels 4 and 5
and 0.19 on level 6 (edge values: 0.17 and 0.19); on level 3 both miss one of 0.38.

It remains to justify the convex weights against the usual vertex averaging, the output routine of \featflow, in which
the corner values \eqref{eq:corner} enter with negative weights. Read out from the same runs in place of R1 (an earlier
set without the global bounds and with the weights $|e|^{-1}$; the R1 values quoted are the same with the final rule to the
digits given), the vertex average of HYB-MCL + R1 + sensor in Test~C (level 6, $\eps=10^{-3}$) reaches
$[-0.0022,1.0244]$, above every edge mean (at most 1.007), whereas R1 stays in $[0,1]$ to four digits; even for LOW it
leaves the range of the degrees of freedom. Where the solution is resolved, the vertex average is more accurate (AFC,
$L^2$ error $1.3\cdot10^{-3}$ against $5.6\cdot10^{-3}$), since R1 smooths a ridge only a few elements wide. This is
the price of the bound. We use R1 for every scheme, the unlimited ones included, so that all schemes are compared on the
same field.

\subsection{AFC on \texorpdfstring{$\tilde Q_1$}{Q1\textasciitilde}: the R1 reconstruction}\label{sec:afcq1t}
FCT and MCL are derived for conforming linear, bilinear and Bernstein elements~\cite{K20,KQ20,LKSM17}, where three
properties hold: (i) bounded degrees of freedom bound the function, since the basis is non-negative; (ii) the
convection matrix is skew-symmetric up to boundary terms,
\begin{equation}\label{eq:skew}
  k_{ij}+k_{ji}=\int_{\partial\Omega}(\bb\cdot\mathbf n)\,\varphi_i\varphi_j\,ds\qquad\text{for }\operatorname{div}\bb=0,
\end{equation}
which gives the conservative flux form and, for MCL, the bar states as averaged exact fluxes; (iii) the consistent mass
matrix is non-negative, which justifies lumping and the mass antidiffusion in time. $\tilde Q_1$ has none of the three:
its basis functions take negative values; $u_h$ is discontinuous, so that $k_{ij}+k_{ji}$ keeps the interior edge terms
of \eqref{eq:energy}; and in the nonparametric version of \featflow about 31\,\% of the off-diagonal mass entries are
negative on our mesh, whereas the parametric version, for which M\"oller~\cite{Moe13} shows a positive local mass
matrix, has none. The lumped masses stay positive.

We therefore use AFC on $\tilde Q_1$ as one method tied to R1. Firstly, the limiter acts on the edge means. The bound
on the degrees of freedom needs only zero row sums of $K$ and the M-matrix property of the low-order operator, and both
hold on $\tilde Q_1$, since the local space contains the constants,
\begin{equation}\label{eq:rowsum}
  \sum_j k_{ij}=0\qquad\text{for }\operatorname{div}\bb=0.
\end{equation}
Secondly, the field is R1, which restores (i) by Lemma~\ref{lem:r1}(a); the same convexity argument gives the bounded
$P_1$ reconstruction of Mao and Zhang for the Crouzeix--Raviart element~\cite{MZ26}, here as the conforming field used
in every step. The bound comes from the limiter, not from R1: the R1 field of an unlimited scheme inherits the overshoot
of its degrees of freedom (JMP in Test~B, level 6, $\eps=10^{-6}$: $[-0.105,1.108]$ and $[-0.078,1.085]$), which is why
only the limited schemes carry ``+ R1''. Thirdly, in the hybrid only, the sensor is evaluated on R1; released edges fall
back to the target, so that the target must be stable, the jump target and not the Galerkin one
(Subsection~\ref{sec:hybmeth}). For the limited schemes the solution is the R1 field, and $u_h$ is the intermediate
whose degrees of freedom the limiter bounds; we report the errors of both, $u_h$ at the Gauss points. The price of R1 is
accuracy on smooth solutions: in Test~A on level 6 every R1 field is of the order of that of the best approximation,
within a factor 2.5 of JMP for AFC + R1 (2.1 without CAAS, Subsection~\ref{sec:q1tA}).

R1 is computed after the solve and does not feed back. The limiter adds no defect to the mass
\begin{equation}\label{eq:mass}
  \sum_i m_iu_i=\int_\Omega u_h\,dx,
\end{equation}
since its fluxes are antisymmetric, so that AFC + R1 conserves it as far as the Galerkin target does, whose convection
matrix on $\tilde Q_1$ is not conservative by (ii). The mass of the R1 field \eqref{eq:r1} differs slightly from
\eqref{eq:mass} (in Test~B with $\eps=10^{-6}$ by at most $1.6\cdot10^{-3}$ relative on level 5 and $3.8\cdot10^{-4}$
on level 6), since its vertex values average edge means of a field that is not affine. We remove this defect, keeping
the bounds of Lemma~\ref{lem:r1}(a), by the clip-and-assured-sum (CAAS) step of Bradley et
al.~\cite[Algorithm~3.1]{BBGTB19}. Let $\mu_v=\int_\Omega\psi_v\,dx$ be the mass of the bilinear hat function $\psi_v$
of the vertex $v$, $u_v$ the vertex value \eqref{eq:r1}, $[L_v,U_v]$ the range of the edge means $u_e$,
$e\in\mathcal E_v$, and $\mathcal V_f$ the set of vertices without a datum. With the defect
$d=\int_\Omega u_h\,dx-\sum_v\mu_vu_v$, CAAS sets for $v\in\mathcal V_f$
\begin{equation}\label{eq:caas}
  \tilde u_v=u_v+\frac{d}{C}\,r_v,\qquad
  r_v=\begin{cases}U_v-u_v,& d\ge0,\\ u_v-L_v,& d<0,\end{cases}\qquad C=\sum_{v\in\mathcal V_f}\mu_vr_v,
\end{equation}
and leaves the data vertices unchanged; the clip step of the algorithm is void, since $u_v\in[L_v,U_v]$.

\begin{lemma}[Clip-and-assured-sum~\cite{BBGTB19}]\label{lem:caas}
If $|d|\le C$, then $\sum_v\mu_v\tilde u_v=\int_\Omega u_h\,dx$ and $L_v\le\tilde u_v\le U_v$ for every
$v\in\mathcal V_f$~\cite[Propositions~2.1 and 3.1]{BBGTB19}; among all corrections with these two properties, that of
\eqref{eq:caas} has the smallest 1-norm $\sum_v\mu_v|\tilde u_v-u_v|$~\cite[Corollary~3.5]{BBGTB19}.
\end{lemma}

The corrected field, which we denote by $u_h^{\mathrm{R1}}$ from now on, thus keeps Lemma~\ref{lem:r1}(a) and has the
mass of $u_h$, but is no longer exact for affine data in general. The condition $|d|\le C$ is not guaranteed a priori;
we check it in every run. It holds from level 2 on in all our tests, and fails only on level 1 of Test~C, where the
narrow ridge is not resolved.

Summarizing, the recommended scheme HYB-MCL + R1 + sensor reads as follows for the vector $u$ of edge means, with
$\gamma=10^{-2}$ as in our runs (default $2\cdot10^{-2}$, Subsection~\ref{sec:fair}), $\gamma_S=10^{-3}$ and
$\theta_0=0.05$. Firstly, once before the nonlinear iteration, we solve $(G+\gamma_SJ)\,u_S=f$, compute the R1 field of
$u_S$ by \eqref{eq:r1}, evaluate \eqref{eq:theta} at every vertex with the jump matrix of conforming $Q_1$, and give
each edge the value \eqref{eq:thetae} and the ramp $w_e$ of \eqref{eq:ramp}. Secondly, we find $u$ with
\begin{equation}\label{eq:hyb}
  \hat L\,u=f+\sum_j f^{*,w}_{ij}(u)\quad\text{for every edge }i,
\end{equation}
where $\hat L=G_J-\hat D$ is the low-order operator on the jump stencil, $f_{ij}=\hat d_{ij}(u_i-u_j)$ are the
antidiffusive fluxes that turn $\hat L$ back into the target $G_J=G+\gamma J$ ($\hat d_{ij}$ from $G_J$), and
$f^{*,w}_{ij}$ is their MCL clipping (Subsection~\ref{sec:schemes}) with the relaxed bounds \eqref{eq:release}, solved by
the fixed-point iteration with Anderson acceleration. Lastly, the solution is $u_h^{\mathrm{R1}}$ from $u$ by
\eqref{eq:r1} and \eqref{eq:caas}. AFC-MCL + R1 is the same with the Galerkin target and without the sensor,
that is, with the local bounds $u_i^{\max},u_i^{\min}$ in place of \eqref{eq:release}; the FCT variants replace the MCL
clipping by Zalesak's factors from the same bounds.

R1 restores (i) and nothing else, so it matters exactly where a bound is at stake: at the layer of Test~B, at the ridge
of Test~C and in Test~D; at smooth extrema only the sensor removes the loss of accuracy of the limiter. Properties (ii)
and (iii) remain outside the theory: the low-order part of the limited operator is not the conservative
graph-viscosity scheme of~\cite{K20}, and the lumping in time (Test~D, DFG) is not justified by a non-negative mass
matrix; deriving both on the R1 space is open.

\section{Results: scalar problem}\label{sec:scalar}
We present Tests~A and B for every scheme on levels 1--6, with the quantities of Table~\ref{tab:read}; the per-level
values are in Appendix~\ref{app:levels}, the cost in Section~\ref{sec:cost}.

\subsection{Test A: accuracy for a smooth solution}\label{sec:q1tA}
\begin{figure}[!htbp]\centering
\input{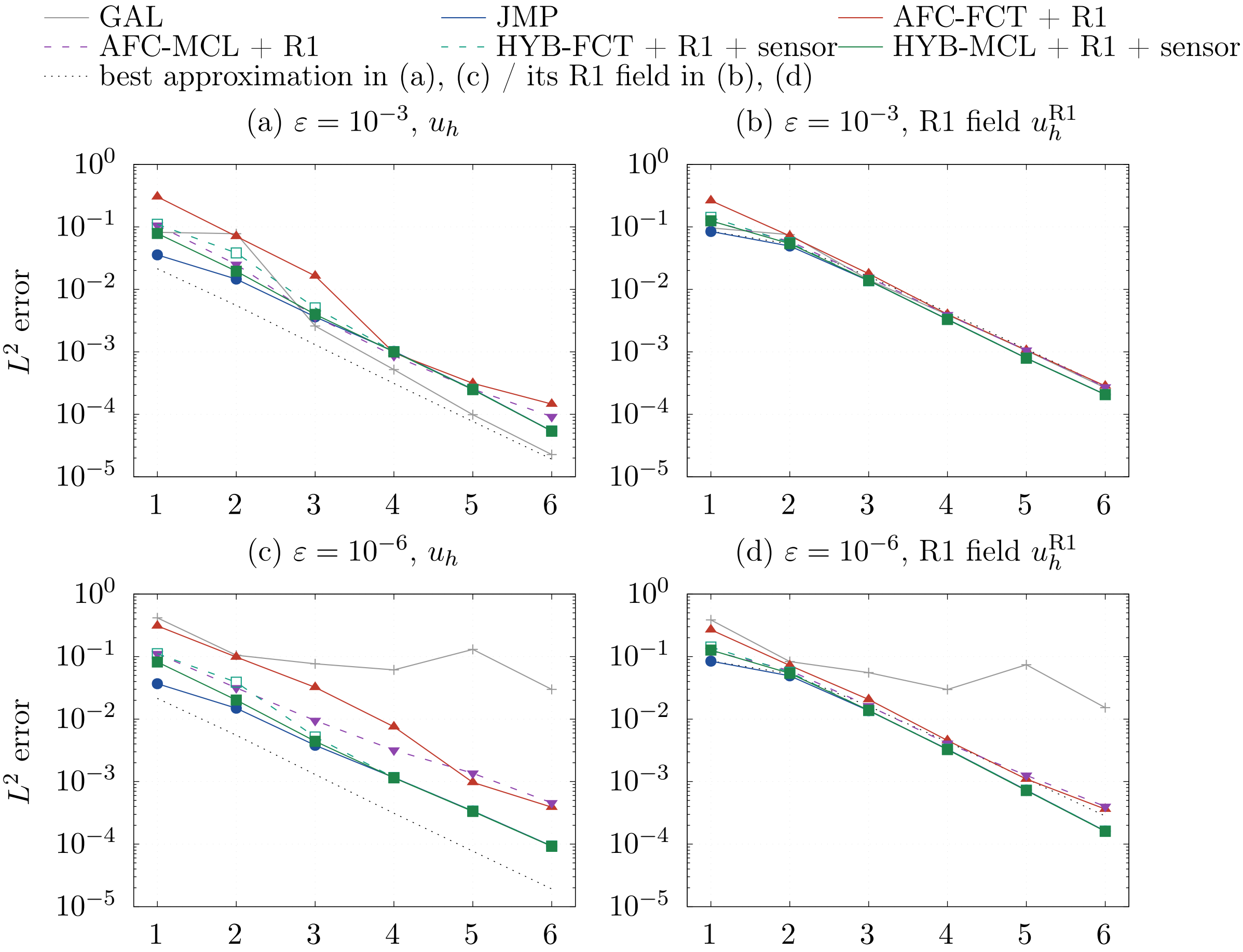}
\caption{{\bf Test A, accuracy on smooth data:} $\tilde Q_1$, $\gamma=10^{-2}$: $L^2$ error per level, $u_h$ in
(a), (c) with the best approximation $P_hu$ (dotted) and the R1 field in (b), (d) with the R1 field of $P_hu$ (dotted),
$\eps=10^{-3}$ in (a), (b) and $10^{-6}$ in (c), (d). One level halves $h$, so rate 2 is a
factor 4 per level. Values and runs that reached 5000 iterations:
Tables~\ref{tab:appA3} and \ref{tab:appA6}.}\label{fig:convA}
\end{figure}

We plot in Figure~\ref{fig:convA} the $L^2$ errors of $u_h$ and of the R1 field for GAL, JMP, AFC + R1 and HYB + R1 +
sensor, together with the best approximation $P_hu$ and its R1 field.

JMP converges with the optimal rate 2 for both $\eps$, at 3--4.5 times the best approximation; the weight
$\gamma=2\cdot10^{-2}$ costs it 20--30\,\% against $10^{-2}$. GAL is accurate at $\eps=10^{-3}$ on fine meshes (level 6:
$2.3\cdot10^{-5}$) but does not converge at $\eps=10^{-6}$ (errors 0.03--0.4). The limiter alone costs the order at the
smooth extremum: at $\eps=10^{-3}$ AFC-FCT + R1 has the rate 1.1 from level 5 to 6 and ends at 2.7 times JMP, AFC-MCL +
R1 at 1.7 times; at $\eps=10^{-6}$ both are 4--5 times worse than JMP on level 6 and stop at 5000 iterations from level
3 on. The hybrid with the sensor on R1 follows JMP on every level with either limiter ($9.2\cdot10^{-5}$ and
$9.3\cdot10^{-5}$ on level 6 at $\eps=10^{-6}$). In the R1 field, (b) and (d), the schemes are closer to each other,
since every R1 field is of the order of that of $P_hu$. The mass correction \eqref{eq:caas} leaves the R1 errors on
level 6 unchanged to two digits, except for AFC + R1 at $\eps=10^{-6}$ (FCT $3.1\to3.6\cdot10^{-4}$, MCL
$3.3\to4.0\cdot10^{-4}$), where the unconverged iteration leaves a mass defect six times that of JMP.

\subsection{Test B: boundedness and smearing at a layer}\label{sec:q1tB}
\begin{figure}[!htbp]\centering
\input{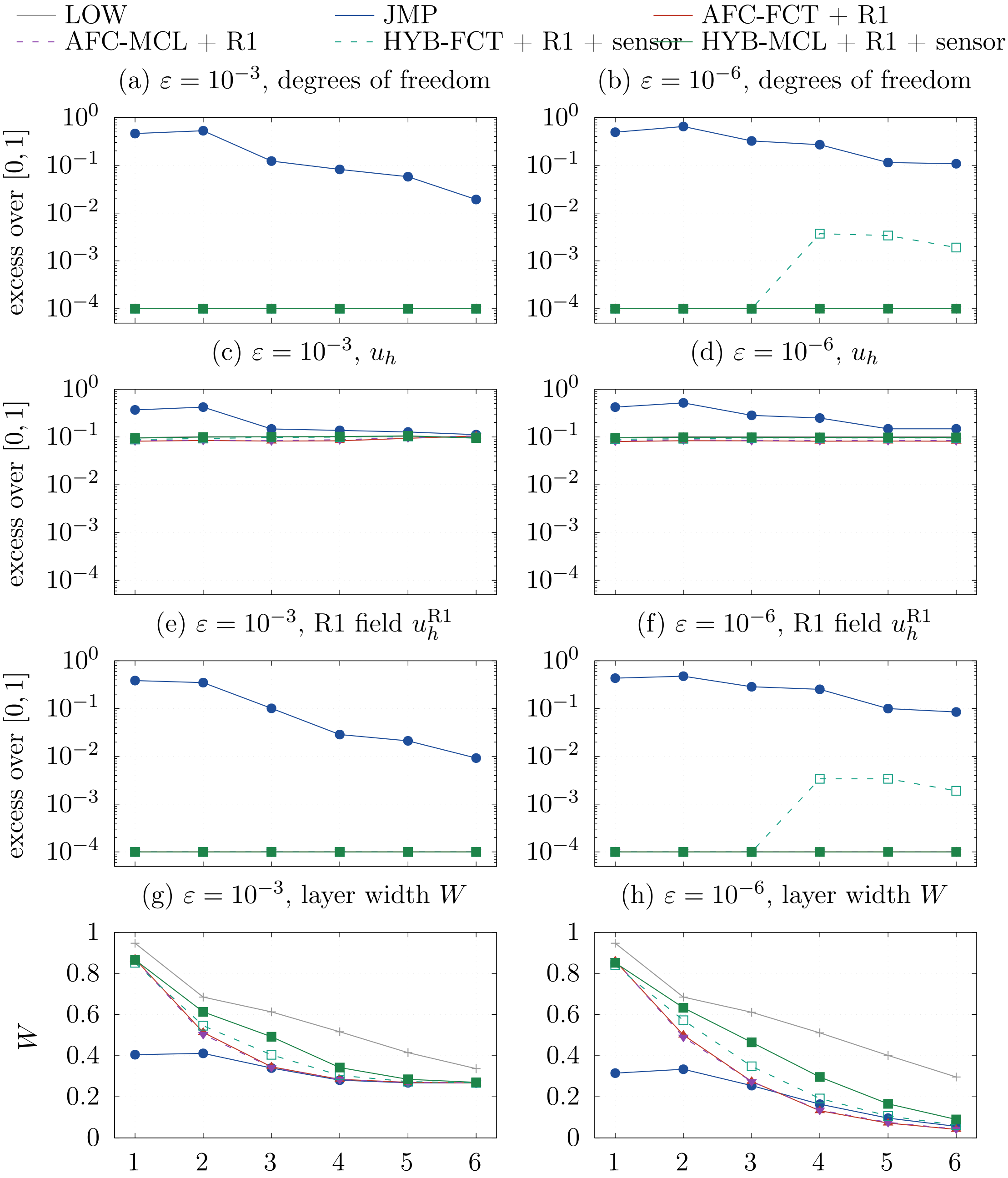}
\caption{{\bf Test B, bounds and layer width:} $\tilde Q_1$, $\gamma=10^{-2}$: excess over $[0,1]$, $\max(\max-1,-\min,0)$,
of the degrees of freedom (edge means), of $u_h$ and of the R1 field (both at the Gauss points), and the layer
width $W$ of $u_h$ per level, $\eps=10^{-3}$ in (a), (c), (e), (g) and $10^{-6}$ in (b), (d), (f), (h); an
excess below $10^{-4}$, zero included, is drawn at $10^{-4}$. Ranges and runs that reached 5000 iterations:
Tables~\ref{tab:appB3} and \ref{tab:appB6}.}\label{fig:rangeB}
\end{figure}

Figure~\ref{fig:rangeB} shows by how far the degrees of freedom, $u_h$ and R1 leave $[0,1]$, and the layer width.

On $\tilde Q_1$ no scheme is bounded \emph{as a function} at an unresolved jump. Even LOW, whose degrees of freedom are
exactly in $[0,1]$, has $u_h\in[-0.10,1.10]$ on every level, and AFC + R1 reduces this only to $[-0.08,1.08]$,
independently of the level. These over- and undershoots sit in the elements at the inflow, where the layer is still
narrower than one element; away from the inflow, LOW, AFC-MCL + R1 and HYB-MCL + R1 + sensor keep $u_h$ in
$[0,1.000]$, whereas JMP does not ($[-0.082,1.091]$). JMP over- and undershoots by 15--50\,\% on the coarse levels and
still by 15\,\% on level 5, with $\gamma=2\cdot10^{-2}$ as well ($[-0.127,1.128]$).

The R1 field carries the bound of the degrees of freedom to a field: wherever they are in $[0,1]$, so is R1, on every
level, for both $\eps$ and at the inflow jump too (Lemma~\ref{lem:r1}(a)). HYB-MCL + R1 + sensor keeps both in $[0,1]$
from level 1 on; only HYB-FCT + R1 + sensor, stopped at 5000 iterations on levels 4--6 at $\eps=10^{-6}$, leaves it, by
at most 0.004. Where the degrees of freedom are not bounded, R1 is not either, but it reduces the overshoot (JMP, level
5, $\eps=10^{-6}$: degrees of freedom $[-0.106,1.115]$, $u_h$ $[-0.146,1.148]$, R1 $[-0.087,1.100]$). Among the limited
schemes without the sensor, AFC-FCT + R1 has the sharper layer (level 5: $W=0.072$ against $0.096$).

\begin{figure}[!htbp]\centering
\input{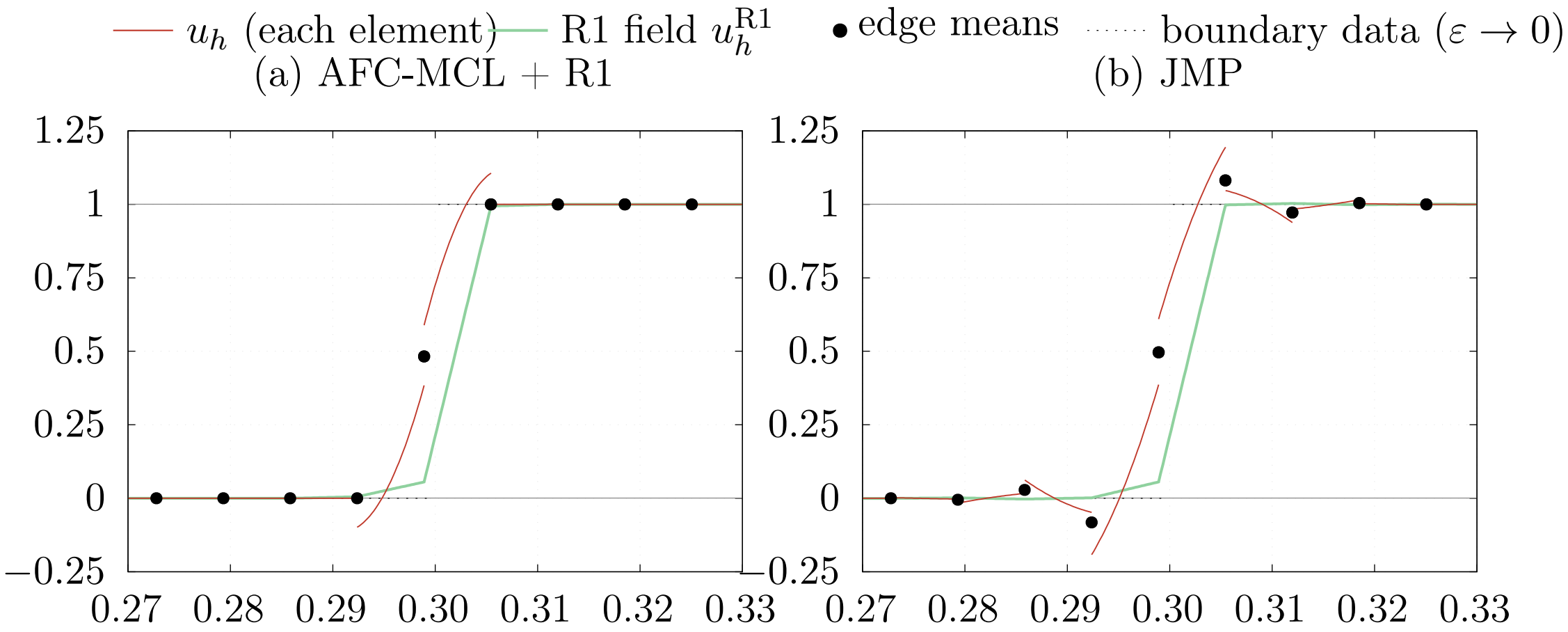}
\caption{{\bf Test B, inflow layer:} $\tilde Q_1$, level 6, $\eps=10^{-6}$, $\gamma=10^{-2}$: $u_h$ (element by element), the R1 field,
the edge means of the edges crossing the line (dots) and the inflow data (dotted), along the line through the first Gauss points of the inflow
column, $x=\frac12(1-\sqrt{3/5})h$, zoomed on the jump of the inflow data at $y=0.3$; (a)~AFC-MCL + R1, (b)~JMP.}\label{fig:uhr1}
\end{figure}

\begin{figure}[!htbp]\centering
\input{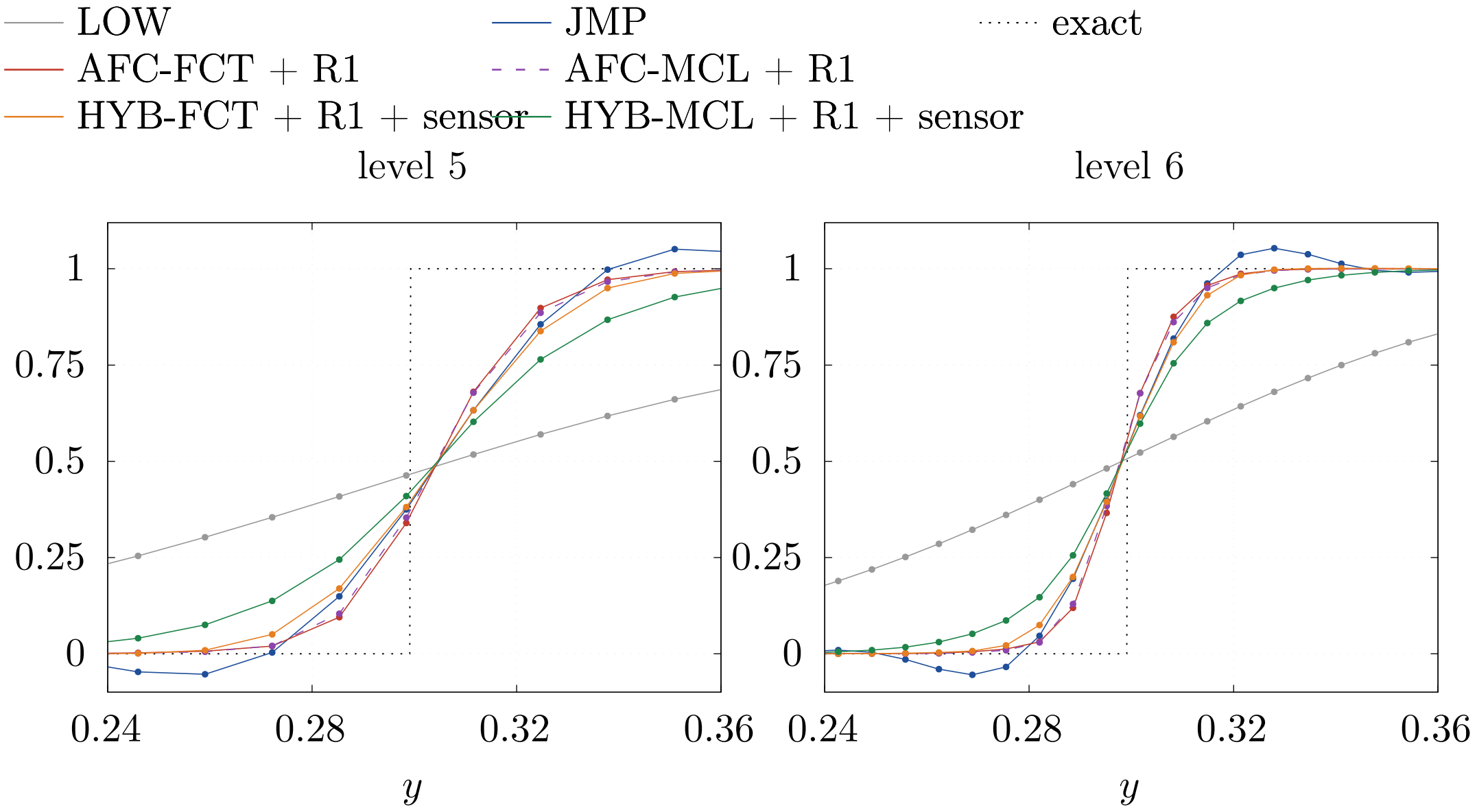}
\caption{{\bf Test B, R1 field across the layer:} $\tilde Q_1$, $\eps=10^{-6}$, $\gamma=10^{-2}$: the R1 field of each
scheme at the midpoints of the elements crossed by the cut $x=1.5$, levels 5 and 6; ``exact'' is the limit
$\eps\to0$. HYB-FCT + R1 + sensor: 5000 iterations reached
(residual $5\cdot10^{-4}$ and $2\cdot10^{-4}$).}\label{fig:prof_q1t}
\end{figure}

Figures~\ref{fig:uhr1} and \ref{fig:prof_q1t} show them at the inflow and across the layer.

At the inflow, for AFC-MCL + R1 the edge means and R1 stay in $[0,1]$, while $u_h$ reaches $[-0.098,1.106]$ in the two
elements at the jump; for JMP the edge means themselves leave $[0,1]$, and $u_h$ reaches $[-0.19,1.19]$. Across the
layer, the R1 fields of LOW, AFC + R1 and HYB-MCL + R1 + sensor stay in $[0,1]$, HYB-FCT + R1 + sensor leaves it by at
most 0.0028, and JMP over- and undershoots by 5\,\%. Summarizing, the bound comes from the limiter, and R1 carries it
to the field, whereas $u_h$ of JMP over- and undershoots by 10--15\,\% on levels 5 and 6 whatever its weight.

\section{Removing over- and undershoots while keeping the order of the jump}\label{sec:hybrid}
We look for a scheme that is as accurate as JMP on smooth solutions (Test~A), free of over- and undershoots at layers
(Test~B) and keeps the smooth peak (Test~C). For the log-conformation stress~\cite{DHOT10} positivity is built in, so that there the over- and undershoots are a matter of accuracy only.

\subsection{A larger jump weight is not enough}\label{sec:gamma}
The natural first attempt is a larger jump weight; Table~\ref{tab:gamma} sweeps $\gamma$ in Test~B.
\begin{table}[!htbp]\centering\small
\caption{{\bf Test B, jump weight:} $\tilde Q_1$, level 6, $\eps=10^{-6}$: range of the degrees of freedom (edge means)
and of $u_h$ (Gauss points), and the layer width $W$, for GAL and JMP for each weight $\gamma$.}\label{tab:gamma}
\begin{tabular}{lllc}
\toprule
scheme & dofs $[\min,\max]$ & $[\min u_h,\max u_h]$ & layer width $W$\\
\midrule
GAL ($\gamma=0$) & $[-0.410,1.513]$ & $[-0.329,1.439]$ & 0.043\\
JMP $\gamma=10^{-3}$ & $[-0.183,1.189]$ & $[-0.197,1.199]$ & 0.038\\
JMP $\gamma=10^{-2}$ & $[-0.105,1.108]$ & $[-0.146,1.148]$ & 0.056\\
JMP $\gamma=10^{-1}$ & $[-0.065,1.073]$ & $[-0.088,1.089]$ & 0.093\\
JMP $\gamma=1$ & $[-0.057,1.194]$ & $[-0.058,1.191]$ & 0.159\\
\bottomrule
\end{tabular}
\end{table}

No weight removes the over- and undershoots: a large $\gamma$ only smears the layer ($W$ grows from 0.056 to 0.159),
and from $\gamma=10^{-1}$ to 1 the overshoot grows again. This is expected, since by Godunov's theorem a linear
monotone scheme is at most first-order accurate, so a \emph{nonlinear} term is needed. GAL, overshooting by
40--50\,\%, is no option either: it also fails Test~A at $\eps=10^{-6}$ and has growing modes in time
(Section~\ref{sec:time}).

\subsection{Limiters without the sensor}\label{sec:nosens}
Table~\ref{tab:all_q1t} lists all schemes on level 6 for both $\eps$; here we use the block $\eps=10^{-6}$, and the
full comparison follows in Section~\ref{sec:all}.
\begin{table}[!htbp]\centering\small
\caption{{\bf All schemes on level 6:} $\tilde Q_1$, level 6, $\gamma=10^{-2}$, $\eps=10^{-3}$ and $10^{-6}$ in
labeled blocks: Test~A $L^2$ error; Test~B range of the degrees of freedom and of $u_h$, and layer width $W$; Test~C $L^2$
error and peak ratio of $u_h$. The sensor on R1 with $\theta_0=0.05$; the R1 field is in
Appendix~\ref{app:levels} (Tests~A and B) and in Figures~\ref{fig:profx_q1t} and \ref{fig:prof_q1t_C} (Test~C). $^\dagger$: 5000
iterations reached.}\label{tab:all_q1t}
{\setlength{\tabcolsep}{3.8pt}
\begin{tabular}{llllclc}
\toprule
 & A & \multicolumn{3}{c}{B} & \multicolumn{2}{c}{C}\\
\cmidrule(lr){2-2}\cmidrule(lr){3-5}\cmidrule(lr){6-7}
scheme & $L^2$ & dofs & $u_h$ & $W$ & $L^2$ & peak\\
\midrule
\multicolumn{7}{l}{$\eps=10^{-3}$}\\[1pt]
GAL & $2.3{\cdot}10^{-5}$ & $[-0.037,1.037]$ & $[-0.131,1.131]$ & 0.266 & $2.3{\cdot}10^{-3}$ & 1.000\\
LOW & $2.8{\cdot}10^{-2}$ & $[0.000,1.000]$ & $[-0.100,1.101]$ & 0.337 & $6.5{\cdot}10^{-2}$ & 0.934\\
JMP & $5.4{\cdot}10^{-5}$ & $[-0.019,1.018]$ & $[-0.111,1.112]$ & 0.267 & $1.1{\cdot}10^{-2}$ & 1.001\\
\midrule
AFC-FCT + R1 & $1.5{\cdot}10^{-4}$ & $[-0.000,1.000]$ & $[-0.103,1.105]$ & 0.267 & $3.4{\cdot}10^{-3}$ & 0.996\\
AFC-MCL + R1 & $9.2{\cdot}10^{-5}$ & $[-0.000,1.000]$ & $[-0.104,1.105]$ & 0.267 & $3.0{\cdot}10^{-3}$ & 0.998\\
HYB-FCT + R1 & $5.4{\cdot}10^{-5}$ & $[-0.000,1.000]$ & $[-0.097,1.098]$ & 0.268 & $2.0{\cdot}10^{-2}$ & 0.962\\
HYB-MCL + R1 & $5.5{\cdot}10^{-5}$ & $[-0.000,1.000]$ & $[-0.093,1.094]$ & 0.271 & $4.9{\cdot}10^{-2}$ & 0.906\\
JSC & $7.0{\cdot}10^{-3}$ & $[-0.001,1.001]$ & $[-0.092,1.093]$ & 0.267 & $1.3{\cdot}10^{-2}$ & 0.992\\
\midrule
HYB-FCT + R1 + sensor & $5.4{\cdot}10^{-5}$ & $[-0.000,1.000]$ & $[-0.097,1.098]$ & 0.268 & $1.2{\cdot}10^{-2}$ & 0.991\\
HYB-MCL + R1 + sensor & $5.4{\cdot}10^{-5}$ & $[-0.000,1.000]$ & $[-0.093,1.095]$ & 0.270 & $1.7{\cdot}10^{-2}$ & 0.962\\
\midrule
\multicolumn{7}{l}{$\eps=10^{-6}$}\\[1pt]
GAL & $3.0{\cdot}10^{-2}$ & $[-0.410,1.513]$ & $[-0.329,1.439]$ & 0.043 & $3.0{\cdot}10^{-1}$ & 1.148\\
LOW & $3.0{\cdot}10^{-2}$ & $[0.000,1.000]$ & $[-0.100,1.101]$ & 0.296 & $1.6{\cdot}10^{-1}$ & 0.840\\
JMP & $9.3{\cdot}10^{-5}$ & $[-0.105,1.108]$ & $[-0.146,1.148]$ & 0.056 & $2.9{\cdot}10^{-2}$ & 0.969\\
\midrule
AFC-FCT + R1 & $3.9{\cdot}10^{-4}$$^\dagger$ & $[-0.000,1.000]$$^\dagger$ & $[-0.078,1.082]$$^\dagger$ & 0.041$^\dagger$ & $3.2{\cdot}10^{-2}$$^\dagger$ & 0.916$^\dagger$\\
AFC-MCL + R1 & $4.6{\cdot}10^{-4}$$^\dagger$ & $[-0.000,1.000]$$^\dagger$ & $[-0.078,1.084]$$^\dagger$ & 0.043$^\dagger$ & $2.7{\cdot}10^{-2}$$^\dagger$ & 0.924$^\dagger$\\
HYB-FCT + R1 & $9.3{\cdot}10^{-5}$ & $[-0.003,1.002]$$^\dagger$ & $[-0.094,1.095]$$^\dagger$ & 0.062$^\dagger$ & $4.6{\cdot}10^{-2}$$^\dagger$ & 0.881$^\dagger$\\
HYB-MCL + R1 & $9.6{\cdot}10^{-5}$ & $[-0.000,1.000]$ & $[-0.095,1.098]$ & 0.097 & $9.2{\cdot}10^{-2}$ & 0.805\\
JSC & $1.0{\cdot}10^{-2}$ & $[-0.012,1.012]$ & $[-0.085,1.085]$ & 0.061 & $3.9{\cdot}10^{-2}$ & 0.934\\
\midrule
HYB-FCT + R1 + sensor & $9.3{\cdot}10^{-5}$ & $[-0.002,1.002]$$^\dagger$ & $[-0.094,1.095]$$^\dagger$ & 0.062$^\dagger$ & $2.5{\cdot}10^{-2}$$^\dagger$ & 0.968$^\dagger$\\
HYB-MCL + R1 + sensor & $9.2{\cdot}10^{-5}$ & $[-0.000,1.000]$ & $[-0.095,1.098]$ & 0.090 & $3.0{\cdot}10^{-2}$ & 0.938\\
\bottomrule
\end{tabular}
}
\end{table}

MCL keeps the bounds exactly but is not more accurate than FCT: AFC-MCL + R1 loses as much as AFC-FCT + R1 in Test~A,
and HYB-MCL + R1 has the wider layer ($W=0.097$ against 0.062) and cuts more of the ridge (peak 0.805 against 0.881).
Both hybrids keep the JMP accuracy of Test~A and the degrees of freedom of Test~B in $[0,1]$ up to $3\cdot10^{-3}$. JSC
cuts the over- and undershoots to about 1\,\%, but its indicator equals one at \emph{every} extremum, so that it is 100
times less accurate than JMP in Test~A. All of them cut the smooth ridge of Test~C (peak 0.81--0.93 against 0.97 for
JMP), and this is what the sensor addresses.

\subsection{The sensor: effect of the threshold}\label{sec:thr}
The sensor is dimensionless but not independent of $h$: at the crest of Test~C its value on R1 falls from
$[0.113,0.140]$ on level 5 to $[0.045,0.048]$ on level 6, whereas at the layers of Test~B it stays of order one. A
fixed $\theta_0$ therefore releases the crest only from some level on. Table~\ref{tab:sens} varies $\theta_0$ and the
weight $\gamma_S$ of the sensor solution for HYB-MCL + R1 + sensor on levels 4--6.
\begin{table}[!htbp]\centering\small
\caption{{\bf Choice of the sensor threshold:} $\tilde Q_1$, $\eps=10^{-6}$, $\gamma=10^{-2}$, $\gamma_S=10^{-3}$ unless
given: HYB-MCL + R1 + sensor for each $\theta_0$ and level; Test~B: range of the R1 field; Test~C: peak of the
cut across the ridge at $x=1.5$ and $L^2$ error of the R1 field; crest: share of the crest $y=0.2$, $x\ge1$ with the
limiter released ($w=1$), partly released ($0<w<1$) and fully on ($w=0$), in \%.}\label{tab:sens}
\begin{tabular}{llcccc}
\toprule
 & $\theta_0$ & B: $[\min,\max]$ & C: peak & C: $L^2$ & crest (\%)\\
\midrule
$\tilde Q_1$ + R1, L4 & 0.02 & $[0,1.000]$ & 0.336 & $1.7\cdot10^{-1}$ & 0 / 0 / 100\\
 & \textbf{0.05} & $[0,1.000]$ & 0.338 & $1.7\cdot10^{-1}$ & 0 / 0 / 100\\
 & 0.1 & $[0,1.000]$ & 0.342 & $1.7\cdot10^{-1}$ & 0 / 0 / 100\\
 & 0.2 & $[0,1.000]$ & 0.437 & $1.5\cdot10^{-1}$ & 0 / 100 / 0\\
\midrule
$\tilde Q_1$ + R1, L5 & 0.02 & $[0,1.000]$ & 0.452 & $1.3\cdot10^{-1}$ & 0 / 0 / 100\\
 & \textbf{0.05} & $[0,1.000]$ & 0.515 & $1.2\cdot10^{-1}$ & 0 / 0 / 100\\
 & 0.1 & $[0,1.000]$ & 0.659 & $8.9\cdot10^{-2}$ & 0 / 100 / 0\\
 & 0.2 & $[0,1.000]$ & 0.665 & $8.6\cdot10^{-2}$ & 100 / 0 / 0\\
\midrule
$\tilde Q_1$ + R1, L6 & 0.02 & $[0,1.000]$ & 0.811 & $4.2\cdot10^{-2}$ & 0 / 0 / 100\\
 & \textbf{0.05} & $[0,1.000]$ & 0.912 & $2.5\cdot10^{-2}$ & 100 / 0 / 0\\
 & 0.1 & $[0,1.000]$ & 0.912 & $2.5\cdot10^{-2}$ & 100 / 0 / 0\\
 & 0.2 & $[0,1.000]$ & 0.912 & $2.5\cdot10^{-2}$ & 100 / 0 / 0\\
\midrule
\multicolumn{6}{l}{$\theta_0=0.05$, other $\gamma_S$:}\\
$\tilde Q_1$ + R1, L5 & $\gamma_S=0$ & $[0,1.000]$ & 0.484 & $1.3\cdot10^{-1}$ & 0 / 0 / 100\\
 & $\gamma_S=10^{-4}$ & $[0,1.000]$ & 0.439 & $1.4\cdot10^{-1}$ & 0 / 0 / 100\\
 & $\gamma_S=10^{-2}$ & $[0,1.000]$ & 0.641 & $9.6\cdot10^{-2}$ & 0 / 100 / 0\\
$\tilde Q_1$ + R1, L6 & $\gamma_S=0$ & $[0,1.000]$ & 0.698 & $6.7\cdot10^{-2}$ & 0 / 0 / 100\\
 & $\gamma_S=10^{-4}$ & $[0,1.000]$ & 0.888 & $3.1\cdot10^{-2}$ & 40 / 60 / 0\\
 & $\gamma_S=10^{-2}$ & $[0,1.000]$ & 0.912 & $2.5\cdot10^{-2}$ & 100 / 0 / 0\\
\bottomrule
\end{tabular}
\end{table}

Test~B stays in $[0,1]$ for every threshold, every $\gamma_S$ and on every level, since released edges keep the global
bounds \eqref{eq:release}; the parameters decide only how much of the peak is kept, never whether the bounds hold. With
$\theta_0=0.05$ the crest is fully limited on levels 4 and 5 and fully released on level 6 (peak 0.34, 0.52 and 0.91). A
larger threshold gains only on a level where 0.05 does not yet release the crest (0.1: peak 0.66 on level 5), and on
level 6 every $\theta_0\ge0.05$ gives 0.912; level-dependent laws $\theta_0(h)$, evaluated from the same runs, change
the peak on levels 4 and 5 only. The weight $\gamma_S$ acts like the threshold ($10^{-4}$ like a smaller one,
$10^{-2}$ like a larger one), but the jump in the sensor solution is needed: with $\gamma_S=0$ the sensor reads the
oscillating GAL solution ($[-4.8,4.8]$ in Test~C) and does not release the crest (peak 0.70 against 0.91 on level 6).
We keep $\theta_0=0.05$ and $\gamma_S=10^{-3}$ on all levels, the choice that keeps the local bounds wherever the sensor
is in doubt.

\section{Results: all schemes}\label{sec:all}
Table~\ref{tab:all_q1t} compares all schemes. The range of $u_h$ is about
$[-0.1,1.1]$ for every scheme, LOW included, and does not separate them; the degrees of freedom do. In Test~A, JMP and
the hybrids are accurate, AFC + R1 is 4--5 times worse at $\eps=10^{-6}$, and GAL fails there. In Test~B, LOW, AFC + R1
and HYB-MCL + R1 keep the degrees of freedom exactly in $[0,1]$, HYB-FCT + R1 leaves it by 0.2--0.3\,\% where its
iteration does not converge, and JMP by 10\,\%. In Test~C every limited scheme without the sensor cuts the ridge (peak
0.81--0.93), while JMP keeps 97\,\% and the hybrid with the sensor 94\,\% in $u_h$; its R1 field follows in
Subsection~\ref{sec:rec}.

\subsection{What the jump term contributes}\label{sec:gj}
Where the sensor releases the limiter, HYB returns JMP and AFC returns GAL, so the difference between the two targets is
that between JMP and GAL (Tables~\ref{tab:appA6} and \ref{tab:appB6}, Subsection~\ref{sec:q1tC}). At $\eps=10^{-6}$ GAL
is 7--385 times less accurate than JMP in Test~A, overshoots by 44--137\,\% in Test~B (JMP 15--52\,\%), overshoots the
peak of Test~C by 15\,\% on level 6, and blows up in time without a reaction term (Section~\ref{sec:time}). Only at
$\eps=10^{-3}$ from level 3 on is GAL more accurate in A, by a factor 1.4--2.6 (Table~\ref{tab:appA3}).

\subsection{Recommended scheme}\label{sec:rec}
For the log-conformation stress we use JMP: the positive definiteness of the conformation tensor comes from the
representation, and the right-hand side of the stress equation has terms of both signs, so that already the continuous
problem has no maximum principle, which even the well-balanced MCL of~\cite{KKJ24} only inherits
(Section~\ref{sec:guarantee}). For a scalar that must stay in its bounds, we recommend HYB-MCL + R1 + sensor with
$\theta_0=0.05$. Table~\ref{tab:rec} compares it with JMP at $\eps=10^{-6}$, where the limiters differ; at
$\eps=10^{-3}$ they nearly agree.
\begin{table}[!htbp]\centering\small
\caption{{\bf Recommended scheme:} $\tilde Q_1$, level 6, $\eps=10^{-6}$, $\gamma=10^{-2}$, $\theta_0=0.05$:
HYB-MCL + R1 + sensor against JMP; the runs of Table~\ref{tab:all_q1t}.}\label{tab:rec}
\begin{tabular}{llcc}
\toprule
test & quantity & HYB-MCL + R1 + sensor & JMP\\
\midrule
A & $L^2$ error of $u_h$ & $9.2\cdot10^{-5}$ & $9.3\cdot10^{-5}$\\
\midrule
B & range of the degrees of freedom & $[0,\,1]$ & $[-0.105,\,1.108]$\\
  & range of the R1 field & $[0,\,1]$ & $[-0.078,\,1.085]$\\
  & range of $u_h$ & $[-0.095,\,1.098]$ & $[-0.146,\,1.148]$\\
  & layer width $W$ of $u_h$ & 0.090 & 0.056\\
\midrule
C & $L^2$ error of the R1 field & $2.45\cdot10^{-2}$ & $2.48\cdot10^{-2}$\\
  & peak ratio of the R1 field & 0.967 & 0.969\\
  & range of the R1 field & $[0,\,1.000]$ & $[-0.045,\,1.000]$\\
  & $L^2$ error of $u_h$ & $3.0\cdot10^{-2}$ & $2.9\cdot10^{-2}$\\
  & peak ratio of $u_h$ & 0.938 & 0.969\\
\bottomrule
\end{tabular}
\end{table}

It is the only scheme of the study that combines three properties. Firstly, it is provably bound-preserving at a converged solution for a problem without source, and keeps one bound for a load vector of one sign (Proposition~\ref{prop:hyb}): in Test~B its degrees of freedom and its R1 field stay exactly in $[0,1]$ on every level and
for every threshold, and in Test~C, whose source changes sign, they do so from level 2 on
(Section~\ref{sec:guarantee}). Secondly, it has the accuracy of JMP in Test~A. Thirdly, in Test~C its R1 field has the
accuracy and the peak of JMP without the undershoot of JMP ($-0.045$). The price is a wider layer ($W=0.090$ against
0.056), and $u_h$ itself still reaches $[-0.095,1.098]$, the floor of the negative basis functions that every limited
scheme shares. We use MCL because HYB-FCT + R1 + sensor does not converge in Test~B on levels 4--6, and the sensor on
R1 because on the edge values it stalls (Subsection~\ref{sec:stall}). No other scheme passes all three tests: JMP
overshoots by 10\,\%, AFC + R1 loses accuracy in A and cuts the ridge, and JSC is 100 times less accurate in A. In
Section~\ref{sec:q1t}, we look closer at the hybrid on R1, in the solver and at the ridge.

\section{The hybrid on R1: solver and ridge}\label{sec:q1t}
In this section, we look closer at the hybrid on R1, in the solver (Subsection~\ref{sec:q1tsolv}) and at the ridge of
Test~C (Subsection~\ref{sec:q1tC}).

\subsection{The sensor on R1 in the solver}\label{sec:q1tsolv}
HYB-MCL + R1 + sensor is the only $\tilde Q_1$ scheme of Table~\ref{tab:all_q1t} that is good in all three tests at
both $\eps$. At $\eps=10^{-3}$, where JMP is nearly bounded at the ridge (R1 field down to $-0.004$), keeping the global
bounds costs accuracy: the R1 field has the error $1.5\cdot10^{-2}$ against $9.1\cdot10^{-3}$ for JMP, and the peak
0.971 against 0.993. With FCT the sensor on R1 gives the same in Tests~A and C, but in Test~B at $\eps=10^{-6}$ the
iteration stops at 5000 iterations on levels 4--6 (degrees of freedom within 0.004 of $[0,1]$), where HYB-MCL + R1 +
sensor converges in 206 and 310 iterations on levels 4 and 5.

We also tested whether the global nonlinear solve can be avoided (HYB-MCL + R1 + sensor, $\eps=10^{-6}$, levels 1--6,
Tests~A--C). Firstly, computing the sensor from $u_{\rm JMP}$ ($\gamma_S=\gamma$) instead of $u_S$ marks more edges
smooth and leaves Tests~A--C unchanged (level 6: Test~A $9.2\cdot10^{-5}$; Test~C, R1 field, $2.47\cdot10^{-2}$ against
$2.45\cdot10^{-2}$), but only because the layer of Test~B spans the range of the data, where the global and the local
bounds coincide. With the inflow data 1 ($y<0.1$), 0 and 0.5 ($y>0.3$), whose upper layer runs from 0 to 0.5 inside
the global bounds $[0,1]$, the degrees of freedom overshoot 0.5 by $0.029$ on level 6 (JMP $0.054$), against $0.0025$
with $u_S$; releasing the local bounds only, the same sensor loses the bounds already in Test~B ($-0.045$ on level 6).
Secondly, starting the nonlinear solve from $u_{\rm JMP}$ instead of the LOW solution saves a third of the iterations
in Test~A on level 6 (174 against 262), but little at layers (Test~B: 350 against 355). Consequently, the cost of the
hybrid is the limiting of the layer edges itself, not the global solve, and the sensor must see the lightly stabilized
solution. A repair decoupled from the global problem is left to future work.

\subsection{The ridge on \texorpdfstring{$\tilde Q_1$}{Q1\textasciitilde}}\label{sec:q1tC}
Table~\ref{tab:q1t_C} gives the ridge of Test~C on all levels for the reference schemes and the hybrids with the
sensor.
\begin{table}[!htbp]\centering\small
\caption{{\bf Test C, accuracy and peak at the ridge:} $\tilde Q_1$, $\eps=10^{-6}$, $\gamma=10^{-2}$ unless
given: $L^2$ error and peak ratio \eqref{eq:peak} of $u_h$ over the wake $x\ge1$, in labeled blocks; the sensor on R1 with $\theta_0=0.05$;
the R1 field across and along the ridge is in Figures~\ref{fig:profx_q1t} and \ref{fig:prof_q1t_C}. $^\dagger$: 5000
iterations reached.}\label{tab:q1t_C}
\setlength{\tabcolsep}{4pt}\begin{tabular}{lcccccc}
\toprule
level & 1 & 2 & 3 & 4 & 5 & 6\\
\midrule
\multicolumn{7}{l}{$L^2$ error}\\[1pt]
best approximation & $1.08{\cdot}10^{-1}$ & $1.34{\cdot}10^{-1}$ & $3.92{\cdot}10^{-2}$ & $1.72{\cdot}10^{-2}$ & $4.65{\cdot}10^{-3}$ & $1.05{\cdot}10^{-3}$\\
GAL & $1.88{\cdot}10^{-1}$ & $2.76{\cdot}10^{-1}$ & $7.16{\cdot}10^{-2}$ & $9.61{\cdot}10^{-2}$ & $8.04{\cdot}10^{-2}$ & $2.97{\cdot}10^{-1}$\\
AFC-FCT + R1 & $1.79{\cdot}10^{-1}$ & $2.51{\cdot}10^{-1}$ & $1.97{\cdot}10^{-1}$ & $1.47{\cdot}10^{-1}$$^\dagger$ & $7.74{\cdot}10^{-2}$$^\dagger$ & $3.25{\cdot}10^{-2}$$^\dagger$\\
AFC-MCL + R1 & $1.80{\cdot}10^{-1}$ & $2.50{\cdot}10^{-1}$ & $1.97{\cdot}10^{-1}$ & $1.45{\cdot}10^{-1}$ & $7.50{\cdot}10^{-2}$$^\dagger$ & $2.74{\cdot}10^{-2}$$^\dagger$\\
HYB-FCT + R1 + sensor & $1.96{\cdot}10^{-1}$ & $2.47{\cdot}10^{-1}$ & $2.00{\cdot}10^{-1}$ & $1.55{\cdot}10^{-1}$ & $9.80{\cdot}10^{-2}$$^\dagger$ & $2.55{\cdot}10^{-2}$$^\dagger$\\
HYB-MCL + R1 + sensor & $2.04{\cdot}10^{-1}$ & $2.51{\cdot}10^{-1}$ & $2.10{\cdot}10^{-1}$ & $1.77{\cdot}10^{-1}$ & $1.21{\cdot}10^{-1}$ & $3.01{\cdot}10^{-2}$\\
JMP $\gamma=10^{-2}$ & $2.14{\cdot}10^{-1}$ & $2.43{\cdot}10^{-1}$ & $1.93{\cdot}10^{-1}$ & $1.40{\cdot}10^{-1}$ & $7.85{\cdot}10^{-2}$ & $2.87{\cdot}10^{-2}$\\
JMP $\gamma=2{\cdot}10^{-2}$ & $2.06{\cdot}10^{-1}$ & $2.46{\cdot}10^{-1}$ & $2.02{\cdot}10^{-1}$ & $1.53{\cdot}10^{-1}$ & $9.47{\cdot}10^{-2}$ & $3.99{\cdot}10^{-2}$\\
\midrule
\multicolumn{7}{l}{peak ratio}\\[1pt]
GAL & 0.237 & 0.420 & 0.793 & 1.186 & 1.121 & 1.148\\
AFC-FCT + R1 & 0.597 & 0.391 & 0.407 & 0.644$^\dagger$ & 0.829$^\dagger$ & 0.916$^\dagger$\\
AFC-MCL + R1 & 0.632 & 0.394 & 0.407 & 0.616 & 0.815$^\dagger$ & 0.924$^\dagger$\\
HYB-FCT + R1 + sensor & 0.799 & 0.412 & 0.431 & 0.594 & 0.746$^\dagger$ & 0.968$^\dagger$\\
HYB-MCL + R1 + sensor & 0.899 & 0.408 & 0.395 & 0.577 & 0.718 & 0.938\\
JMP $\gamma=10^{-2}$ & 1.115 & 0.394 & 0.482 & 0.659 & 0.855 & 0.969\\
JMP $\gamma=2{\cdot}10^{-2}$ & 0.967 & 0.388 & 0.444 & 0.624 & 0.803 & 0.945\\
\bottomrule
\end{tabular}

\end{table}

\begin{figure}[!htbp]\centering
\input{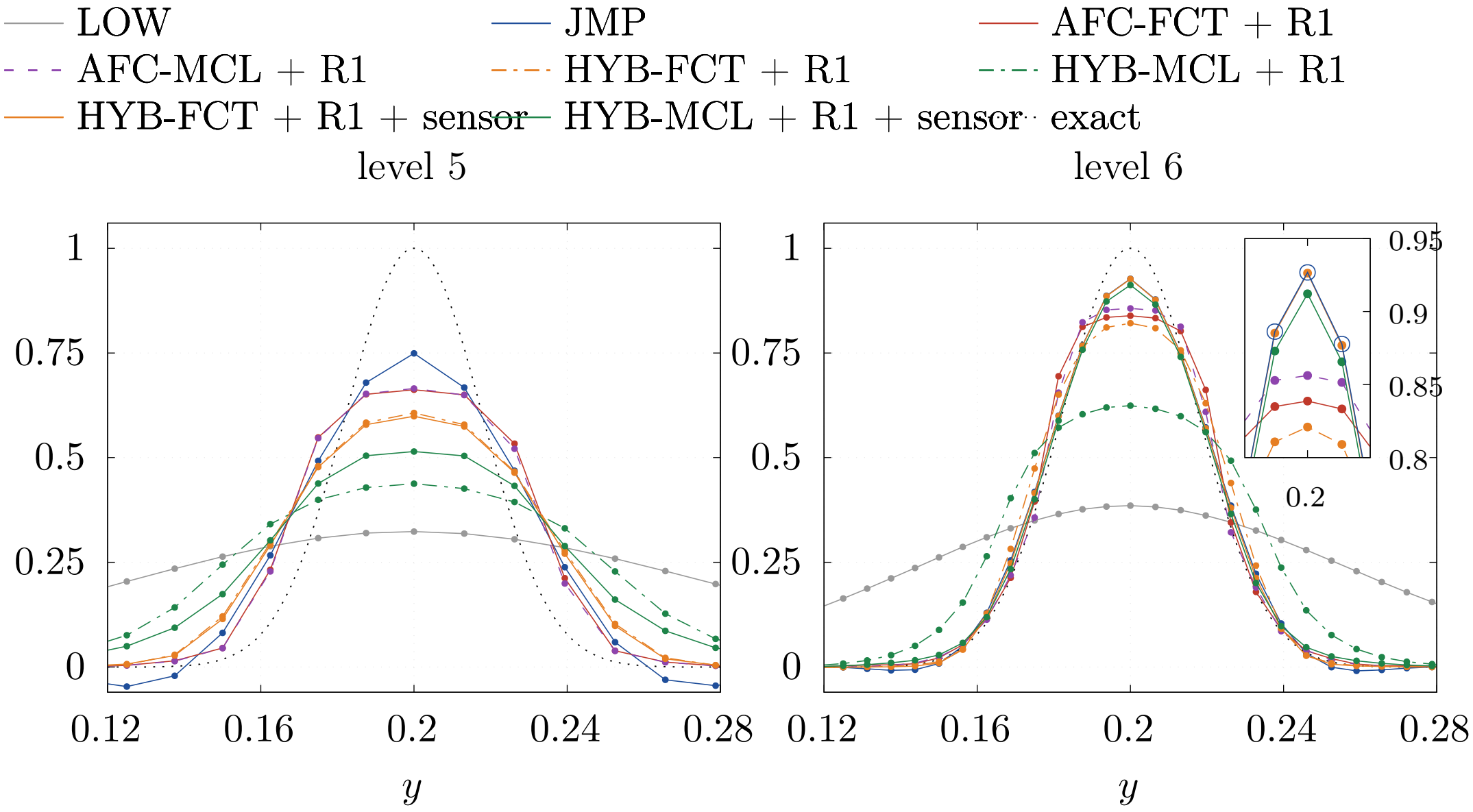}
\caption{{\bf Test C across the ridge:} $\tilde Q_1$, $\eps=10^{-6}$, $\gamma=10^{-2}$: the R1 field of each scheme where
the cut $x=1.5$ crosses the element edges, levels 5 and 6; ``exact'' is $u=\Phi(\psi(1.5,y))$.
Dash-dotted: the hybrid without the sensor (target $G_J$). HYB-FCT + R1 + sensor: 5000 iterations reached. Inset: the peak on
level 6; JMP (open circles) coincides with HYB-FCT + R1 + sensor.}\label{fig:profx_q1t}
\end{figure}

\begin{figure}[!htbp]\centering
\input{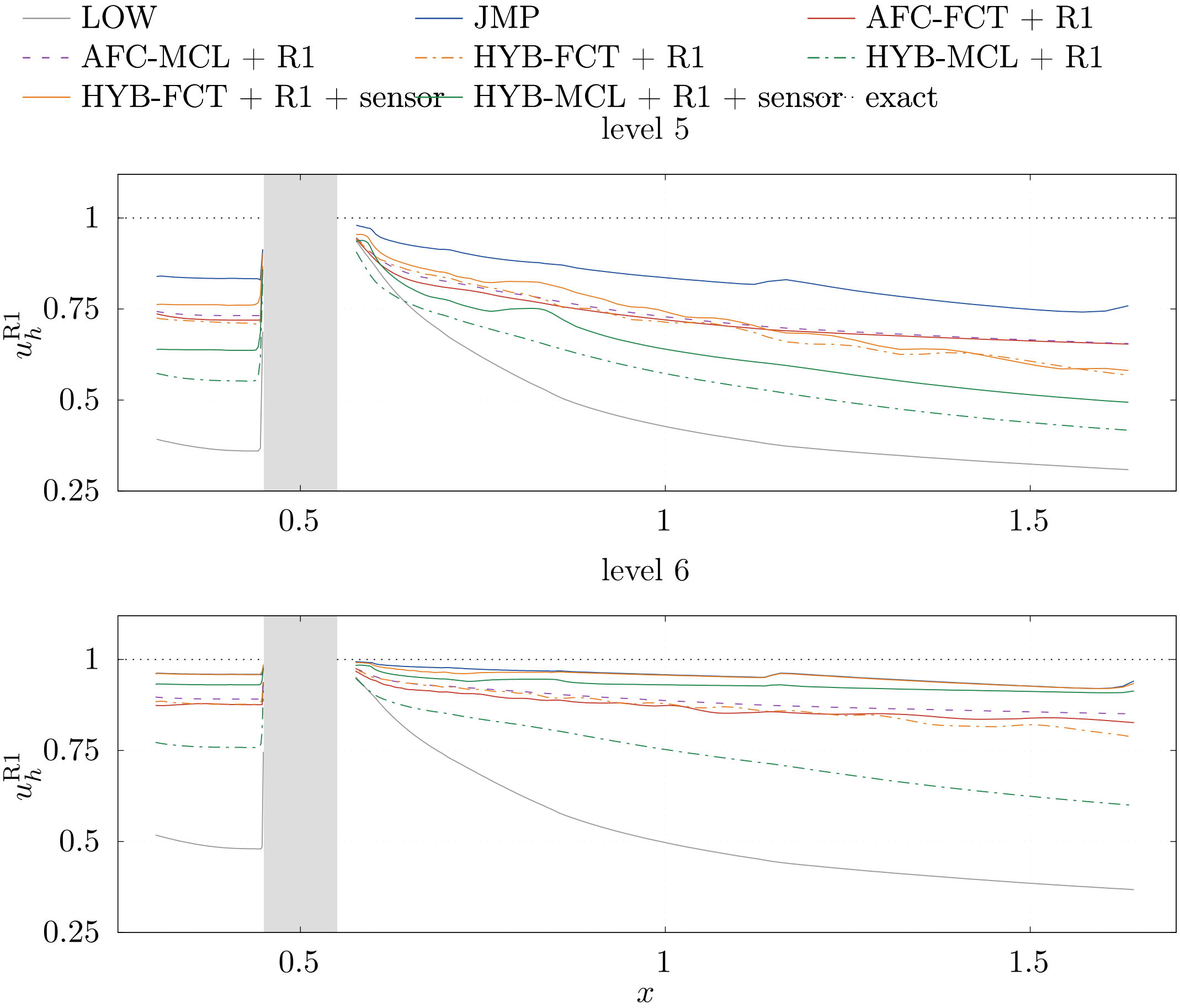}
\caption{{\bf Test C, crest of the ridge:} $\tilde Q_1$, $\eps=10^{-6}$, $\gamma=10^{-2}$: the R1 field of each scheme
along the crest $y=0.2$ (exact value 1), levels 5 and 6; gray: the cylinder. Dash-dotted: the hybrid without
the sensor (target $G_J$). HYB-FCT + R1 + sensor: 5000 iterations reached.}\label{fig:prof_q1t_C}
\end{figure}

Up to level 5 no scheme resolves the ridge (peak ratios 0.24--1.2). On level 6 JMP and HYB-FCT + R1 + sensor
(iteration stopped) keep 97\,\% of the peak, HYB-MCL + R1 + sensor 94\,\%, AFC + R1 92\,\%, and GAL overshoots by
15\,\%. Figures~\ref{fig:profx_q1t} and \ref{fig:prof_q1t_C} show the R1 field across the ridge at $x=1.5$ and along
the crest $y=0.2$.

Across the ridge the values at the cut lie below the peak ratios, which take the largest $u_h$ over the whole wake. On
level 5 the hybrid with the sensor keeps less of the peak than AFC + R1 (HYB-MCL + R1 + sensor 0.52, AFC + R1 0.66,
JMP 0.75); only on level 6 does it come close to JMP (0.91 against 0.93, AFC + R1 0.84--0.86). The frozen sensor
explains this: on level 5 every edge on the crest has $\theta\in[0.112,0.138]$, above $2\theta_0$, so that the limiter
stays fully on along the ridge, while on level 6 $\theta\in[0.044,0.049]$ and the limiter is released along the whole
crest. Without the sensor (dash-dotted) the hybrid keeps less of the peak than AFC + R1 with the same limiter (level 6:
HYB-FCT + R1 0.82, HYB-MCL + R1 0.62), and the sensor lifts them to 0.93 and 0.91. On the cut, the R1 field of JMP
undershoots ($-0.046$ on level 5, $-0.009$ on level 6), whereas those of the limited schemes stay in $[0,1]$ with MCL
and within $6\cdot10^{-4}$ of it with FCT, whose iterations stop at 5000.

Along the crest in the wake on level 6, the edge means lie in $[0.90,0.96]$ for JMP, $[0.89,0.94]$ for HYB-MCL + R1 +
sensor, $[0.83,0.89]$ for AFC + R1 and $[0.37,0.50]$ for LOW, and all limited schemes decay slowly downstream. The R1
field follows these values within 0.01 on $1\le x\le1.6$ for LOW and the limited schemes (JMP: 0.017) and shows no
element-scale oscillation up to the outflow. There the Dirichlet data fix only edge means, so that the discrete ridge
is not forced back to 1 (R1 field 0.76--0.94 and $u_h$ 0.94--0.99 at $x=2.5$, $y=0.2$); we have no run with a natural
outflow on $\tilde Q_1$ that would separate this effect.

Lastly, Table~\ref{tab:lim} repeats the limiters without the sensor at the default weight $\gamma=2\cdot10^{-2}$
(Subsection~\ref{sec:fair}).
\begin{table}[!htbp]\centering\small
\caption{{\bf Limiters at the default weight:} $\tilde Q_1$, level 6, $\eps=10^{-6}$, $\gamma=2\cdot10^{-2}$: AFC + R1
and HYB + R1 without the sensor, FCT and MCL, against JMP; Test~A $L^2$ error, Test~B range of $u_h$ and layer
width $W$, Test~C $L^2$ error and peak ratio of $u_h$. $^\dagger$: 5000 iterations reached.}\label{tab:lim}
\begin{tabular}{lclccc}
\toprule
 & A & \multicolumn{2}{c}{B} & \multicolumn{2}{c}{C}\\
\cmidrule(lr){2-2}\cmidrule(lr){3-4}\cmidrule(lr){5-6}
scheme ($\gamma=2\cdot10^{-2}$) & $L^2$ & $[\min u_h,\max u_h]$ & $W$ & $L^2$ & peak\\
\midrule
AFC-FCT + R1 & $3.91{\cdot}10^{-4}$$^\dagger$ & $[-0.078,1.082]$$^\dagger$ & 0.041$^\dagger$ & $3.25{\cdot}10^{-2}$$^\dagger$ & 0.916$^\dagger$\\
AFC-MCL + R1 & $4.56{\cdot}10^{-4}$$^\dagger$ & $[-0.078,1.084]$$^\dagger$ & 0.043$^\dagger$ & $2.74{\cdot}10^{-2}$$^\dagger$ & 0.924$^\dagger$\\
HYB-FCT + R1 & $1.03{\cdot}10^{-4}$ & $[-0.094,1.095]$$^\dagger$ & 0.071$^\dagger$ & $5.82{\cdot}10^{-2}$$^\dagger$ & 0.855$^\dagger$\\
HYB-MCL + R1 & $1.07{\cdot}10^{-4}$ & $[-0.087,1.088]$ & 0.108 & $1.06{\cdot}10^{-1}$ & 0.804\\
JMP & $1.03{\cdot}10^{-4}$ & $[-0.127,1.128]$ & 0.065 & $3.99{\cdot}10^{-2}$ & 0.945\\
\bottomrule
\end{tabular}

\end{table}

The picture of Table~\ref{tab:all_q1t} holds at the larger weight: AFC + R1 loses the accuracy of Test~A, the hybrids
keep it, and without the sensor every limited scheme cuts the ridge, the hybrid with MCL most (peak 0.804).
Summarizing, the ridge is the case in which the sensor matters: without it every limited scheme cuts the peak, and with
it the hybrid comes close to JMP from level 6 on, bounded. In Section~\ref{sec:time}, we turn to the stability in time.

\section{Stability in time (coercive): Test~C in time}\label{sec:time}
In this section, we march Test~C in time from $u=0$ with the fractional-step
$\theta$-scheme and $k=0.01$ (Subsection~\ref{sec:tests}); the case $c_0>0$ follows in Section~\ref{sec:prod}. At
$\eps=10^{-6}$, GAL on $\tilde Q_1$ blows up on every level ($t=2.12$, 1.95, 1.38, 1.26 and 1.34 on levels 1--5), with a
growth rate increasing under refinement, whereas every jump weight, from $\gamma=10^{-2}$ to 1, reaches the steady
state.
So on $\tilde Q_1$ the transport term alone already has growing modes. Indeed, coercivity of the continuous form,
\begin{equation}\label{eq:coer}
  a(u,u)=\eps\,|u|_1^2\qquad\text{for }\nabla\cdot\bb=0,
\end{equation}
does not carry over to the nonconforming discrete convection form, which is not energy-neutral
(Section~\ref{sec:methods}), and the jump term restores it. This is the scalar counterpart of a long-standing
observation in flow problems, that $\tilde Q_1$ needs edge-oriented stabilization~\cite{OT06,TO07}, which is the reason
why the jump term is used in all our $\tilde Q_1$ solvers, the viscoelastic one included. In the following
Section~\ref{sec:prod}, we add a reaction term of the wrong sign.

\section{Beyond the theory: a production term (Test~D, \texorpdfstring{$c_0>0$}{c0>0})}\label{sec:prod}
With $c_0>0$ the problem is coercive only in a weighted norm (Subsection~\ref{sec:tests}) and lies outside the AFC
theory~\cite{BJK16}: the low-order operator is no M-matrix, and neither the existence of a discrete solution nor a
discrete maximum principle is covered. Bounds are therefore not required here, and this section does not enter the
comparison of bounds. It asks which schemes keep the time march stable, and how this changes once the mesh resolves the
reaction region. For CIP, Burman~\cite{Bur14} proves existence and optimal convergence on fine enough meshes, under a
condition that tightens with the strength of the reaction; no such result exists for GAL, and we know of none for AFC.
Test~D models the stress where the stretching outweighs the relaxation. For the upper-convected stress equation
\begin{equation}\label{eq:ucm}
  \lambda\bigl(\partial_t\sigma+\mathbf u\cdot\nabla\sigma-\nabla\mathbf u\,\sigma-\sigma\nabla\mathbf u^T\bigr)+\sigma=\dots
\end{equation}
with $\nabla\cdot\mathbf u=0$, the rotation part drops out of $(\cdot,\sigma)$, and
\begin{equation}\label{eq:ucmcoer}
  (\nabla\mathbf u\,\sigma+\sigma\nabla\mathbf u^T,\sigma)=2(D\sigma,\sigma)\le2e_{\max}(D)\,\|\sigma\|^2,
\end{equation}
so that the form is coercive only where the local Weissenberg number $\mathrm{Wi}_K=\lambda\,e_{\max}(D)$ stays below $1/2$.

We first march the linear schemes with the fractional-step $\theta$-scheme of Section~\ref{sec:time} ($\eps=10^{-6}$,
levels 1--5). GAL blows up on every level, at $t=0.93$--$1.97$ for $c_0=20$ and $t=0.35$--$0.77$ for $c_0=50$. With
$k$ halved and quartered the blow-up time moves by at most 0.042, while the growth rate (18--40) increases under
refinement, so the instability comes from the fine scales of the spatial operator, not from the time step. JMP with
$\gamma=10^{-2}$ and $2\cdot10^{-2}$ blows up only on level 1 at $c_0=50$ ($t=3.75$ and 27.84); $\gamma=0.1$ and 1
reach the steady state everywhere, but only $\gamma=1$ is close to the exact solution ($\max u_h$ between 2 and 9 for
$\gamma\le2\cdot10^{-2}$ on the finer levels, about 4 for $\gamma=0.1$ on level 4; exact 1).

\subsection{The limited hybrid in time}\label{sec:tdh}
\newcommand\tdhlevel{6}

The limiter is solved to convergence in every step, so that the limited schemes use \emph{implicit Euler with lumped
mass} $M_L$ (row sums),
\begin{equation}\label{eq:beul}
  (M_L/k+S)\,u^{n+1}=M_Lu^n/k+f+F(u^{n+1}),
\end{equation}
with $F$ the limited antidiffusive flux; GAL and JMP use implicit Euler with the consistent mass $M$ and $F=0$. We take
$k=0.01$ and march to $t=50$ with the stopping rules of Section~\ref{sec:time}; the steady states reached agree with
the steady solves. These runs keep the global bounds, but the sensor reads R1 with the weights $|e|^{-1}$ and without
the mass correction \eqref{eq:caas}; in the steady Test~C on level 6 this changes neither $u_h$ (to three digits) nor
the peak ratio of R1 (0.968 against 0.967). Table~\ref{tab:tdh} gives the outcome per level, and
Table~\ref{tab:tdh_fine} the errors and the cost on level~\tdhlevel.
\begin{figure}[!htbp]\centering
\input{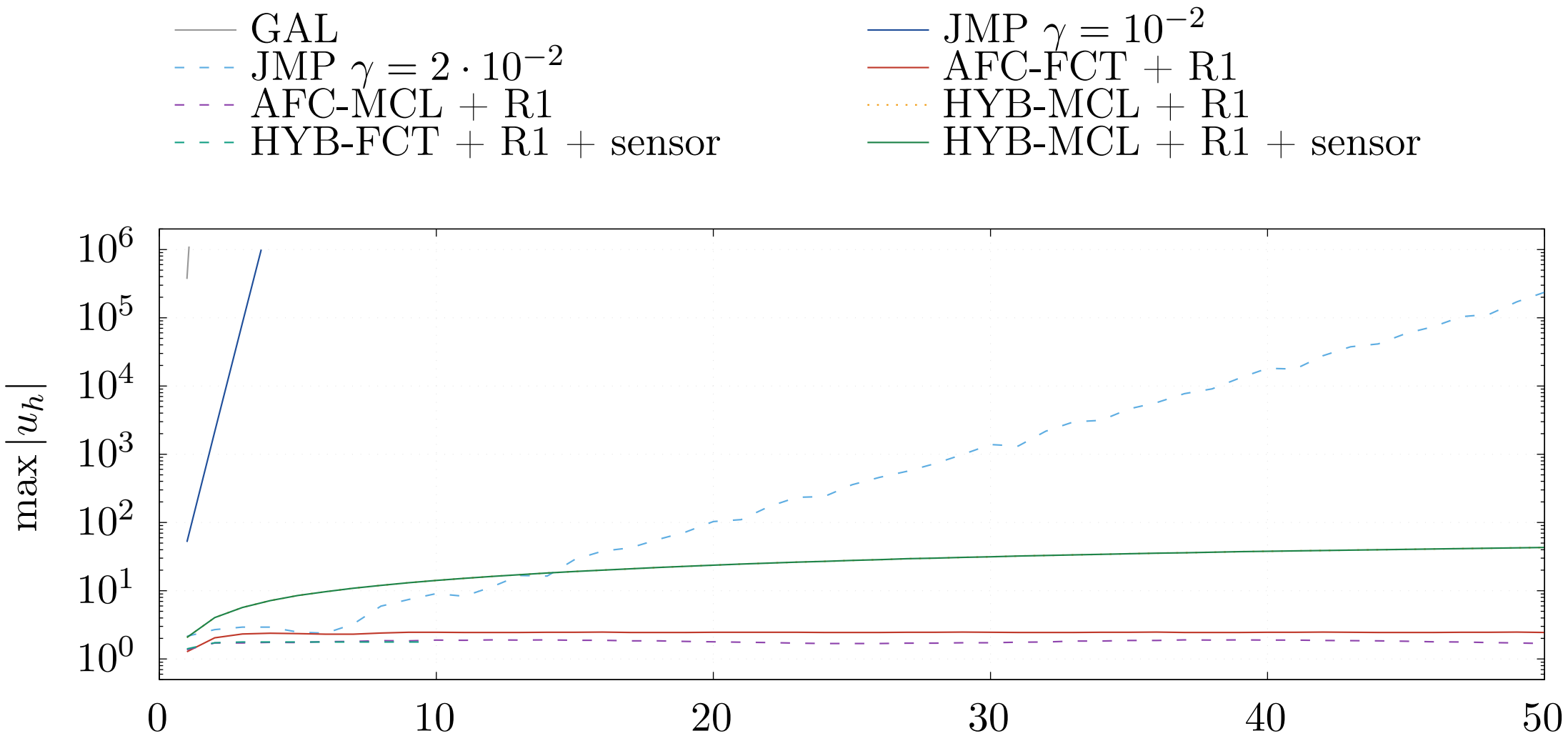}
\caption{{\bf Test D, growth in time:} $\tilde Q_1$, level~1, $\eps=10^{-6}$, $\gamma=10^{-2}$ unless stated,
$c_0=50$, implicit Euler (mass lumped for the limited schemes only), $k=0.01$: $\max|u_h|$ over time, every unit time,
up to the blow-up ($|u|>10^6$) or the steady state.}\label{fig:td}
\end{figure}
\begin{figure}[!htbp]\centering
\input{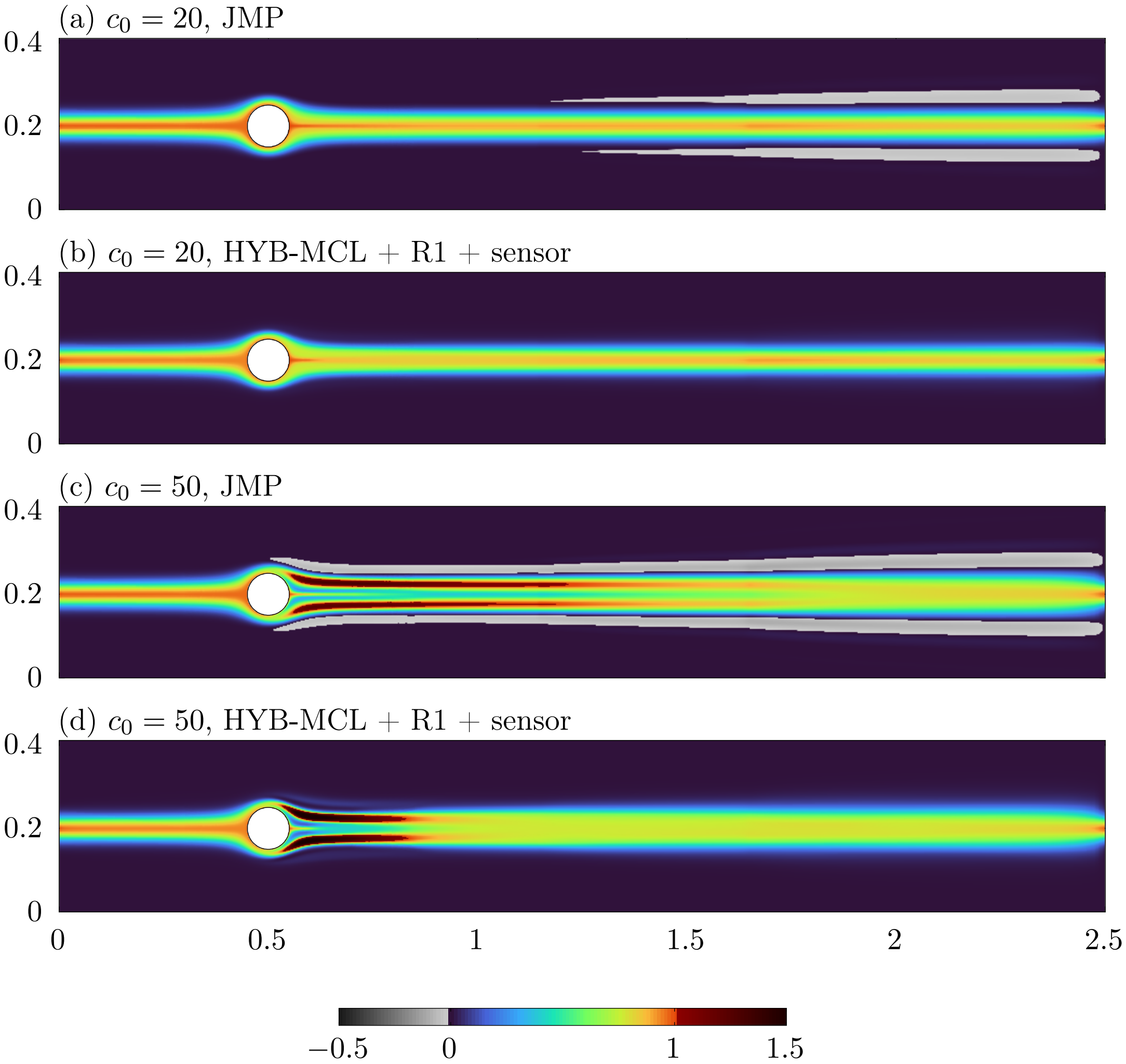}
\caption{{\bf Test D, solutions after the time march:} $\tilde Q_1$, level~6, $\eps=10^{-6}$, $\gamma=10^{-2}$: the R1
field on a $9\times9$ sub-grid per element; (a), (b) $c_0=20$, (c), (d) $c_0=50$; (a), (c) JMP, (b), (d)
HYB-MCL + R1 + sensor. Color: $[0,1]$ as in Figure~\ref{fig:setup}; below $-0.01$
gray (darker = more negative), above $1.01$ dark red to black, clipped to $[-0.5,1.5]$. Exact solution: Figure~\ref{fig:setup}(d);
reaction band: Figure~\ref{fig:setup}(e).}\label{fig:tdsol}
\end{figure}
\begin{table}[!htbp]\centering\small
\caption{{\bf Test D, hybrid schemes in time:} $\tilde Q_1$, implicit Euler (mass lumped for the limited schemes
only), $k=0.01$, per level:
blow-up time (bold), r (no blow-up, not steady at $t=50$), otherwise the smallest degree of freedom $\min_iu_i$ of
the steady state (exact solution in $[0,1]$); --: no result. $^\dagger$: time steps stopped at the iteration cap (33 at $c_0=20$; 5 and 2758 of 5000 at $c_0=50$, levels 4 and 5); $^\ast$: not steady by $\max|\partial_tu_h|<10^{-8}$ at
$t=50$ ($|\partial_tu_h|$ levels off at $2\cdot10^{-7}$ from $t\approx9$ on, $\min_iu_i$ of $t=9$).}\label{tab:tdh}
\begin{tabular}{lcrrrrrr}
\toprule
scheme & $\gamma$ & L1 & L2 & L3 & L4 & L5 & L6\\
\midrule
\multicolumn{8}{l}{$c_0=20$, $\eps=$ $10^{-3}$}\\
\midrule
GAL & -- & \textbf{2.58} & \textbf{13.41} & $-0.080$ & $-0.020$ & $-0.002$ & $-0.000$\\
JMP & $10^{-2}$ & $-0.612$ & $-0.064$ & $-0.046$ & $-0.034$ & $-0.021$ & $-0.003$\\
JMP & $2{\cdot}10^{-2}$ & $-0.370$ & $-0.071$ & $-0.048$ & $-0.037$ & $-0.023$ & $-0.005$\\
AFC-FCT + R1 & -- & $-0.336$ & $-0.074$ & $-0.021$ & $-0.004$ & $-0.000$ & $-0.000$\\
AFC-MCL + R1 & -- & $-0.389$ & $-0.064$ & $-0.017$ & $-0.002$ & $-0.000$ & $-0.000$\\
HYB-FCT + R1 + sensor & $10^{-2}$ & $-0.172$ & $-0.046$ & $-0.035$ & $-0.002$ & $-0.000$ & $-0.000$\\
HYB-MCL + R1 & $10^{-2}$ & $-0.236$ & $-0.041$ & $-0.036$ & $-0.005$ & $-0.001$ & $-0.000$\\
HYB-MCL + R1 + sensor & $10^{-2}$ & $-0.236$ & $-0.041$ & $-0.036$ & $-0.005$ & $-0.001$ & $-0.000$\\
HYB-MCL + R1 + sensor & $2{\cdot}10^{-2}$ & $-0.080$ & $-0.034$ & $-0.031$ & $-0.006$ & $-0.001$ & $-0.000$\\
\midrule
\multicolumn{8}{l}{$c_0=20$, $\eps=$ $10^{-6}$}\\
\midrule
GAL & -- & \textbf{2.06} & \textbf{1.74} & \textbf{1.22} & \textbf{0.94} & \textbf{0.85} & \textbf{1.10}\\
JMP & $10^{-2}$ & $-0.704$ & $-0.271$ & $-0.198$ & $-0.095$ & $-0.069$ & $-0.041$\\
JMP & $2{\cdot}10^{-2}$ & $-0.368$ & $-0.088$ & $-0.056$ & $-0.108$ & $-0.073$ & $-0.047$\\
AFC-FCT + R1 & -- & $-0.115$ & r & $-0.033$ & r & r$^\dagger$ & --\\
AFC-MCL + R1 & -- & $-0.104$ & $-0.045$ & $-0.036$ & $-0.004$ & r & --\\
HYB-FCT + R1 + sensor & $10^{-2}$ & $-0.147$ & $-0.029$ & $-0.041$ & $-0.004$ & $-0.003$ & $-0.003$\\
HYB-MCL + R1 & $10^{-2}$ & $-0.189$ & $-0.029$ & $-0.041$ & $-0.008$ & $-0.001$ & $-0.000$\\
HYB-MCL + R1 + sensor & $10^{-2}$ & $-0.189$ & $-0.029$ & $-0.041$ & $-0.007$ & $-0.001$ & $-0.000$\\
HYB-MCL + R1 + sensor & $2{\cdot}10^{-2}$ & $-0.087$ & $-0.030$ & $-0.036$ & $-0.011$ & $-0.001$ & $-0.000$\\
\midrule
\multicolumn{8}{l}{$c_0=50$, $\eps=$ $10^{-3}$}\\
\midrule
GAL & -- & \textbf{1.66} & \textbf{4.80} & $-0.194$ & $-0.020$ & $-0.002$ & $-0.000$\\
JMP & $10^{-2}$ & \textbf{6.52} & $-0.283$ & $-0.074$ & $-0.024$ & $-0.003$ & $-0.000$\\
JMP & $2{\cdot}10^{-2}$ & $-0.423$ & $-0.167$ & $-0.121$ & $-0.030$ & $-0.005$ & $-0.000$\\
AFC-FCT + R1 & -- & $-0.296$ & $-0.231$ & $-0.306$ & $-0.005$ & $-0.001$ & $-0.000$\\
AFC-MCL + R1 & -- & r & r & $-0.795$ & $-0.004$ & $-0.000$ & $-0.000$\\
HYB-FCT + R1 + sensor & $10^{-2}$ & $-0.357$ & $-0.090$ & $-0.249$ & $-0.005$ & $-0.001$ & $-0.000$\\
HYB-MCL + R1 & $10^{-2}$ & $-0.800$ & $-0.079$ & $-0.036$ & $-0.009$ & $-0.002$ & $-0.000$\\
HYB-MCL + R1 + sensor & $10^{-2}$ & $-0.800$ & $-0.080$ & $-0.036$ & $-0.367$ & $-0.002$ & $-0.000$\\
HYB-MCL + R1 + sensor & $2{\cdot}10^{-2}$ & $-0.259$ & $-0.077$ & $-0.031$ & $-0.252$ & $-0.002$ & $-0.000$\\
\midrule
\multicolumn{8}{l}{$c_0=50$, $\eps=$ $10^{-6}$}\\
\midrule
GAL & -- & \textbf{1.07} & \textbf{0.98} & \textbf{0.43} & \textbf{0.30} & \textbf{0.27} & \textbf{0.29}\\
JMP & $10^{-2}$ & \textbf{3.68} & $-4.409$ & $-8.992$ & $-6.267$ & $-2.163$ & $-0.110$\\
JMP & $2{\cdot}10^{-2}$ & r & $-1.847$ & $-5.417$ & $-5.959$ & $-2.744$ & $-0.137$\\
AFC-FCT + R1 & -- & r & $-0.163$ & $-0.044$ & r$^\dagger$ & r$^\dagger$ & --\\
AFC-MCL + R1 & -- & r & $-0.095$ & $-1.584$ & $-3.369^\ast$ & r & --\\
HYB-FCT + R1 + sensor & $10^{-2}$ & $-0.430$ & $-0.066$ & $-0.051$ & $-5.637$ & $-2.504$ & $-0.060$\\
HYB-MCL + R1 & $10^{-2}$ & r & $-0.057$ & $-0.889$ & $-3.656$ & $-4.075$ & $-1.650$\\
HYB-MCL + R1 + sensor & $10^{-2}$ & r & $-0.055$ & $-0.910$ & $-3.578$ & $-3.083$ & $-0.000$\\
HYB-MCL + R1 + sensor & $2{\cdot}10^{-2}$ & $-0.328$ & $-0.061$ & $-0.043$ & $-0.884$ & $-2.735$ & $-0.000$\\
\bottomrule
\end{tabular}

\end{table}
\begin{table}[!htbp]\centering\small
\caption{{\bf Test D, steady state of the hybrid schemes:} as Table~\ref{tab:tdh}, level~\tdhlevel: $L^2$ error, peak
ratio and smallest degree of freedom $\min_iu_i$ of the steady state, nonlinear iterations per time step of the limited schemes, and wall time of the whole march over that of JMP with the same
$\gamma$ (GAL: $\gamma=10^{-2}$) in the same run; AFC + R1 at $\eps=10^{-6}$: no level-6 run (Table~\ref{tab:tdh}).}\label{tab:tdh_fine}
\begin{tabular}{lcrrrrr}
\toprule
scheme & $\gamma$ & $L^2$ & peak & $\min u_h$ & it./step & wall/JMP\\
\midrule
\multicolumn{7}{l}{$c_0=20$, $\eps=$ $10^{-3}$}\\
\midrule
GAL & -- & 0.002 & 1.001 & $-0.0002$ & -- & 0.87\\
JMP & $10^{-2}$ & 0.011 & 1.003 & $-0.0029$ & -- & 1.00\\
JMP & $2{\cdot}10^{-2}$ & 0.017 & 1.002 & $-0.0055$ & -- & 1.00\\
AFC-FCT + R1 & -- & 0.004 & 0.999 & $-0.0000$ & 65 & 30\\
AFC-MCL + R1 & -- & 0.003 & 1.000 & $-0.0000$ & 52 & 24\\
HYB-FCT + R1 + sensor & $10^{-2}$ & 0.012 & 0.992 & $-0.0001$ & 53 & 50\\
HYB-MCL + R1 & $10^{-2}$ & 0.050 & 0.910 & $-0.0001$ & 43 & 39\\
HYB-MCL + R1 + sensor & $10^{-2}$ & 0.017 & 0.964 & $-0.0000$ & 44 & 37\\
HYB-MCL + R1 + sensor & $2{\cdot}10^{-2}$ & 0.021 & 0.956 & $-0.0000$ & 51 & 44\\
\midrule
\multicolumn{7}{l}{$c_0=20$, $\eps=$ $10^{-6}$}\\
\midrule
GAL & -- & \multicolumn{4}{c}{blow-up at $t=1.10$} & 0.30\\
JMP & $10^{-2}$ & 0.039 & 0.900 & $-0.0407$ & -- & 1.00\\
JMP & $2{\cdot}10^{-2}$ & 0.052 & 0.885 & $-0.0472$ & -- & 1.00\\
HYB-FCT + R1 + sensor & $10^{-2}$ & 0.035 & 0.900 & $-0.0034$ & 96 & 77\\
HYB-MCL + R1 & $10^{-2}$ & 0.121 & 0.820 & $-0.0000$ & 62 & 51\\
HYB-MCL + R1 + sensor & $10^{-2}$ & 0.039 & 0.892 & $-0.0000$ & 66 & 54\\
HYB-MCL + R1 + sensor & $2{\cdot}10^{-2}$ & 0.050 & 0.865 & $-0.0000$ & 76 & 63\\
\midrule
\multicolumn{7}{l}{$c_0=50$, $\eps=$ $10^{-3}$}\\
\midrule
GAL & -- & 0.007 & 1.015 & $-0.0004$ & -- & 0.89\\
JMP & $10^{-2}$ & 0.016 & 1.024 & $-0.0002$ & -- & 1.00\\
JMP & $2{\cdot}10^{-2}$ & 0.023 & 1.030 & $-0.0004$ & -- & 1.00\\
AFC-FCT + R1 & -- & 0.016 & 1.028 & $-0.0000$ & 62 & 29\\
AFC-MCL + R1 & -- & 0.013 & 1.027 & $-0.0000$ & 54 & 25\\
HYB-FCT + R1 + sensor & $10^{-2}$ & 0.018 & 0.997 & $-0.0001$ & 57 & 46\\
HYB-MCL + R1 & $10^{-2}$ & 0.064 & 0.954 & $-0.0002$ & 44 & 40\\
HYB-MCL + R1 + sensor & $10^{-2}$ & 0.023 & 0.970 & $-0.0001$ & 45 & 38\\
HYB-MCL + R1 + sensor & $2{\cdot}10^{-2}$ & 0.029 & 0.963 & $-0.0001$ & 51 & 44\\
\midrule
\multicolumn{7}{l}{$c_0=50$, $\eps=$ $10^{-6}$}\\
\midrule
GAL & -- & \multicolumn{4}{c}{blow-up at $t=0.29$} & 0.15\\
JMP & $10^{-2}$ & 0.175 & 1.136 & $-0.1102$ & -- & 1.00\\
JMP & $2{\cdot}10^{-2}$ & 0.236 & 1.367 & $-0.1373$ & -- & 1.00\\
HYB-FCT + R1 + sensor & $10^{-2}$ & 0.155 & 0.939 & $-0.0598$ & 87 & 78\\
HYB-MCL + R1 & $10^{-2}$ & 0.508 & 1.746 & $-1.6502$ & 69 & 47\\
HYB-MCL + R1 + sensor & $10^{-2}$ & 0.154 & 0.916 & $-0.0000$ & 66 & 52\\
HYB-MCL + R1 + sensor & $2{\cdot}10^{-2}$ & 0.174 & 0.910 & $-0.0000$ & 76 & 65\\
\bottomrule
\end{tabular}

\end{table}

\emph{Stability.} The hybrid never blows up (Table~\ref{tab:tdh}, Figure~\ref{fig:td}). The only run of HYB-MCL + R1 +
sensor that does not settle, $c_0=50$, $\eps=10^{-6}$, $\gamma=10^{-2}$ on level 1, grows slowly (to $\max|u|=43$ at
$t=50$), where JMP with the same weight blows up at $t=3.7$ and GAL at $t=1.1$. The eigenvalues of $M^{-1}S$ explain
JMP. An implicit Euler step multiplies a mode with eigenvalue $\lambda$ by $1/(1+k\lambda)$, so it grows where
$\mathrm{Re}\,\lambda<0$. On level 1 at $c_0=50$ with $\gamma=10^{-2}$, $M^{-1}S$ has one such eigenvalue, $-3.59$ at
$\eps=10^{-6}$ and $-2.02$ at $\eps=10^{-3}$; the rates it gives match the measured growth to all digits shown, and its
eigenvector lies in the reaction band next to the cylinder. With $\gamma=2\cdot10^{-2}$ it becomes the complex pair
$-0.52\pm7.19\,i$ at $\eps=10^{-6}$ (rate 0.26, measured 0.32), which implicit Euler lets grow to $2\cdot10^5$ at $t=50$ and the less damping fractional-step
$\theta$-scheme to the blow-up at $t=27.8$. On levels 2 and 3 all eigenvalues have real part at least 2.5 for both
weights and both $c_0$, whereas GAL keeps eigenvalues in the left half-plane on every level at $\eps=10^{-6}$. The
blow-up of JMP is thus a growing mode on a mesh that does not resolve the reaction band, removed by one refinement, as
the mesh condition of~\cite{Bur14} predicts. The limited schemes are nonlinear and not covered by this argument.

\emph{Bounds and accuracy.} Under moderate anti-damping ($c_0=20$), HYB-MCL + R1 + sensor stays within about 4\,\% of
$[0,1]$ from level 2 on and within $10^{-3}$ on levels 5--6, where JMP undershoots by up to 5\,\%; on level 6 it has
the error of JMP at $\eps=10^{-6}$ (0.039 for both) and 1.5 times it at $\eps=10^{-3}$ (Table~\ref{tab:tdh_fine}).
Under strong anti-damping ($c_0=50$, $\eps=10^{-6}$) it is stable but not bounded: $\min_iu_i=-3.1$ on level 5, worse
than JMP ($-2.2$). On level 6 its degrees of freedom stay non-negative, against $-0.11$ for JMP, but rise to 1.59
against 1.32; the non-negative minimum comes from the global bounds (without them: $-0.094$). This is expected:
under $-cu$ the low-order operator is no M-matrix, so the limiter can stabilize the march but not bound it. Treating
the reaction explicitly (lagged and lumped) makes the operator of each step an M-matrix but leaves the steady state
unchanged; at $c_0=20$ it agrees with the implicit reaction within 0.005 in all but one case, and at $c_0=50$ it is
worse in 12 of 20 cases and better in two (level 2, $\eps=10^{-6}$: $-7.2$ against $-0.055$); on level 1 at
$\eps=10^{-6}$ the lagged march blows up, at $t=20.3$, where the implicit one grows slowly.

\emph{Solutions.} We display in Figure~\ref{fig:tdsol} the R1 field on level 6 at the end of the march.
At $c_0=20$, JMP undershoots in stripes along the wake ($\min u_h^{\mathrm{R1}}=-0.044$), which the hybrid does not
have. At $c_0=50$, both amplify the ridge above 1 over the cylinder, where the reaction is strongest, the hybrid more
($\max u_h^{\mathrm{R1}}=1.59$ against 1.32); JMP adds a negative band beside each branch ($-0.115$) and carries both
down the wake, whereas the hybrid has no negative band and a single smeared ridge behind $x\approx1$. Hence, the
limiter removes the oscillations of JMP, not the amplification inside the reaction band. AFC + R1 is not marched on
level 6: on level 5 at $\eps=10^{-6}$ it does not reach a steady state by $t=50$ and costs 500--4300 times JMP.

\emph{Cost.} HYB-MCL + R1 + sensor needs 44--76 nonlinear iterations per time step on level 6, i.e.\ 37--65 times the
wall time of JMP for the whole march, and HYB-FCT + R1 + sensor up to 96 iterations and 78 times
(Table~\ref{tab:tdh_fine}).

\emph{What the theory says.} The AFC analysis~\cite{BJK24} assumes $c-\tfrac12\nabla\cdot\mathbf b$ bounded below by a
positive constant. With $-cu$ it gives neither existence nor uniqueness of the discrete solution, nor convergence of
the fixed-point iteration, nor an error estimate, so that the convergence of our time steps (all but those marked
$^\dagger$ in Table~\ref{tab:tdh}) is an observation. The assembled matrices show why the bounds fail. Discrete
upwinding removes the positive off-diagonal entries of $G=\eps A+K-R$ by a correction with zero row sums, and the rows
of $A$, $K$ and $J$ sum to zero ($\sum_j\varphi_j=1$, also on $\tilde Q_1$), so that
\begin{equation}\label{eq:rowsumR}
  \sum_j\hat l_{ij}=-r_i,\qquad r_i=\int_\Omega c\,\varphi_i\,dx .
\end{equation}
In the reaction band the row sums are negative, $\hat L$ is no M-matrix, and the steady problem has no discrete
maximum principle. The step matrix $M_L/k+\hat L$ is an M-matrix if $k\,r_i<m_i$ for every $i$, about $k\,c_{\max}<1$
(here $k\,c_0=0.2$ and 0.5), and then gives only the bound per step
\begin{equation}\label{eq:stepbound}
  \max_iu_i^{n+1}\le\frac{\max_i\bigl(u_i^n+k f_i/m_i\bigr)}{1-k\rho},\qquad \rho=\max_i\frac{r_i}{m_i},
\end{equation}
which can grow like $e^{\rho t}$; the limiter takes its bounds from this step, and the lagged reaction gives the same
factor $1+k\,r_i/m_i$. Since R1 only inherits the bounds of the edge means (Lemma~\ref{lem:r1}), it is not bounded
either. Summarizing, in Test~D the theory guarantees neither a bound nor stability; in our computations the hybrid never
blows up, and on level 6 it agrees with JMP. In the following Section~\ref{sec:dfg}, we turn to the flow problem.

\FloatBarrier

\section{Results: Navier--Stokes, DFG benchmark 2D-2}\label{sec:dfg}
In this section, we leave the scalar problem and apply the schemes to the convection of the velocity in the DFG
benchmark of flow around a cylinder at $\mathrm{Re}=100$~\cite{ST96}: the channel $2.2\times0.41$ with the cylinder of radius
$R=0.05$ centered at $(0.2,0.2)$, $U_{\max}=1.5$ and $\nu=10^{-3}$. We use $\tilde Q_1/Q_0$ with the discrete projection
and the fractional-step $\theta$-scheme, a fixed macro time step, $t\in[0,12]$, and statistics over $t\ge8$, since the
lift amplitude is saturated from $t\approx6$. All schemes run without streamline diffusion: GAL, AFC-FCT ($c_Q=1$),
AFC-MCL, JMP ($\gamma=2\cdot10^{-2}$, the edge-oriented stabilization of $\tilde Q_1$~\cite{OT06,TO07}), and for
comparison the hybrid. We list in Table~\ref{tab:dfg} the maximum drag and lift coefficients, the Strouhal number and
the wall time relative to JMP per level.
\begin{table}[!htbp]\centering\small
\caption{{\bf DFG 2D-2, drag, lift and Strouhal number:} $\tilde Q_1/Q_0$: maximum drag and lift coefficient, Strouhal
number and wall time over that of JMP of the same level and time step per level. AFC acts on the velocity, which has no maximum principle, so R1 plays no role; the hybrids have
the jump target $K+J$ and the sensor on R1, with relaxed local bounds and no global ones
(Subsection~\ref{sec:limits}), with $\Delta t=0.01$ only.}\label{tab:dfg}
\begin{tabular}{rlrrrr}
\toprule
lev & scheme & $c_{D,\max}$ & $c_{L,\max}$ & St & wall/JMP\\
\midrule
\multicolumn{6}{l}{\emph{macro time step $\Delta t=0.01$}}\\
2 & GAL & \multicolumn{3}{c}{diverged (first steps)} & -- \\
2 & AFC-FCT & 3.3043 & (no shedding) & \emph{steady} & 0.48 \\
2 & AFC-MCL & 3.6121 & (no shedding) & \emph{steady} & 0.38 \\
2 & HYB-FCT + sensor & 3.5988 & 0.4101 & 0.2441 & 0.90 \\
2 & HYB-MCL + sensor & 3.7867 & 0.0558 & 0.2434 & 0.95 \\
2 & JMP $\gamma=2\cdot10^{-2}$ & 3.5985 & 0.5256 & 0.2530 & 1.00 \\
\addlinespace
3 & GAL & \multicolumn{3}{c}{diverged (first steps)} & -- \\
3 & AFC-FCT & 3.4355 & 0.4012 & 0.2519 & 0.48 \\
3 & AFC-MCL & 3.5475 & 0.4128 & 0.2604 & 0.48 \\
3 & HYB-FCT + sensor & 3.5285 & 0.7657 & 0.2773 & 1.20 \\
3 & HYB-MCL + sensor & 3.4733 & 0.8511 & 0.2732 & 1.31 \\
3 & JMP $\gamma=2\cdot10^{-2}$ & 3.5137 & 0.7760 & 0.2777 & 1.00 \\
\addlinespace
4 & GAL & \multicolumn{3}{c}{diverged (first steps)} & -- \\
4 & AFC-FCT & 3.3653 & 0.8001 & 0.2835 & 0.46 \\
4 & AFC-MCL & 3.3912 & 0.8431 & 0.2853 & 0.46 \\
4 & HYB-FCT + sensor & 3.3515 & 0.9419 & 0.2912 & 1.21 \\
4 & HYB-MCL + sensor & 3.3168 & 0.9365 & 0.2909 & 1.37 \\
4 & JMP $\gamma=2\cdot10^{-2}$ & 3.3474 & 0.9343 & 0.2914 & 1.00 \\
\addlinespace
5 & GAL & 3.2755 & 0.9617 & 0.2970 & 0.41 \\
5 & AFC-FCT & 3.2882 & 0.9800 & 0.2968 & 0.47 \\
5 & AFC-MCL & 3.2973 & 0.9937 & 0.2973 & 0.45 \\
5 & HYB-FCT + sensor & 3.2767 & 0.9987 & 0.2984 & 1.27 \\
5 & HYB-MCL + sensor & 3.2794 & 1.0057 & 0.2983 & 1.53 \\
5 & JMP $\gamma=2\cdot10^{-2}$ & 3.2759 & 0.9962 & 0.2985 & 1.00 \\
\addlinespace
\multicolumn{6}{l}{\emph{macro time step $\Delta t=0.0025$}}\\
2 & GAL & \multicolumn{3}{c}{diverged (first steps)} & -- \\
2 & AFC-FCT & 3.3043 & (no shedding) & \emph{steady} & 0.51 \\
2 & AFC-MCL & 3.6121 & (no shedding) & \emph{steady} & 0.51 \\
2 & JMP $\gamma=2\cdot10^{-2}$ & 3.5921 & 0.5061 & 0.2530 & 1.00 \\
\addlinespace
4 & GAL & \multicolumn{3}{c}{diverged (first steps)} & -- \\
4 & AFC-FCT & 3.3492 & 0.7526 & 0.2836 & 0.47 \\
4 & AFC-MCL & 3.3750 & 0.7953 & 0.2853 & 0.66 \\
4 & JMP $\gamma=2\cdot10^{-2}$ & 3.3307 & 0.8896 & 0.2913 & 1.00 \\
\addlinespace
5 & GAL & 3.2578 & 0.9162 & 0.2968 & 0.42 \\
5 & AFC-FCT & 3.2696 & 0.9316 & 0.2965 & 0.48 \\
5 & AFC-MCL & 3.2787 & 0.9453 & 0.2971 & 0.69 \\
5 & JMP $\gamma=2\cdot10^{-2}$ & 3.2583 & 0.9525 & 0.2982 & 1.00 \\
\addlinespace
\midrule
\multicolumn{2}{l}{reference range \cite{ST96}} & 3.22--3.24 & 0.99--1.01 & 0.295--0.305 & \\
\bottomrule
\end{tabular}

\end{table}

In Table~\ref{tab:dfg}, GAL diverges in the first time steps on levels 2, 3 and 4, so that stabilization
is needed. JMP is closer to the reference lift and Strouhal number than AFC-FCT on every level and for both time steps
(the drag of AFC-FCT is closer on levels 2 and 3), and the difference is
largest on the coarse levels, which matter for viscoelastic computations: on level 3 the maximum lift is $0.78$ (JMP)
against $0.40$ (AFC-FCT), on level 4 $0.93$ against $0.80$. AFC-MCL behaves like AFC-FCT: $c_{L,\max}$ is $0.41$ on level 3
(FCT $0.40$, JMP $0.78$) and $0.84$ on level 4 (FCT $0.80$, JMP $0.93$), with a larger drag on the coarse levels. On level 5
all three are close ($0.99$, FCT $0.98$, JMP $1.00$); with $\Delta t=0.0025$ level 4 gives $0.80$ (FCT $0.75$, JMP $0.89$)
and level 5 $0.95$ (FCT $0.93$, JMP $0.95$).

\begin{figure}[!htbp]\centering
\input{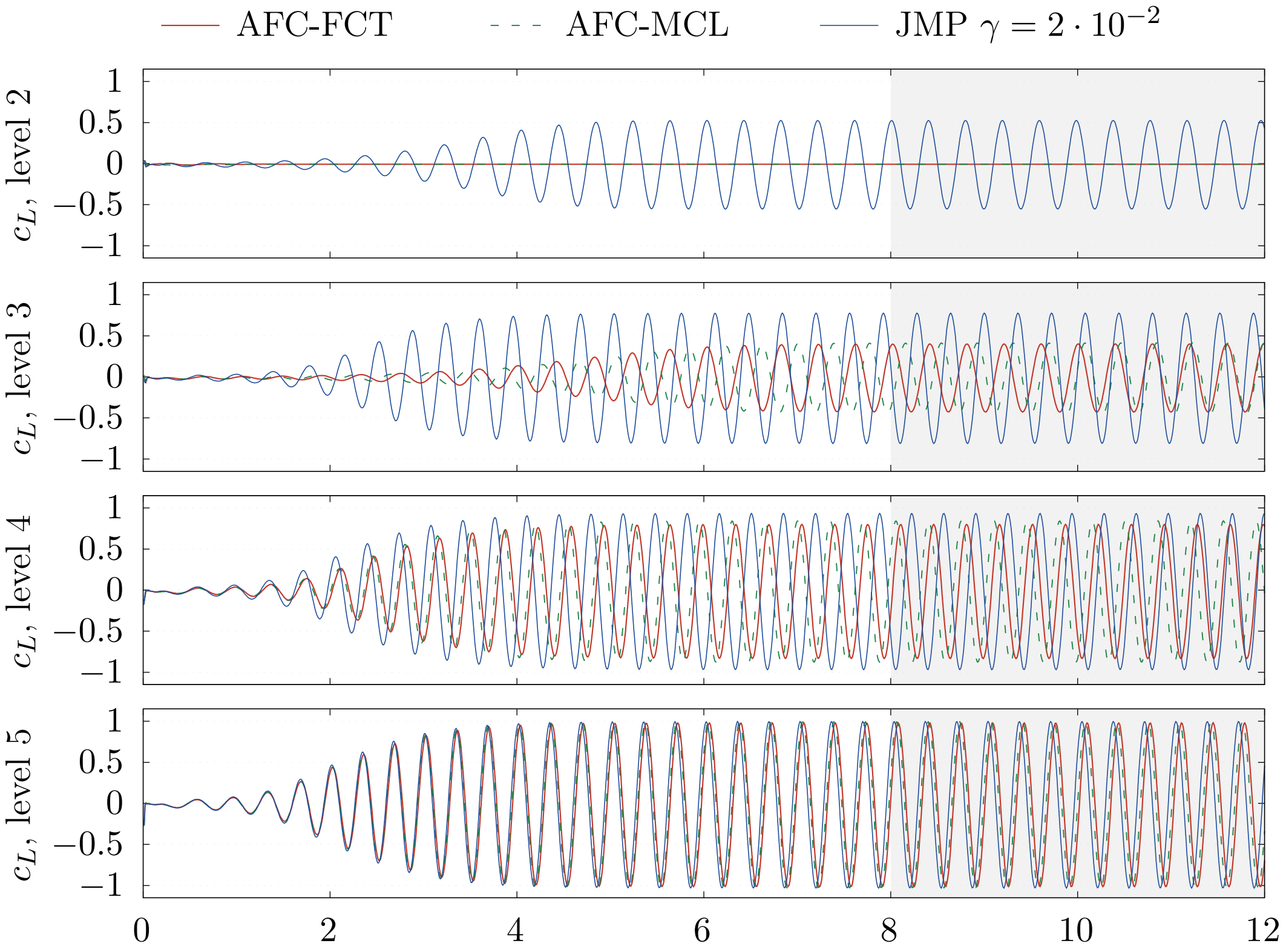}
\caption{{\bf DFG 2D-2, lift over time:} $\tilde Q_1/Q_0$, levels 2--5, $\Delta t=0.01$: lift coefficient of AFC-FCT,
AFC-MCL and JMP ($\gamma=2\cdot10^{-2}$); shaded: the interval $t\ge8$ of the statistics; reference amplitude
$c_{L,\max}\approx1.0$.}\label{fig:lift}
\end{figure}

We display the lift over time in Figure~\ref{fig:lift}.

It is clear from Figure~\ref{fig:lift} that on the coarsest level 2 AFC-FCT gives a \emph{steady} flow (constant lift
$-0.008$ from $t\approx4$, for both time steps), and so does AFC-MCL, while JMP sheds vortices ($c_{L,\max}=0.53$, St
$0.253$). From level 3 on AFC-FCT sheds, with a damped amplitude and a lower Strouhal number on the coarse levels
(level 3: $0.252$, JMP $0.278$); on level 5 both are close to the reference. Since
both limiters damp alike, the damping of the shedding is a property of limiting, not of
Zalesak's limiter, as in the scalar Test~C.

Moreover, R1 is a read-out of the edge means and does not change the flow solution of AFC
(Subsection~\ref{sec:afcq1t}). Its bounded field brings nothing for the velocity, which has no maximum principle, and the
forces evaluated from the R1 velocity agree with the $\tilde Q_1$ forces and are slightly lower (level 5,
$\Delta t=0.01$: $c_{D,\max}$/$c_{L,\max}$ 3.282/0.975 against 3.288/0.980 for AFC-FCT, 3.294/0.989 against 3.297/0.994
for AFC-MCL, with the same Strouhal number; on level 3 the drag is 1.0\,\% lower with FCT and the same with MCL). For the
velocity there is no bound to preserve, so that R1 has nothing to restore, and AFC only adds damping; with (ii) and
(iii) of Subsection~\ref{sec:afcq1t} unaffected by R1, JMP is the proper stabilization of the $\tilde Q_1$ velocity.

For comparison only, we run the hybrid in the flow solver with $\Delta t=0.01$: AFC of the convection with the jump
operator $K+J$ as the high-order target on the jump stencil (the $\gamma$ of the JMP rows) and R1 + sensor as above;
the released edges keep only the local bounds, since the range of the Dirichlet data is no bound for the velocity.
Where all correction factors equal one it is JMP: with tight nonlinear solves the forces agree with JMP to
$4\cdot10^{-12}$ on level 2 and $7\cdot10^{-9}$ on level 3, and the limiter is active in the benchmark runs (mean
correction factor 0.92--0.996 on levels 2--4). HYB-FCT + sensor is close to JMP on every level ($c_{L,\max}$ 0.41,
0.77, 0.94 and 1.00 on levels 2--5 against 0.53, 0.78, 0.93 and 1.00; drag within 0.02) and, unlike AFC, sheds on level
2. HYB-MCL + sensor has a larger drag only on level 2 (3.79 against 3.60 for JMP) and nearly no shedding there
($c_{L,\max}=0.06$); on levels 3--5 its drag is within 0.04 of JMP and its lift is 0.85, 0.94 and 1.01 against 0.78,
0.93 and 1.00. Both hybrids cost 1.3 and 1.5 times JMP on level 5.

With $\Delta t=0.0025$ the lift on level 5 is \emph{lower} than with $\Delta t=0.01$ for all
three schemes ($0.95$ against $1.00$ for JMP). The good agreement at $\Delta t=0.01$ is therefore partly a cancellation of
time and space errors; the ranking JMP\,$>$\,AFC-FCT does not depend on it. Lastly, in this solver the limiter is cheaper
than JMP (Table~\ref{tab:dfg}), so that the cost advantage of JMP seen in
the scalar tests does \emph{not} carry over to the flow. Summarizing, the DFG benchmark provided us with the flow case:
JMP is closer to the reference than AFC on the coarse levels, AFC damps the shedding with either limiter, and the hybrid
is close to JMP. In the following Section~\ref{sec:guarantee}, we collect what is guaranteed.

\section{What is guaranteed: positivity and bounds}\label{sec:guarantee}
In this section, we collect what the limited schemes guarantee, under which conditions, and how far the guarantee
reaches from the degrees of freedom to the field. HYB-MCL is AFC whose low-order operator $\hat L$ is built from the
jump target $G_J$ by discrete upwinding, and MCL keeps every limited flux within the local bounds of the neighboring
degrees of freedom. Where the sensor releases the limiter, these bounds are relaxed toward the global bounds of the
data \eqref{eq:release}. The following proposition makes precise what this gives at a converged solution. Let
$\mathcal F$ be the free degrees of freedom and $\mathcal D$ those with Dirichlet data, $g_{ij}$ the entries of $G_J$,
and $S_i=\{j\ne i:\hat d_{ij}>0\}$ the stencil of $i$, over which, together with $i$, the local bounds are taken.

\begin{proposition}[Bounds of HYB-MCL]\label{prop:hyb}
Let $c=0$, let the Dirichlet degrees of freedom lie in $[U^{\min},U^{\max}]$, and assume\par\noindent
\textup{(H)} every $i\in\mathcal F$ is joined to a node of $\mathcal D$ by a path $i=i_0,i_1,\dots,i_m$ with
$g_{i_ki_{k+1}}<0$ for $k=0,\dots,m-1$.\par\noindent
Let $u$ be a fixed point of \eqref{eq:hyb}, with the relaxed bounds \eqref{eq:release} for any ramp $w_i\in[0,1]$ or
with the local bounds (without the sensor). Then the following holds.\par\noindent
\textup{(a)} If $f_i\le0$ for every $i\in\mathcal F$, then $u_i\le U^{\max}$ for every $i$; if $f_i\ge0$ for every
$i\in\mathcal F$, then $u_i\ge U^{\min}$ for every $i$. In particular, $f=0$ gives $U^{\min}\le u_i\le U^{\max}$.\par\noindent
\textup{(b)} If, in addition, the Dirichlet values $g(\mathbf x_v)$ taken by R1 lie in $[U^{\min},U^{\max}]$ and
$|d|\le C$ in \eqref{eq:caas}, the same bounds hold for $u_h^{\mathrm{R1}}$ on $\Omega$.
\end{proposition}
\begin{proof}
\textup{(a)} Since $\sum_j\varphi_j=1$, the rows of $A$, $K$ and $J$ sum to zero, and so do those of $G_J$ for $c=0$ and
of $\hat L=G_J-\hat D$. With $\hat l_{ij}=g_{ij}-\hat d_{ij}$ for $j\ne i$ and the bar states \eqref{eq:bar},
$(\hat Lu)_i=\sum_{j\in S_i}(g_{ij}-\hat d_{ij})(u_j-u_i)=-\sum_{j\in S_i}2\hat d_{ij}(\bar u_{ij}-u_i)$, so that row
$i\in\mathcal F$ of \eqref{eq:hyb} reads
\begin{equation}\label{eq:barform}
  \sum_{j\in S_i}2\hat d_{ij}\,\bigl(\bar u^*_{ij}-u_i\bigr)=-f_i,\qquad \bar u^*_{ij}=\bar u_{ij}+\frac{f^{*,w}_{ij}}{2\hat d_{ij}}.
\end{equation}
Since $|g_{ij}|\le\hat d_{ij}$, the bar state $\bar u_{ij}$ lies between $u_i$ and $u_j$, hence within the local and the
relaxed bounds; the clipping bounds in \eqref{eq:mcl} are therefore non-negative, $f^{*,w}_{ij}$ lies between 0 and
$f_{ij}=\hat d_{ij}(u_i-u_j)$, and $u_i^{\min,w}\le\bar u^*_{ij}\le u_i^{\max,w}$.

Let $f_i\le0$ on $\mathcal F$, let $M=\max_ju_j$ and assume $M>U^{\max}$. Then $M$ is attained at some
$i\in\mathcal F$. There $u_i^{\max}=M$, and \eqref{eq:release} gives $u_i^{\max,w}=M$ for every $w_i$, so that every
term on the left of \eqref{eq:barform} is non-positive, while the right-hand side is non-negative. Hence
$\bar u^*_{ij}=M$ for every $j\in S_i$, and with \eqref{eq:bar}
$f^{*,w}_{ij}=2\hat d_{ij}(M-\bar u_{ij})=(\hat d_{ij}-g_{ij})(M-u_j)$. Together with
$0\le f^{*,w}_{ij}\le\hat d_{ij}(M-u_j)$ this gives $-g_{ij}(M-u_j)\le0$, i.e.\ $u_j=M$ wherever $g_{ij}<0$. Repeating
the argument along the path of (H), the value $M$ reaches a node of $\mathcal D$, which contradicts $M>U^{\max}$. The
lower bound for $f_i\ge0$ follows in the same way from $m=\min_ju_j<U^{\min}$, with $\bar u^*_{ij}\ge u_i^{\min,w}=m$ and
$f_{ij}\le f^{*,w}_{ij}\le0$.\par\noindent
\textup{(b)} The vertex values of R1 are convex combinations of the degrees of freedom or Dirichlet values
(Lemma~\ref{lem:r1}(a)), the correction \eqref{eq:caas} keeps them within the range of the edge means
(Lemma~\ref{lem:caas}), and the bilinear field lies within its vertex values.
\end{proof}

Three remarks are in order. Firstly, the proof uses only the clipping of MCL and the zero row sums, neither the
skew-symmetry (ii) nor the mass matrix (iii), so that it holds on $\tilde Q_1$ as it stands; of the sensor it uses only
$w_i\in[0,1]$, which is why the bounds do not depend on $\theta_0$ or $\gamma_S$. Secondly, (H) plays the role of the
irreducibility in the discrete maximum principle of AFC~\cite{BJK16} and can be checked on the assembled matrix $G_J$;
it holds in Tests~A--C on levels 1--6 for both $\eps$ and $\gamma\in\{10^{-2},2\cdot10^{-2}\}$, so that Proposition~\ref{prop:hyb} applies
to all our steady runs.
Thirdly, the condition in (a) is on the load vector $f_i=\int_\Omega f\varphi_i\,dx$, not on $f$: on $\tilde Q_1$ the
basis functions change sign, so that $f\ge0$ does not give $f_i\ge0$. For conforming elements and a well-balanced
version of MCL, in which the source enters the bar states, Knobloch, Kuzmin and Jha prove the corresponding
result~\cite[Theorems~2 and 3, Corollary~1]{KKJ24}.
In Test~B, $f=0$, and the degrees of freedom are in $[0,1]$ with or without the sensor. The source
\eqref{eq:ridgef} of Test~C is positive at the crest and negative on the flanks, so that already the continuous
problem gives no a priori bound there, and $[0,1]$ is an observation. The guarantee holds for the degrees of freedom
and the R1 field, not for $u_h$, and only under the conditions of Proposition~\ref{prop:hyb}. We list in Table~\ref{tab:guarantee} these conditions, why each is needed, and what the tests show
where a condition fails.
\begin{table}[!htbp]\centering\small
\caption{{\bf Bound and positivity preservation of HYB-MCL:} the conditions, why each is needed, and where it fails
in the tests.}\label{tab:guarantee}
\begin{tabular}{>{\raggedright\arraybackslash}p{0.25\textwidth}>{\raggedright\arraybackslash}p{0.31\textwidth}>{\raggedright\arraybackslash}p{0.34\textwidth}}
\toprule
condition & why it is needed & where it fails in the tests\\
\midrule
coercive problem and $\hat L$ an M-matrix & existence and uniqueness need coercivity; bounds come from the
  M-matrix property of the low-order operator &
  outside the theory under anti-damping $-cu$ (Test~D, Section~\ref{sec:prod}): $\min_iu_i=-3.1$ at $c_0=50$,
  $\eps=10^{-6}$, level 5 (JMP $-2.2$); on level 6 the dofs stay $\ge0$ but reach 1.59; a lagged reaction does not restore it\\
no source, or a load vector of one sign for one side & the maximum principle of the continuous problem; a load vector
of one sign bounds one side only (Proposition~\ref{prop:hyb}(a)) &
  Test~C, where $f$ changes sign: on level 1 ($\eps=10^{-3}$) the dofs go down to $-0.111$ (LOW $-0.209$); from level
  2 on HYB-MCL + R1 + sensor stays in $[0,1]$ up to $6\cdot10^{-6}$, and AFC-MCL + R1 reaches 1.0014 (level 6,
  $\eps=10^{-3}$)\\
nonlinear solve converged & the bound holds at the fixed point, not at every iterate &
  HYB-FCT + R1 + sensor stops at 5000 iterations in Test~B ($\eps=10^{-6}$: dofs $[-0.003,1.003]$ on level 5,
  $[-0.002,1.002]$ on level 6); HYB-MCL + R1 + sensor converges and gives $[0,1]$ on every level\\
released edges keep the global bounds (met at a converged solution) &
  a released edge ($w=1$) is limited by \eqref{eq:release}, not left unlimited; at a converged solution by the range of
  the data (Proposition~\ref{prop:hyb}) &
  none: with the sensor on R1 the dofs stay in $[0,1]$ on every level and for every $\theta_0$, $\gamma_S$
  (Table~\ref{tab:sens}); releasing the local bounds only gives $[0,1.001]$, and $[-0.034,1.032]$ for $\theta_0=0.2$\\
in time: implicit Euler with lumped mass & $M_L/k+\hat L$ is an M-matrix for every $k$ &
  fractional-step $\theta$ has an explicit substep and needs a time-step restriction; it is used only in the DFG
  benchmark (Section~\ref{sec:dfg}), where the velocity has no maximum principle and no bound is claimed\\
\bottomrule
\end{tabular}
\end{table}

In the coercive tests only two conditions fail: the convergence of the
nonlinear solve, which fails for FCT only, and the sign of the source, which Test~C does not have; the non-coercive Test~D is outside the guarantee. Furthermore, bounded
degrees of freedom bound $u_h$ only if the basis is non-negative. For the conforming $Q_1$, and so for the R1 field,
it is: $u_h$ lies in the convex hull of its coefficients, so that positivity of the coefficients is positivity of
$u_h$. For $\tilde Q_1$ it is not, since the basis functions take negative values, and at an unresolved layer $u_h$
over- and undershoots by about 10\,\% whatever the scheme: LOW, with degrees of freedom exactly in $[0,1]$, gives
$u_h\in[-0.100,1.101]$ on every level (Table~\ref{tab:all_q1t}). In Test~B this happens only at the inflow, where the
boundary data jump from 0 to 1 inside one element, and a $\tilde Q_1$ function with bounded edge means cannot follow
the jump there (the worst element, just above the jump, has a trace from 0.71 to 1.21 along the inflow edge). Away from
the inflow the layer is spread over several elements, and the limited schemes keep $u_h$ in $[0,1]$
(Subsection~\ref{sec:q1tB}). Refinement does not reduce the amplitude, only the width of the affected strip, while at
the resolved extrema of Test~C this effect vanishes with $h$.

On the other hand, the R1 reconstruction is positivity- and bound-preserving by construction, as far as the degrees of freedom
are. Indeed, by Definition~\ref{def:r1} each vertex value is a mean of the edge values at that vertex with positive
normalized weights, and in each element the R1 field is bilinear in the vertex values, with non-negative basis
functions $\phi_v$, so that
\begin{equation}\label{eq:r1hull}
  u_h^{\mathrm{R1}}(\mathbf x)=\sum_v\phi_v(\mathbf x)\sum_{e\in\mathcal E_v}\lambda_{v,e}\,u_e,\qquad \phi_v\ge0,\quad \lambda_{v,e}>0,\quad
  \sum_v\phi_v=\sum_{e\in\mathcal E_v}\lambda_{v,e}=1,
\end{equation}
is a convex combination of nearby degrees of freedom $u_e$ (Lemma~\ref{lem:r1}). It does not create positivity: a
negative degree of freedom gives a smaller but still negative value (JMP, Test~B, level 6, $\eps=10^{-3}$: degrees of
freedom down to $-0.019$, R1 field down to $-0.009$), so that the R1 field inherits the conditions of
Table~\ref{tab:guarantee}. Test~C shows the global bounds at work: HYB-MCL + R1 + sensor (level 6, $\eps=10^{-6}$,
converged) has its R1 field in $[0,1]$, whereas releasing the local bounds only leaves a degree of freedom negative at
an edge the sensor released (R1 field down to $-0.0007$). The R1 field is a read-out only; the solver evolves and
couples $u_h$.

Moreover, the tests measure what the R1 field gives in each test (levels 4--6; Test~B on all levels in
Figure~\ref{fig:rangeB}). Firstly, in Test~B every scheme with bounded degrees of freedom (LOW, AFC + R1, HYB + R1 + sensor) gives an R1 field exactly in $[0,1]$ on every level, with the same layer width (HYB-MCL + R1 + sensor, level 6, $\eps=10^{-3}$: $W=0.270$ for both), and for JMP the R1 field shows the overshoot without the floor of the basis: $[-0.009,1.009]$
instead of $[-0.111,1.112]$ for $u_h$ (level 6, $\eps=10^{-3}$), and $[-0.087,1.100]$ instead of $[-0.146,1.148]$ (level
5, $\eps=10^{-6}$). Secondly, in Test~C, where the error of the scheme dominates, the R1 field is as accurate as $u_h$
(HYB-MCL + R1 + sensor, level 6, $\eps=10^{-6}$: $L^2$ error $2.45\cdot10^{-2}$ against $3.0\cdot10^{-2}$, peak 0.967 against 0.938), while
for the very accurate GAL solution at $\eps=10^{-3}$ it increases the error 2.4 times ($5.6\cdot10^{-3}$ against
$2.3\cdot10^{-3}$). Lastly, in Test~A the R1 field is of the order of the R1 field of the $L^2$ projection
($2.8\cdot10^{-4}$ on level 6): from $1.6\cdot10^{-4}$ (HYB + R1 + sensor, JMP, $\eps=10^{-6}$) to $3.6$--$4.0\cdot10^{-4}$ (AFC + R1),
i.e.\ 1.7--4 times the error of $u_h$ (JMP and HYB + R1 + sensor: $5.4\cdot10^{-5}$ at $\eps=10^{-3}$, $9.3\cdot10^{-5}$ at
$\eps=10^{-6}$), with the rate 1.9--2.2 from level 5 to level 6 for JMP and HYB + R1 + sensor. Consequently, the R1 field is the right quantity for bounds, plots
and layer diagnostics, and $u_h$ for the accuracy on smooth solutions.

The guarantee has a price. Keeping the global bounds on the released edges is what turns the
bound of the hybrid from an observation into a property. Releasing the local bounds only, the hybrid left $[0,1]$
slightly with $\theta_0=0.05$ (Test~B, level 6, $\eps=10^{-6}$: degrees of freedom up to 1.001; Test~C: R1 field down
to $-0.0007$), and by up to 3.4\,\% with $\theta_0=0.2$, while with the global bounds no run of Test~B leaves $[0,1]$, nor any run of Test~C from level 2 on. The price
appears only at the resolved ridge: on level 6 the R1 field has the error $2.45\cdot10^{-2}$ against $1.93\cdot10^{-2}$
at $\eps=10^{-6}$, still that of JMP, and $1.5\cdot10^{-2}$ against $8.8\cdot10^{-3}$ at $\eps=10^{-3}$; in Test~A and on
the coarser levels of Test~C the two versions agree, or the bounded one is ahead (level 5: $L^2$ error of the R1 field $1.16\cdot10^{-1}$ against
$1.25\cdot10^{-1}$).
Lastly, for the stress the log-conformation representation guarantees the positivity of the conformation tensor by the
formulation, so that this property is not a criterion between AFC and the jump stabilization there, and bounds are a
matter of accuracy. It would matter for a scheme that stabilizes the conformation tensor directly. In the following
Section~\ref{sec:cost}, we spotlight the performance and the limitations of the limited schemes.

\section{Performance and limitations of the limited schemes}\label{sec:cost}
FCT and MCL make the discrete problem nonlinear, whereas GAL and JMP are linear. We give the cost as nonlinear
iterations, which do not depend on the computer, and as the serial wall time relative to JMP with the same mesh, time stepping and linear solver (Tables~\ref{tab:tdh_fine}, \ref{tab:dfg} and \ref{tab:cost}). 

\subsection{Computational cost \& the setting of the limiter}\label{sec:costset}
How the limiter is solved decides the cost. In the scalar tests it is iterated to convergence by the fixed-point
iteration of Section~\ref{sec:methods}, every iteration being one linear solve with the low-order matrix. In the DFG
benchmark the limited flux is part of the defect of the flow solver's own nonlinear iteration (defect correction with
the low-order operator on all multigrid levels); it is evaluated once per iteration and converged only as far as that
loop.

In the steady problems, AFC-FCT + R1 needs 60--2700 nonlinear iterations where it converges (Table~\ref{tab:cost}). At
$\eps=10^{-3}$ it is faster than JMP on level 6 (0.66--0.78 times) but slower on levels 4 and 5 (2.0--8.6 times); at
$\eps=10^{-6}$ it misses $10^{-10}$ within 5000 iterations on the finer levels (residual $8\cdot10^{-8}$--$5\cdot10^{-6}$)
and takes about 24 times the wall time of JMP on level 6. This is not specific to $\tilde Q_1$: on conforming $P_1/Q_1$
elements, too, the nonlinear AFC problem needs many iterations, or misses the tolerance, when convection
dominates~\cite{JJ19,JPAK22}.
\begin{table}[!htbp]\centering\small
\caption{{\bf Cost of AFC-FCT + R1, Tests A and B:} $\tilde Q_1$, Anderson acceleration: per level, the nonlinear iterations
to the residual reduction $10^{-10}$, the final residual, and the ratio of the wall time to that of JMP of the same
run. $^\dagger$: 5000 iterations reached; --: JMP takes less than 0.1\,s, too short for a ratio.}\label{tab:cost}
\begin{tabular}{lrrrrrr}
\toprule
level & 1 & 2 & 3 & 4 & 5 & 6\\
\midrule
\multicolumn{7}{l}{Test~A, $\varepsilon=10^{-3}$}\\
\quad iterations & 811 & 5000$^\dagger$ & 787 & 362 & 173 & 129\\
\quad final residual & $4{\cdot}10^{-12}$ & $3{\cdot}10^{-4}$ & $5{\cdot}10^{-13}$ & $1{\cdot}10^{-13}$ & $2{\cdot}10^{-14}$ & $5{\cdot}10^{-15}$\\
\quad $t_{\rm AFC\mbox{-}FCT}/t_{\rm JMP}$ & -- & -- & -- & 8.55 & 2.00 & 0.66\\
\midrule
\multicolumn{7}{l}{Test~A, $\varepsilon=10^{-6}$}\\
\quad iterations & 193 & 2677 & 5000$^\dagger$ & 5000$^\dagger$ & 5000$^\dagger$ & 5000$^\dagger$\\
\quad final residual & $4{\cdot}10^{-12}$ & $2{\cdot}10^{-12}$ & $5{\cdot}10^{-6}$ & $4{\cdot}10^{-6}$ & $2{\cdot}10^{-7}$ & $8{\cdot}10^{-8}$\\
\quad $t_{\rm AFC\mbox{-}FCT}/t_{\rm JMP}$ & -- & -- & -- & 119 & 54 & 24\\
\midrule
\multicolumn{7}{l}{Test~B, $\varepsilon=10^{-3}$}\\
\quad iterations & 58 & 158 & 244 & 265 & 229 & 154\\
\quad final residual & $2{\cdot}10^{-12}$ & $2{\cdot}10^{-12}$ & $7{\cdot}10^{-13}$ & $2{\cdot}10^{-13}$ & $6{\cdot}10^{-14}$ & $1{\cdot}10^{-14}$\\
\quad $t_{\rm AFC\mbox{-}FCT}/t_{\rm JMP}$ & -- & -- & -- & 6.39 & 2.58 & 0.78\\
\midrule
\multicolumn{7}{l}{Test~B, $\varepsilon=10^{-6}$}\\
\quad iterations & 76 & 323 & 754 & 5000$^\dagger$ & 5000$^\dagger$ & 5000$^\dagger$\\
\quad final residual & $2{\cdot}10^{-12}$ & $2{\cdot}10^{-12}$ & $7{\cdot}10^{-13}$ & $5{\cdot}10^{-6}$ & $2{\cdot}10^{-6}$ & $2{\cdot}10^{-7}$\\
\quad $t_{\rm AFC\mbox{-}FCT}/t_{\rm JMP}$ & -- & -- & -- & 116 & 52 & 24\\
\bottomrule
\end{tabular}

\end{table}

In time, with the limiter iterated in every step, the cost multiplies. In Test~D the hybrid with the sensor costs
37--65 times JMP for the whole march on level 6 (Subsection~\ref{sec:tdh}). In the solid body rotation of
LeVeque~\cite{LeV96}, the setting of the published AFC benchmarks~\cite{K20,Moe13}, we march one revolution ($h=1/64$,
$k=10^{-3}$, fractional-step $\theta$, banded LU) on $\tilde Q_1$ and on $Q_1$. Our implementation reproduces the published maxima on $h=1/128$ within 0.01~\cite[Table~2]{Moe13}, except the low-order hump (0.23--0.25 against 0.26), and the low-order $L^1$ error on $Q_1$ within 1\,\%~\cite[Figure~2]{K20}. On $\tilde Q_1$,
with the lumped mass in the time derivative, as in the flow solver, AFC + R1 costs 3.6--3.9 times JMP (15 iterations
per step) and the hybrid 7.2--7.5 times (18); with the consistent mass inside the limited flux, as in the benchmarks,
10--11 and 15 times. On $Q_1$ the lumped form costs slightly less, the consistent-mass form 27--32 times JMP. In the DFG
benchmark the picture is reversed: JMP takes about twice the wall time of AFC-FCT, and the hybrids cost 1.3--1.5 times
JMP (Section~\ref{sec:dfg}).

\subsection{The tolerance \& the linear solver}\label{sec:costtol}
The iterated costs above are for the tolerance $10^{-10}$. In the solid body rotation (levels 3--5, $Q_1$ and
$\tilde Q_1$, FCT and MCL, both mass forms, the hybrid without the sensor), we call a tolerance admissible if every
number printed in our tables is unchanged and the degrees of freedom stay within the bounds up to $10^{-10}$. With the
lumped mass, AFC and the hybrid are admissible down to $10^{-5}$, which roughly halves the cost (on $\tilde Q_1$, level
5: 1.5--1.6 and 3.6--4.0 times JMP). With the consistent mass, the hybrid with MCL is admissible down to $10^{-5}$ as
well, but AFC leaves the bounds already at $10^{-8}$--$10^{-6}$ in five of eight cases, by an amount that grows with
the tolerance, and needs a tight one where the bound is required. Hence, for the lumped form, the setting of the flow
solver, the factors above are upper bounds; that of Test~D was measured at $10^{-10}$ only. A faster linear solver
lowers the cost per iteration, not the number of iterations: multigrid (level 5) changes the solve time of AFC
against the banded LU by $-37$ to $+66$\,\%, but not the size of the ratio to JMP.

\subsection{Limitations \& possible fixes}\label{sec:limits}
The study has five limitations. Firstly, the bound of the limited schemes is a property of the degrees of freedom and
reaches the field on $\tilde Q_1$ only through R1; FCT and MCL are not derived for $\tilde Q_1$, and its non-skew
convection matrix and negative mass entries remain outside the theory. Secondly, the hybrid with FCT does not converge
in Test~B at $\eps=10^{-6}$ on levels 4--6, so that its bound is not guaranteed there; only MCL converges in all our
runs. Thirdly, the stall of the sensor on $\tilde Q_1$ is explained on axis-parallel meshes only (Remark~\ref{rem:uniform}). Fourthly, in the DFG benchmark and the
rotated-frame test the hybrid with the sensor relaxes the local bounds without the global ones. This is appropriate for the velocity, which has no maximum principle and is not bounded by its Dirichlet data,
and for the tensor a global box on the components is itself frame dependent. Lastly, the limiter iterated to convergence in every implicit time step multiplies the cost of JMP,
whereas inside the nonlinear iteration of the flow solver it does not. Newton-type solvers with a regularized limiter, explicit time stepping as for MCL in~\cite{K20}, excluded by the stiff
problems motivating this study, and for FCT the linearized variant of~\cite{Moe13}, with one low-order solve and one
limiting pass per step, would reduce this cost and are outside this study.
Moreover, the stress is a tensor, whereas the limiters of this paper are scalar. Applied to the log-conformation
stress, the jump stabilization acts on each component of $\Psi=\log c$ separately, with the same $\gamma$ and $h_E$ for
every component, as for the velocity in~\cite{TO07} and for the stress in~\cite{BB08,DHOT10}. Stacking the $m$
components, the transport part of the discrete system is $A\otimes I_m$, with one matrix $A$ (GAL plus $\gamma J$), and a change of frame acts only on the components, as $I_N\otimes R_Q$ with $R_Q\Psi=Q\Psi Q^T$; the two commute,
so that component-wise JMP with one weight is frame invariant; a solution-dependent weight keeps this only if it is
computed from invariants, once per edge. FCT, MCL and the sensor of HYB, on the contrary, compute $\alpha_{ij}$,
$\theta$ and the local bounds from each component on its own, so that the limited correction does not commute with
$R_Q$, and a box on the components in one frame is not a box in another and does not control the eigenvalues. Transporting a diagonal tensor with eigenvalues in $\{0,1\}$ with the velocity and mesh of Test~B in frames rotated by
$30^\circ$ and $45^\circ$ ($\eps=10^{-6}$, without the global bounds), GAL, LOW and JMP agree in all frames to round-off,
whereas every limited scheme differs by 2--12\,\% on level 3 and, where the solves converge, by
$10^{-5}$--$3\cdot10^{-3}$ on level 6, with eigenvalues down to $-0.06$ in the rotated frames. Log-conformation removes
the need for positive definiteness, since $c=\exp(\Psi)$, not the frame dependence. A tensor-consistent limiter needs
one correction factor per edge computed from local eigenvalue bounds, eigenvalue-range limiting~\cite{Loh17,Loh19}, which Kuzmin~\cite[Section~5.2]{K20} proposes to
turn into bar-state limiters.

\section{Summary}\label{sec:sum}
We studied AFC and the jump stabilization on the nonconforming rotated bilinear element
$\tilde Q_1$, the element of the stress in our viscoelastic solver. Two properties keep AFC from working as on conforming elements. Firstly, its
degrees of freedom are not the field: with edge means in $[0,1]$, $u_h$ over- and undershoots by about 10\,\% at layers narrower than one element, for every scheme, LOW included, on every level.
Secondly, the sensor stalls at about 0.1 at smooth extrema, also on the interpolant: the stall
is a property of the space on our meshes (Remark~\ref{rem:uniform}), not of the discrete error.

The conforming reconstruction R1 repairs both. Its vertex values are convex combinations of the edge means, with mean
value weights at interior vertices, so that R1 inherits their bounds, and its conformity lets the sensor tend to zero at
smooth extrema under refinement. We have not found either use in the literature.

On R1, the hybrid scheme HYB-MCL + R1 + sensor is provably
bound-preserving: at a converged solution and under a connectivity condition, its degrees of freedom and its R1 field
stay within the bounds of the data when there is no source, and keep one bound for a load vector of one sign, for every
sensor threshold (Proposition~\ref{prop:hyb}).

The tests support this guarantee and show its price. JMP is nearly as accurate as the best approximation but over- and
undershoots by 10--15\,\% in $u_h$ at unresolved layers on the fine levels whatever its weight. AFC + R1 is bounded without parameters beyond the
limiter but loses about one order at smooth extrema. The hybrid keeps the bound, the accuracy of JMP and, once the mesh
resolves a smooth extremum, its peak; this requires the sensor on R1 and the jump as target, since the Galerkin target
is unstable on $\tilde Q_1$. Under a wrong-sign reaction, outside the AFC theory, the hybrid does not blow up (it grows
slowly on the coarsest mesh) but is not bounded. Its cost depends on the setting: 37--65 times JMP with the limiter iterated to convergence in every
implicit time step (Test~D), 1.3--1.5 times inside the nonlinear iteration of the flow solver.

For the log-conformation stress, whose conformation tensor is positive definite by construction, bounds are a matter of
accuracy, and we keep component-wise JMP: it is accurate, linear for a fixed weight, cheap and frame invariant, whereas
every component-wise limiter depends on the frame. Where the stress equation loses coercivity on meshes that do not
resolve the region of strong production, JMP can have a growing mode; the remedy is mesh resolution, in line
with~\cite{Bur14}, not a larger weight or a smaller time step. Whether a time-step limit arises in the coupled
viscoelastic problem, with the velocity coupling and the relaxation term, is not decided by the scalar tests.  Where bounds are required, we recommend HYB-MCL + R1 +
sensor. Open are a tensor-consistent version of the hybrid, the cost of the limiter in implicit time stepping,
and the stall on $\tilde Q_1$ on general meshes.

\section*{Acknowledgments}
The author gratefully acknowledges the computing time provided on the Linux HPC cluster at TU Dortmund
University (LiDO3), which was partially funded in the course of the Large-Scale Equipment Initiative by the Deutsche
Forschungsgemeinschaft (DFG, German Research Foundation) as project 271512359.

\section*{Data availability statement}
The data that support the findings of this study and the scripts that produce the tables and figures are
available from the corresponding author upon reasonable request; the computations use the open-source \featflow~\cite{TB98}.

\section*{Conflict of interest statement}
The author declares no conflict of interest.

\section*{Use of generative AI statement}
The author used Claude Opus 5.5 (Anthropic), a generative AI tool, to implement the limiters, the shock-capturing term,
the hybrid scheme, the smoothness sensor and the reconstruction R1 in a scalar test code and in the \featflow flow
solver, to run and post-process the computations, to write the scripts for the tables and figures, to help analyze
and interpret the results, and to draft and edit the text. The author directed the work, checked all output and takes
full responsibility for the paper.

\appendix
\section{Per-level data of Tests A and B}\label{app:levels}
Tables~\ref{tab:appA3}--\ref{tab:appB6} list the values plotted in Figures~\ref{fig:convA} and \ref{fig:rangeB}.
\begin{table}[!htbp]\centering\small
\caption{{\bf Test A, $L^2$ errors, $\eps=10^{-3}$:} $\tilde Q_1$, $\gamma=10^{-2}$: $L^2$ error of the $L^2$ projection
$P_hu$ and of its R1 field (independent of $\eps$), and of $u_h$ and of the R1 field $u_h^{\mathrm{R1}}$ of every
scheme per level, the rate in parentheses; ``without CAAS'': the R1 field \eqref{eq:r1} before the mass
correction \eqref{eq:caas}. The sensor on R1 with $\theta_0=0.05$. $^\dagger$: 5000 iterations
reached.}\label{tab:appA3}
\begin{tabular}{lcccccc}
\toprule
level & 1 & 2 & 3 & 4 & 5 & 6\\
\midrule
$\|u-P_hu\|$ & $2.1{\cdot}10^{-2}$ & $5.5{\cdot}10^{-3}$ & $1.3{\cdot}10^{-3}$ & $3.1{\cdot}10^{-4}$ & $7.7{\cdot}10^{-5}$ & $1.9{\cdot}10^{-5}$\\
 &  & (2.0) & (2.1) & (2.1) & (2.0) & (2.0)\\[1pt]
$\|u-(P_hu)^{\mathrm{R1}}\|$ & $8.5{\cdot}10^{-2}$ & $5.3{\cdot}10^{-2}$ & $1.6{\cdot}10^{-2}$ & $4.3{\cdot}10^{-3}$ & $1.1{\cdot}10^{-3}$ & $2.8{\cdot}10^{-4}$\\
 &  & (0.7) & (1.7) & (1.9) & (2.0) & (2.0)\\[1pt]
\quad\quad without CAAS & $1.0{\cdot}10^{-1}$ & $5.5{\cdot}10^{-2}$ & $1.6{\cdot}10^{-2}$ & $4.3{\cdot}10^{-3}$ & $1.1{\cdot}10^{-3}$ & $2.8{\cdot}10^{-4}$\\
 &  & (0.9) & (1.8) & (1.9) & (2.0) & (2.0)\\[1pt]
\midrule
\multicolumn{7}{l}{GAL}\\
\quad$u_h$ & $8.2{\cdot}10^{-2}$ & $7.8{\cdot}10^{-2}$ & $2.6{\cdot}10^{-3}$ & $5.2{\cdot}10^{-4}$ & $9.9{\cdot}10^{-5}$ & $2.3{\cdot}10^{-5}$\\
 &  & (0.1) & (4.9) & (2.3) & (2.4) & (2.1)\\[1pt]
\quad$u_h^{\mathrm{R1}}$ & $9.6{\cdot}10^{-2}$ & $7.5{\cdot}10^{-2}$ & $1.4{\cdot}10^{-2}$ & $3.9{\cdot}10^{-3}$ & $1.0{\cdot}10^{-3}$ & $2.7{\cdot}10^{-4}$\\
 &  & (0.4) & (2.4) & (1.9) & (1.9) & (2.0)\\[1pt]
\quad\quad without CAAS & $1.0{\cdot}10^{-1}$ & $6.4{\cdot}10^{-2}$ & $1.4{\cdot}10^{-2}$ & $3.9{\cdot}10^{-3}$ & $1.0{\cdot}10^{-3}$ & $2.6{\cdot}10^{-4}$\\
 &  & (0.7) & (2.2) & (1.9) & (1.9) & (2.0)\\[1pt]
\midrule
\multicolumn{7}{l}{JMP}\\
\quad$u_h$ & $3.6{\cdot}10^{-2}$ & $1.5{\cdot}10^{-2}$ & $3.6{\cdot}10^{-3}$ & $1.0{\cdot}10^{-3}$ & $2.5{\cdot}10^{-4}$ & $5.4{\cdot}10^{-5}$\\
 &  & (1.3) & (2.0) & (1.8) & (2.0) & (2.2)\\[1pt]
\quad$u_h^{\mathrm{R1}}$ & $8.4{\cdot}10^{-2}$ & $4.9{\cdot}10^{-2}$ & $1.4{\cdot}10^{-2}$ & $3.3{\cdot}10^{-3}$ & $8.0{\cdot}10^{-4}$ & $2.1{\cdot}10^{-4}$\\
 &  & (0.8) & (1.8) & (2.0) & (2.1) & (1.9)\\[1pt]
\quad\quad without CAAS & $9.6{\cdot}10^{-2}$ & $5.2{\cdot}10^{-2}$ & $1.4{\cdot}10^{-2}$ & $3.4{\cdot}10^{-3}$ & $8.1{\cdot}10^{-4}$ & $2.1{\cdot}10^{-4}$\\
 &  & (0.9) & (1.9) & (2.0) & (2.1) & (1.9)\\[1pt]
\midrule
\multicolumn{7}{l}{AFC-FCT + R1}\\
\quad$u_h$ & $3.0{\cdot}10^{-1}$ & $7.1{\cdot}10^{-2}$$^\dagger$ & $1.6{\cdot}10^{-2}$ & $9.7{\cdot}10^{-4}$ & $3.1{\cdot}10^{-4}$ & $1.5{\cdot}10^{-4}$\\
 &  & (2.1) & (2.1) & (4.1) & (1.6) & (1.1)\\[1pt]
\quad$u_h^{\mathrm{R1}}$ & $2.6{\cdot}10^{-1}$ & $7.1{\cdot}10^{-2}$ & $1.8{\cdot}10^{-2}$ & $4.0{\cdot}10^{-3}$ & $1.1{\cdot}10^{-3}$ & $2.8{\cdot}10^{-4}$\\
 &  & (1.9) & (2.0) & (2.2) & (1.9) & (1.9)\\[1pt]
\quad\quad without CAAS & $2.1{\cdot}10^{-1}$ & $7.5{\cdot}10^{-2}$ & $1.8{\cdot}10^{-2}$ & $4.0{\cdot}10^{-3}$ & $1.0{\cdot}10^{-3}$ & $2.8{\cdot}10^{-4}$\\
 &  & (1.5) & (2.1) & (2.2) & (1.9) & (1.9)\\[1pt]
\midrule
\multicolumn{7}{l}{AFC-MCL + R1}\\
\quad$u_h$ & $1.1{\cdot}10^{-1}$ & $2.5{\cdot}10^{-2}$ & $3.7{\cdot}10^{-3}$ & $8.7{\cdot}10^{-4}$ & $2.5{\cdot}10^{-4}$ & $9.2{\cdot}10^{-5}$\\
 &  & (2.1) & (2.8) & (2.1) & (1.8) & (1.5)\\[1pt]
\quad$u_h^{\mathrm{R1}}$ & $1.2{\cdot}10^{-1}$ & $5.9{\cdot}10^{-2}$ & $1.6{\cdot}10^{-2}$ & $3.9{\cdot}10^{-3}$ & $1.1{\cdot}10^{-3}$ & $2.7{\cdot}10^{-4}$\\
 &  & (1.0) & (1.9) & (2.0) & (1.9) & (2.0)\\[1pt]
\quad\quad without CAAS & $1.5{\cdot}10^{-1}$ & $6.0{\cdot}10^{-2}$ & $1.5{\cdot}10^{-2}$ & $3.9{\cdot}10^{-3}$ & $1.0{\cdot}10^{-3}$ & $2.7{\cdot}10^{-4}$\\
 &  & (1.3) & (2.0) & (2.0) & (1.9) & (1.9)\\[1pt]
\midrule
\multicolumn{7}{l}{HYB-FCT + R1 + sensor}\\
\quad$u_h$ & $1.1{\cdot}10^{-1}$ & $3.8{\cdot}10^{-2}$ & $5.0{\cdot}10^{-3}$ & $1.0{\cdot}10^{-3}$ & $2.5{\cdot}10^{-4}$ & $5.4{\cdot}10^{-5}$\\
 &  & (1.5) & (2.9) & (2.3) & (2.0) & (2.2)\\[1pt]
\quad$u_h^{\mathrm{R1}}$ & $1.4{\cdot}10^{-1}$ & $5.6{\cdot}10^{-2}$ & $1.4{\cdot}10^{-2}$ & $3.3{\cdot}10^{-3}$ & $8.0{\cdot}10^{-4}$ & $2.1{\cdot}10^{-4}$\\
 &  & (1.3) & (2.0) & (2.0) & (2.1) & (1.9)\\[1pt]
\quad\quad without CAAS & $1.7{\cdot}10^{-1}$ & $5.8{\cdot}10^{-2}$ & $1.4{\cdot}10^{-2}$ & $3.4{\cdot}10^{-3}$ & $8.1{\cdot}10^{-4}$ & $2.1{\cdot}10^{-4}$\\
 &  & (1.5) & (2.1) & (2.0) & (2.1) & (1.9)\\[1pt]
\midrule
\multicolumn{7}{l}{HYB-MCL + R1 + sensor}\\
\quad$u_h$ & $7.9{\cdot}10^{-2}$ & $1.9{\cdot}10^{-2}$ & $4.0{\cdot}10^{-3}$ & $1.0{\cdot}10^{-3}$ & $2.5{\cdot}10^{-4}$ & $5.4{\cdot}10^{-5}$\\
 &  & (2.0) & (2.3) & (2.0) & (2.0) & (2.2)\\[1pt]
\quad$u_h^{\mathrm{R1}}$ & $1.2{\cdot}10^{-1}$ & $5.4{\cdot}10^{-2}$ & $1.4{\cdot}10^{-2}$ & $3.3{\cdot}10^{-3}$ & $7.9{\cdot}10^{-4}$ & $2.1{\cdot}10^{-4}$\\
 &  & (1.2) & (2.0) & (2.1) & (2.1) & (1.9)\\[1pt]
\quad\quad without CAAS & $1.4{\cdot}10^{-1}$ & $5.5{\cdot}10^{-2}$ & $1.4{\cdot}10^{-2}$ & $3.3{\cdot}10^{-3}$ & $8.0{\cdot}10^{-4}$ & $2.1{\cdot}10^{-4}$\\
 &  & (1.4) & (2.0) & (2.1) & (2.1) & (1.9)\\[1pt]
\bottomrule
\end{tabular}

\end{table}
\begin{table}[!htbp]\centering\small
\caption{{\bf Test A, $L^2$ errors, $\eps=10^{-6}$:} as Table~\ref{tab:appA3}.}\label{tab:appA6}
\begin{tabular}{lcccccc}
\toprule
level & 1 & 2 & 3 & 4 & 5 & 6\\
\midrule
$\|u-P_hu\|$ & $2.1{\cdot}10^{-2}$ & $5.5{\cdot}10^{-3}$ & $1.3{\cdot}10^{-3}$ & $3.1{\cdot}10^{-4}$ & $7.7{\cdot}10^{-5}$ & $1.9{\cdot}10^{-5}$\\
 &  & (2.0) & (2.1) & (2.1) & (2.0) & (2.0)\\[1pt]
$\|u-(P_hu)^{\mathrm{R1}}\|$ & $8.5{\cdot}10^{-2}$ & $5.3{\cdot}10^{-2}$ & $1.6{\cdot}10^{-2}$ & $4.3{\cdot}10^{-3}$ & $1.1{\cdot}10^{-3}$ & $2.8{\cdot}10^{-4}$\\
 &  & (0.7) & (1.7) & (1.9) & (2.0) & (2.0)\\[1pt]
\quad\quad without CAAS & $1.0{\cdot}10^{-1}$ & $5.5{\cdot}10^{-2}$ & $1.6{\cdot}10^{-2}$ & $4.3{\cdot}10^{-3}$ & $1.1{\cdot}10^{-3}$ & $2.8{\cdot}10^{-4}$\\
 &  & (0.9) & (1.8) & (1.9) & (2.0) & (2.0)\\[1pt]
\midrule
\multicolumn{7}{l}{GAL}\\
\quad$u_h$ & $4.2{\cdot}10^{-1}$ & $1.0{\cdot}10^{-1}$ & $7.7{\cdot}10^{-2}$ & $6.1{\cdot}10^{-2}$ & $1.3{\cdot}10^{-1}$ & $3.0{\cdot}10^{-2}$\\
 &  & (2.0) & (0.5) & (0.3) & (-1.1) & (2.1)\\[1pt]
\quad$u_h^{\mathrm{R1}}$ & $3.9{\cdot}10^{-1}$ & $8.3{\cdot}10^{-2}$ & $5.5{\cdot}10^{-2}$ & $3.0{\cdot}10^{-2}$ & $7.4{\cdot}10^{-2}$ & $1.5{\cdot}10^{-2}$\\
 &  & (2.2) & (0.6) & (0.9) & (-1.3) & (2.3)\\[1pt]
\quad\quad without CAAS & $1.9{\cdot}10^{-1}$ & $7.2{\cdot}10^{-2}$ & $4.9{\cdot}10^{-2}$ & $2.8{\cdot}10^{-2}$ & $7.4{\cdot}10^{-2}$ & $1.5{\cdot}10^{-2}$\\
 &  & (1.4) & (0.6) & (0.8) & (-1.4) & (2.3)\\[1pt]
\midrule
\multicolumn{7}{l}{JMP}\\
\quad$u_h$ & $3.7{\cdot}10^{-2}$ & $1.5{\cdot}10^{-2}$ & $3.8{\cdot}10^{-3}$ & $1.2{\cdot}10^{-3}$ & $3.4{\cdot}10^{-4}$ & $9.3{\cdot}10^{-5}$\\
 &  & (1.3) & (2.0) & (1.7) & (1.8) & (1.9)\\[1pt]
\quad$u_h^{\mathrm{R1}}$ & $8.4{\cdot}10^{-2}$ & $4.9{\cdot}10^{-2}$ & $1.4{\cdot}10^{-2}$ & $3.3{\cdot}10^{-3}$ & $7.3{\cdot}10^{-4}$ & $1.6{\cdot}10^{-4}$\\
 &  & (0.8) & (1.9) & (2.0) & (2.2) & (2.2)\\[1pt]
\quad\quad without CAAS & $9.6{\cdot}10^{-2}$ & $5.1{\cdot}10^{-2}$ & $1.4{\cdot}10^{-2}$ & $3.4{\cdot}10^{-3}$ & $7.5{\cdot}10^{-4}$ & $1.6{\cdot}10^{-4}$\\
 &  & (0.9) & (1.9) & (2.0) & (2.2) & (2.2)\\[1pt]
\midrule
\multicolumn{7}{l}{AFC-FCT + R1}\\
\quad$u_h$ & $3.1{\cdot}10^{-1}$ & $9.8{\cdot}10^{-2}$ & $3.2{\cdot}10^{-2}$$^\dagger$ & $7.5{\cdot}10^{-3}$$^\dagger$ & $9.7{\cdot}10^{-4}$$^\dagger$ & $3.9{\cdot}10^{-4}$$^\dagger$\\
 &  & (1.7) & (1.6) & (2.1) & (3.0) & (1.3)\\[1pt]
\quad$u_h^{\mathrm{R1}}$ & $2.7{\cdot}10^{-1}$ & $7.2{\cdot}10^{-2}$ & $2.1{\cdot}10^{-2}$ & $4.6{\cdot}10^{-3}$ & $1.1{\cdot}10^{-3}$ & $3.6{\cdot}10^{-4}$\\
 &  & (1.9) & (1.8) & (2.2) & (2.1) & (1.6)\\[1pt]
\quad\quad without CAAS & $2.1{\cdot}10^{-1}$ & $7.8{\cdot}10^{-2}$ & $2.1{\cdot}10^{-2}$ & $4.5{\cdot}10^{-3}$ & $1.0{\cdot}10^{-3}$ & $3.1{\cdot}10^{-4}$\\
 &  & (1.4) & (1.9) & (2.2) & (2.1) & (1.7)\\[1pt]
\midrule
\multicolumn{7}{l}{AFC-MCL + R1}\\
\quad$u_h$ & $1.1{\cdot}10^{-1}$ & $3.2{\cdot}10^{-2}$ & $9.5{\cdot}10^{-3}$$^\dagger$ & $3.2{\cdot}10^{-3}$$^\dagger$ & $1.4{\cdot}10^{-3}$$^\dagger$ & $4.6{\cdot}10^{-4}$$^\dagger$\\
 &  & (1.8) & (1.7) & (1.6) & (1.2) & (1.6)\\[1pt]
\quad$u_h^{\mathrm{R1}}$ & $1.2{\cdot}10^{-1}$ & $6.0{\cdot}10^{-2}$ & $1.6{\cdot}10^{-2}$ & $4.1{\cdot}10^{-3}$ & $1.3{\cdot}10^{-3}$ & $4.0{\cdot}10^{-4}$\\
 &  & (1.1) & (1.9) & (2.0) & (1.7) & (1.7)\\[1pt]
\quad\quad without CAAS & $1.5{\cdot}10^{-1}$ & $6.0{\cdot}10^{-2}$ & $1.6{\cdot}10^{-2}$ & $4.0{\cdot}10^{-3}$ & $1.1{\cdot}10^{-3}$ & $3.3{\cdot}10^{-4}$\\
 &  & (1.3) & (1.9) & (2.0) & (1.8) & (1.8)\\[1pt]
\midrule
\multicolumn{7}{l}{HYB-FCT + R1 + sensor}\\
\quad$u_h$ & $1.1{\cdot}10^{-1}$ & $3.9{\cdot}10^{-2}$ & $5.2{\cdot}10^{-3}$ & $1.2{\cdot}10^{-3}$ & $3.4{\cdot}10^{-4}$ & $9.3{\cdot}10^{-5}$\\
 &  & (1.5) & (2.9) & (2.2) & (1.8) & (1.9)\\[1pt]
\quad$u_h^{\mathrm{R1}}$ & $1.4{\cdot}10^{-1}$ & $5.6{\cdot}10^{-2}$ & $1.4{\cdot}10^{-2}$ & $3.3{\cdot}10^{-3}$ & $7.3{\cdot}10^{-4}$ & $1.6{\cdot}10^{-4}$\\
 &  & (1.3) & (2.0) & (2.1) & (2.2) & (2.2)\\[1pt]
\quad\quad without CAAS & $1.7{\cdot}10^{-1}$ & $5.8{\cdot}10^{-2}$ & $1.4{\cdot}10^{-2}$ & $3.4{\cdot}10^{-3}$ & $7.5{\cdot}10^{-4}$ & $1.6{\cdot}10^{-4}$\\
 &  & (1.5) & (2.1) & (2.0) & (2.2) & (2.2)\\[1pt]
\midrule
\multicolumn{7}{l}{HYB-MCL + R1 + sensor}\\
\quad$u_h$ & $8.2{\cdot}10^{-2}$ & $2.0{\cdot}10^{-2}$ & $4.4{\cdot}10^{-3}$ & $1.1{\cdot}10^{-3}$ & $3.3{\cdot}10^{-4}$ & $9.2{\cdot}10^{-5}$\\
 &  & (2.0) & (2.2) & (1.9) & (1.8) & (1.8)\\[1pt]
\quad$u_h^{\mathrm{R1}}$ & $1.3{\cdot}10^{-1}$ & $5.4{\cdot}10^{-2}$ & $1.4{\cdot}10^{-2}$ & $3.3{\cdot}10^{-3}$ & $7.2{\cdot}10^{-4}$ & $1.6{\cdot}10^{-4}$\\
 &  & (1.2) & (2.0) & (2.1) & (2.2) & (2.2)\\[1pt]
\quad\quad without CAAS & $1.4{\cdot}10^{-1}$ & $5.5{\cdot}10^{-2}$ & $1.4{\cdot}10^{-2}$ & $3.3{\cdot}10^{-3}$ & $7.3{\cdot}10^{-4}$ & $1.6{\cdot}10^{-4}$\\
 &  & (1.4) & (2.0) & (2.1) & (2.2) & (2.2)\\[1pt]
\bottomrule
\end{tabular}

\end{table}
\begin{table}[!htbp]\centering\small
\caption{{\bf Test B, ranges and layer width, $\eps=10^{-3}$:} $\tilde Q_1$, $\gamma=10^{-2}$: range of the degrees of
freedom (edge means), of $u_h$ and of the R1 field $u_h^{\mathrm{R1}}$ (both at the Gauss points), and the layer
width $W$ of $u_h$ of every scheme per level. The sensor on R1 with $\theta_0=0.05$. $^\dagger$: 5000
iterations reached.}\label{tab:appB3}
\begin{tabular}{rlllc}
\toprule
level & dofs & $u_h$ & $u_h^{\mathrm{R1}}$ & $W$\\
\midrule
\multicolumn{5}{l}{GAL}\\
1 & $[-0.485,1.502]$ & $[-0.383,1.396]$ & $[-0.386,1.396]$ & 0.374\\
2 & $[-4.992,8.019]$ & $[-5.739,7.665]$ & $[-2.394,5.088]$ & 0.410\\
3 & $[-0.168,1.260]$ & $[-0.186,1.257]$ & $[-0.043,1.094]$ & 0.280\\
4 & $[-0.142,1.145]$ & $[-0.185,1.190]$ & $[-0.024,1.025]$ & 0.269\\
5 & $[-0.093,1.092]$ & $[-0.161,1.163]$ & $[-0.018,1.018]$ & 0.266\\
6 & $[-0.037,1.037]$ & $[-0.131,1.131]$ & $[-0.012,1.012]$ & 0.266\\
\midrule
\multicolumn{5}{l}{LOW}\\
1 & $[0.000,1.000]$ & $[-0.097,1.095]$ & $[0.016,0.927]$ & 0.947\\
2 & $[0.000,1.000]$ & $[-0.100,1.102]$ & $[0.000,0.987]$ & 0.685\\
3 & $[0.000,1.000]$ & $[-0.100,1.101]$ & $[0.000,0.999]$ & 0.613\\
4 & $[0.000,1.000]$ & $[-0.100,1.101]$ & $[0.000,1.000]$ & 0.516\\
5 & $[0.000,1.000]$ & $[-0.100,1.101]$ & $[0.000,1.000]$ & 0.415\\
6 & $[0.000,1.000]$ & $[-0.100,1.101]$ & $[0.000,1.000]$ & 0.337\\
\midrule
\multicolumn{5}{l}{JMP}\\
1 & $[-0.442,1.461]$ & $[-0.354,1.369]$ & $[-0.359,1.385]$ & 0.405\\
2 & $[-0.229,1.528]$ & $[-0.205,1.422]$ & $[-0.190,1.349]$ & 0.411\\
3 & $[-0.094,1.123]$ & $[-0.141,1.147]$ & $[-0.045,1.101]$ & 0.340\\
4 & $[-0.081,1.082]$ & $[-0.136,1.137]$ & $[-0.028,1.029]$ & 0.281\\
5 & $[-0.058,1.058]$ & $[-0.126,1.127]$ & $[-0.021,1.021]$ & 0.268\\
6 & $[-0.019,1.018]$ & $[-0.111,1.112]$ & $[-0.009,1.009]$ & 0.267\\
\midrule
\multicolumn{5}{l}{AFC-FCT + R1}\\
1 & $[0.000,1.000]$ & $[-0.081,1.081]$ & $[0.009,0.928]$ & 0.870\\
2 & $[0.000,1.000]$ & $[-0.075,1.084]$ & $[0.000,0.992]$ & 0.513\\
3 & $[0.000,1.000]$ & $[-0.079,1.082]$ & $[0.000,1.000]$ & 0.346\\
4 & $[0.000,1.000]$ & $[-0.081,1.083]$ & $[0.000,1.000]$ & 0.285\\
5 & $[0.000,1.000]$ & $[-0.092,1.094]$ & $[0.000,1.000]$ & 0.270\\
6 & $[0.000,1.000]$ & $[-0.103,1.105]$ & $[0.000,1.000]$ & 0.267\\
\midrule
\multicolumn{5}{l}{AFC-MCL + R1}\\
1 & $[0.000,1.000]$ & $[-0.083,1.084]$ & $[0.009,0.929]$ & 0.869\\
2 & $[0.000,1.000]$ & $[-0.075,1.085]$ & $[0.000,0.992]$ & 0.504\\
3 & $[0.000,1.000]$ & $[-0.079,1.083]$ & $[0.000,1.000]$ & 0.343\\
4 & $[0.000,1.000]$ & $[-0.085,1.087]$ & $[0.000,1.000]$ & 0.284\\
5 & $[0.000,1.000]$ & $[-0.095,1.097]$ & $[0.000,1.000]$ & 0.269\\
6 & $[0.000,1.000]$ & $[-0.104,1.105]$ & $[0.000,1.000]$ & 0.267\\
\midrule
\multicolumn{5}{l}{HYB-FCT + R1 + sensor}\\
1 & $[0.000,1.000]$ & $[-0.089,1.088]$ & $[0.012,0.927]$ & 0.852\\
2 & $[0.000,1.000]$ & $[-0.093,1.089]$ & $[0.000,0.992]$ & 0.546\\
3 & $[0.000,1.000]$ & $[-0.096,1.098]$ & $[0.000,0.999]$ & 0.404\\
4 & $[0.000,1.000]$ & $[-0.098,1.099]$ & $[0.000,1.000]$ & 0.304\\
5 & $[0.000,1.000]$ & $[-0.101,1.102]$ & $[0.000,1.000]$ & 0.274\\
6 & $[0.000,1.000]$ & $[-0.097,1.098]$ & $[0.000,1.000]$ & 0.268\\
\midrule
\multicolumn{5}{l}{HYB-MCL + R1 + sensor}\\
1 & $[0.000,1.000]$ & $[-0.095,1.095]$ & $[0.012,0.927]$ & 0.866\\
2 & $[0.000,1.000]$ & $[-0.093,1.099]$ & $[0.000,0.992]$ & 0.613\\
3 & $[0.000,1.000]$ & $[-0.097,1.101]$ & $[0.000,0.998]$ & 0.492\\
4 & $[0.000,1.000]$ & $[-0.100,1.102]$ & $[0.000,1.000]$ & 0.342\\
5 & $[0.000,1.000]$ & $[-0.103,1.106]$ & $[0.000,1.000]$ & 0.285\\
6 & $[0.000,1.000]$ & $[-0.093,1.095]$ & $[0.000,1.000]$ & 0.270\\
\bottomrule
\end{tabular}

\end{table}
\begin{table}[!htbp]\centering\small
\caption{{\bf Test B, ranges and layer width, $\eps=10^{-6}$:} as Table~\ref{tab:appB3}.}\label{tab:appB6}
\begin{tabular}{rlllc}
\toprule
level & dofs & $u_h$ & $u_h^{\mathrm{R1}}$ & $W$\\
\midrule
\multicolumn{5}{l}{GAL}\\
1 & $[-0.561,1.523]$ & $[-0.486,1.450]$ & $[-0.480,1.454]$ & 0.279\\
2 & $[-1.143,2.611]$ & $[-1.109,2.367]$ & $[-0.879,2.043]$ & 0.192\\
3 & $[-1.360,2.412]$ & $[-1.122,2.192]$ & $[-0.429,1.571]$ & 0.204\\
4 & $[-1.175,2.260]$ & $[-0.977,2.009]$ & $[-0.613,2.047]$ & 0.185\\
5 & $[-0.384,1.621]$ & $[-0.334,1.489]$ & $[-0.145,1.319]$ & 0.124\\
6 & $[-0.410,1.513]$ & $[-0.329,1.439]$ & $[-0.145,1.349]$ & 0.043\\
\midrule
\multicolumn{5}{l}{LOW}\\
1 & $[0.000,1.000]$ & $[-0.097,1.095]$ & $[0.016,0.927]$ & 0.947\\
2 & $[0.000,1.000]$ & $[-0.100,1.102]$ & $[0.000,0.987]$ & 0.685\\
3 & $[0.000,1.000]$ & $[-0.100,1.101]$ & $[0.000,0.999]$ & 0.611\\
4 & $[0.000,1.000]$ & $[-0.100,1.101]$ & $[0.000,1.000]$ & 0.511\\
5 & $[0.000,1.000]$ & $[-0.100,1.101]$ & $[0.000,1.000]$ & 0.401\\
6 & $[0.000,1.000]$ & $[-0.100,1.101]$ & $[0.000,1.000]$ & 0.296\\
\midrule
\multicolumn{5}{l}{JMP}\\
1 & $[-0.473,1.492]$ & $[-0.407,1.422]$ & $[-0.413,1.434]$ & 0.315\\
2 & $[-0.321,1.648]$ & $[-0.295,1.515]$ & $[-0.249,1.476]$ & 0.334\\
3 & $[-0.109,1.324]$ & $[-0.144,1.284]$ & $[-0.090,1.286]$ & 0.254\\
4 & $[-0.114,1.270]$ & $[-0.146,1.249]$ & $[-0.090,1.253]$ & 0.164\\
5 & $[-0.106,1.115]$ & $[-0.146,1.148]$ & $[-0.087,1.100]$ & 0.096\\
6 & $[-0.105,1.108]$ & $[-0.146,1.148]$ & $[-0.078,1.085]$ & 0.056\\
\midrule
\multicolumn{5}{l}{AFC-FCT + R1}\\
1 & $[0.000,1.000]$ & $[-0.080,1.080]$ & $[0.009,0.929]$ & 0.861\\
2 & $[0.000,1.000]$ & $[-0.075,1.083]$ & $[0.000,0.992]$ & 0.500\\
3 & $[0.000,1.000]$ & $[-0.076,1.083]$ & $[0.000,1.000]$ & 0.275\\
4 & $[0.000,1.000]$$^\dagger$ & $[-0.077,1.082]$ & $[0.000,1.000]$ & 0.132\\
5 & $[0.000,1.000]$$^\dagger$ & $[-0.077,1.082]$ & $[0.000,1.000]$ & 0.072\\
6 & $[0.000,1.000]$$^\dagger$ & $[-0.078,1.082]$ & $[0.000,1.000]$ & 0.041\\
\midrule
\multicolumn{5}{l}{AFC-MCL + R1}\\
1 & $[0.000,1.000]$ & $[-0.082,1.083]$ & $[0.009,0.929]$ & 0.863\\
2 & $[0.000,1.000]$ & $[-0.072,1.087]$ & $[0.000,0.992]$ & 0.490\\
3 & $[0.000,1.000]$ & $[-0.078,1.084]$ & $[0.000,1.000]$ & 0.274\\
4 & $[0.000,1.000]$ & $[-0.078,1.084]$ & $[0.000,1.000]$ & 0.135\\
5 & $[0.000,1.000]$$^\dagger$ & $[-0.078,1.084]$ & $[0.000,1.000]$ & 0.075\\
6 & $[0.000,1.000]$$^\dagger$ & $[-0.078,1.084]$ & $[0.000,1.000]$ & 0.043\\
\midrule
\multicolumn{5}{l}{HYB-FCT + R1 + sensor}\\
1 & $[0.000,1.000]$ & $[-0.089,1.089]$ & $[0.008,0.929]$ & 0.840\\
2 & $[0.000,1.000]$ & $[-0.091,1.088]$ & $[0.000,0.992]$ & 0.572\\
3 & $[0.000,1.000]$ & $[-0.093,1.095]$ & $[0.000,0.999]$ & 0.348\\
4 & $[-0.004,1.002]$$^\dagger$ & $[-0.094,1.095]$ & $[-0.003,1.002]$ & 0.192\\
5 & $[-0.003,1.003]$$^\dagger$ & $[-0.094,1.095]$ & $[-0.003,1.003]$ & 0.107\\
6 & $[-0.002,1.002]$$^\dagger$ & $[-0.094,1.095]$ & $[-0.002,1.002]$ & 0.062\\
\midrule
\multicolumn{5}{l}{HYB-MCL + R1 + sensor}\\
1 & $[0.000,1.000]$ & $[-0.096,1.096]$ & $[0.008,0.929]$ & 0.852\\
2 & $[0.000,1.000]$ & $[-0.091,1.098]$ & $[0.000,0.992]$ & 0.633\\
3 & $[0.000,1.000]$ & $[-0.095,1.099]$ & $[0.000,0.998]$ & 0.465\\
4 & $[0.000,1.000]$ & $[-0.095,1.098]$ & $[0.000,1.000]$ & 0.296\\
5 & $[0.000,1.000]$ & $[-0.095,1.098]$ & $[0.000,1.000]$ & 0.166\\
6 & $[0.000,1.000]$ & $[-0.095,1.098]$ & $[0.000,1.000]$ & 0.090\\
\bottomrule
\end{tabular}

\end{table}


\begin{thebibliography}{99}
\bibitem{ABP26} A.~Amiri, G.\,R.~Barrenechea, T.~Pryer, A finite element method preserving the eigenvalue range
  of symmetric tensor fields, arXiv:2601.04839 (2026).
\bibitem{ACFFJLU11} M.~Augustin, A.~Caiazzo, A.~Fiebach, J.~Fuhrmann, V.~John, A.~Linke, R.~Umla, An assessment
  of discretizations for convection-dominated convection-diffusion equations, Comput.\ Methods Appl.\ Mech.\
  Engrg.\ 200 (2011) 3395--3409, doi:10.1016/j.cma.2011.08.012.
\bibitem{BB17} S.~Badia, J.~Bonilla, Monotonicity-preserving finite element schemes based on differentiable
  nonlinear stabilization, Comput.\ Methods Appl.\ Mech.\ Engrg.\ 313 (2017) 133--158, doi:10.1016/j.cma.2016.09.035.
\bibitem{BBK17b} G.\,R.~Barrenechea, E.~Burman, F.~Karakatsani, Blending low-order stabilised finite element
  methods: a positivity-preserving local projection method for the convection-diffusion equation, Comput.\
  Methods Appl.\ Mech.\ Engrg.\ 317 (2017) 1169--1193, doi:10.1016/j.cma.2017.01.016.
\bibitem{BBK17} G.\,R.~Barrenechea, E.~Burman, F.~Karakatsani, Edge-based nonlinear diffusion for finite
  element approximations of convection--diffusion equations and its relation to algebraic
  flux-correction schemes, Numer.\ Math.\ 135 (2017) 521--545, doi:10.1007/s00211-016-0808-z.
\bibitem{BJK16} G.\,R.~Barrenechea, V.~John, P.~Knobloch, Analysis of algebraic flux correction schemes,
  SIAM J.\ Numer.\ Anal.\ 54 (2016) 2427--2451, doi:10.1137/15M1018216.
\bibitem{BJK17} G.\,R.~Barrenechea, V.~John, P.~Knobloch, An algebraic flux correction scheme satisfying the
  discrete maximum principle and linearity preservation on general meshes, Math.\ Models Methods Appl.\ Sci.\
  27 (2017) 525--548, doi:10.1142/s0218202517500087.
\bibitem{BJK24} G.\,R.~Barrenechea, V.~John, P.~Knobloch, Finite element methods respecting the discrete
  maximum principle for convection-diffusion equations, SIAM Rev.\ 66 (2024) 3--88, doi:10.1137/22M1488934.
\bibitem{BB08} A.~Bonito, E.~Burman, A continuous interior penalty method for viscoelastic flows, SIAM J.\ Sci.\
  Comput.\ 30 (2008) 1156--1177, doi:10.1137/060677033.
\bibitem{BBGTB19} A.~M.~Bradley, P.~A.~Bosler, O.~Guba, M.~A.~Taylor, G.~A.~Barnett, Communication-efficient property
  preservation in tracer transport, SIAM J.\ Sci.\ Comput.\ 41 (2019) C161--C193, doi:10.1137/18M1165414.
\bibitem{Bur07} E.~Burman, On nonlinear artificial viscosity, discrete maximum principle and hyperbolic
  conservation laws, BIT 47 (2007) 715--733, doi:10.1007/s10543-007-0147-7.
\bibitem{Bur14} E.~Burman, Stabilized finite element methods for nonsymmetric, noncoercive, and ill-posed
  problems. Part~II: Hyperbolic equations, SIAM J.\ Sci.\ Comput.\ 36 (2014) A1911--A1936,
  doi:10.1137/130931667.
\bibitem{Bur23} E.~Burman, Some observations on the interaction between linear and nonlinear stabilization for
  continuous finite element methods applied to hyperbolic conservation laws, SIAM J.\ Sci.\ Comput.\ 45 (2023)
  A96--A122, doi:10.1137/21M1464154.
\bibitem{BE05} E.~Burman, A.~Ern, Stabilized Galerkin approximation of convection-diffusion-reaction equations:
  discrete maximum principle and convergence, Math.\ Comp.\ 74 (2005) 1637--1652, doi:10.1090/S0025-5718-05-01761-8.
\bibitem{BH04} E.~Burman, P.~Hansbo, Edge stabilization for Galerkin approximations of
  convection--diffusion--reaction problems, Comput.\ Methods Appl.\ Mech.\ Engrg.\ 193 (2004) 1437--1453, doi:10.1016/j.cma.2003.12.032.
\bibitem{BH06} E.~Burman, P.~Hansbo, A stabilized non-conforming finite element method for incompressible
  flow, Comput.\ Methods Appl.\ Mech.\ Engrg.\ 195 (2006) 2881--2899, doi:10.1016/j.cma.2004.11.033.
\bibitem{CBJ02} C.~Carstensen, S.~Bartels, S.~Jansche, A posteriori error estimates for nonconforming finite
  element methods, Numer.\ Math.\ 92 (2002) 233--256, doi:10.1007/s002110100378.
\bibitem{DHOT10} H.~Damanik, J.~Hron, A.~Ouazzi, S.~Turek, A monolithic FEM approach for the
  log-conformation reformulation (LCR) of viscoelastic flow problems, J.\ Non-Newtonian Fluid Mech.\ 165
  (2010) 1105--1113, doi:10.1016/j.jnnfm.2010.05.008.
\bibitem{EG13} A.~Ern, J.-L.~Guermond, Weighting the edge stabilization, SIAM J.\ Numer.\ Anal.\ 51 (2013)
  1655--1677, doi:10.1137/120867482.
\bibitem{FK04} R.~Fattal, R.~Kupferman, Constitutive laws for the matrix-logarithm of the conformation tensor,
  J.\ Non-Newtonian Fluid Mech.\ 123 (2004) 281--285, doi:10.1016/j.jnnfm.2004.08.008.
\bibitem{Flo03} M.~S.~Floater, Mean value coordinates, Comput.\ Aided Geom.\ Design 20 (2003) 19--27,
  doi:10.1016/S0167-8396(03)00002-5.
\bibitem{GP17} J.-L.~Guermond, B.~Popov, Invariant domains and second-order continuous finite element
  approximation for scalar conservation equations, SIAM J.\ Numer.\ Anal.\ 55 (2017) 3120--3146,
  doi:10.1137/16M1106560.
\bibitem{GPT19} J.-L.~Guermond, B.~Popov, I.~Tomas, Invariant domain preserving discretization-independent
  schemes and convex limiting for hyperbolic systems, Comput.\ Methods Appl.\ Mech.\ Engrg.\ 347 (2019)
  143--175, doi:10.1016/j.cma.2018.11.036.
\bibitem{HKKTTS20} H.~Hajduk, D.~Kuzmin, T.~Kolev, V.~Tomov, I.~Tomas, J.\,N.~Shadid, Matrix-free subcell
  residual distribution for Bernstein finite elements: monolithic limiting, Comput.\ \& Fluids 200 (2020)
  104451, doi:10.1016/j.compfluid.2020.104451.
\bibitem{HM81} W.~H\"ohn, H.-D.~Mittelmann, Some remarks on the discrete maximum-principle for finite elements
  of higher order, Computing 27 (1981) 145--154, doi:10.1007/BF02243548.
\bibitem{JJ19} A.~Jha, V.~John, A study of solvers for nonlinear AFC discretizations of convection-diffusion
  equations, Comput.\ Math.\ Appl.\ 78 (2019) 3117--3138, doi:10.1016/j.camwa.2019.04.020.
\bibitem{JPAK22} A.~Jha, O.~P\'artl, N.~Ahmed, D.~Kuzmin, An assessment of solvers for algebraically
  stabilized discretizations of convection-diffusion-reaction equations, J.\ Numer.\ Math.\ 31 (2023)
  79--103, doi:10.1515/jnma-2021-0123.
\bibitem{JN12} V.~John, J.~Novo, On (essentially) non-oscillatory discretizations of evolutionary
  convection-diffusion equations, J.\ Comput.\ Phys.\ 231 (2012) 1570--1586, doi:10.1016/j.jcp.2011.10.025.
\bibitem{JS08} V.~John, E.~Schmeyer, Finite element methods for time-dependent convection-diffusion-reaction
  equations with small diffusion, Comput.\ Methods Appl.\ Mech.\ Engrg.\ 198 (2008) 475--494, doi:10.1016/j.cma.2008.08.016.
\bibitem{KKJ24} P.~Knobloch, D.~Kuzmin, A.~Jha, Well-balanced convex limiting for finite element
  discretizations of steady convection-diffusion-reaction equations, J.\ Comput.\ Phys.\ 518 (2024) 113305,
  doi:10.1016/j.jcp.2024.113305.
\bibitem{K20} D.~Kuzmin, Monolithic convex limiting for continuous finite element discretizations of
  hyperbolic conservation laws, Comput.\ Methods Appl.\ Mech.\ Engrg.\ 361 (2020) 112804, doi:10.1016/j.cma.2019.112804.
\bibitem{KHV26} D.~Kuzmin, H.~Hajduk, J.~Vedral, An element-based convex limiting framework for continuous
  Galerkin methods with nonlinear stabilization, J.\ Comput.\ Phys.\ 560 (2026) 114952,
  doi:10.1016/j.jcp.2026.114952.
\bibitem{KQ20} D.~Kuzmin, M.~Quezada de Luna, Subcell flux limiting for high-order Bernstein finite element
  discretizations of scalar hyperbolic conservation laws, J.\ Comput.\ Phys.\ 411 (2020) 109411,
  doi:10.1016/j.jcp.2020.109411.
\bibitem{KS13} D.~Kuzmin, F.~Schieweck, A parameter-free smoothness indicator for high-resolution finite
  element schemes, Cent.\ Eur.\ J.\ Math.\ 11 (2013) 1478--1488, doi:10.2478/s11533-013-0254-4.
\bibitem{KV22} D.~Kuzmin, J.~Vedral, Dissipation-based WENO stabilization of high-order finite element methods for
  scalar conservation laws, J.\ Comput.\ Phys.\ 487 (2023) 112153, doi:10.1016/j.jcp.2023.112153.
\bibitem{LeV96} R.\,J.~LeVeque, High-resolution conservative algorithms for advection in incompressible flow,
  SIAM J.\ Numer.\ Anal.\ 33 (1996) 627--665, doi:10.1137/0733033.
\bibitem{Loh17} C.~Lohmann, Flux-corrected transport algorithms preserving the eigenvalue range of symmetric
  tensor quantities, J.\ Comput.\ Phys.\ 350 (2017) 907--926, doi:10.1016/j.jcp.2017.09.009.
\bibitem{Loh19} C.~Lohmann, Algebraic flux correction schemes preserving the eigenvalue range of symmetric
  tensor fields, ESAIM: M2AN 53 (2019) 833--867, doi:10.1051/m2an/2019006.
\bibitem{LKSM17} C.~Lohmann, D.~Kuzmin, J.\,N.~Shadid, S.~Mabuza, Flux-corrected transport algorithms for
  continuous Galerkin methods based on high order Bernstein finite elements, J.\ Comput.\ Phys.\ 344
  (2017) 151--186, doi:10.1016/j.jcp.2017.04.059.
\bibitem{MZ26} S.~Mao, M.~Zhang, A second-order maximum-principle-preserving Crouzeix--Raviart finite element
  method for time-dependent transport equation, arXiv:2604.26336 (2026).
\bibitem{Moe13} M.~M\"oller, Algebraic flux correction for nonconforming finite element discretizations of
  scalar transport problems, Computing 95 (2013) 425--448, doi:10.1007/s00607-012-0276-y.
\bibitem{Naz26} M.~Nazarov, High-order invariant-domain preserving continuous finite elements via
  graph-Poisson convex limiting, arXiv:2606.23397 (2026).
\bibitem{Osw93} P.~Oswald, On a BPX-preconditioner for P1 elements, Computing 51 (1993) 125--133,
  doi:10.1007/BF02243847.
\bibitem{OT06} A.~Ouazzi, S.~Turek, Efficient multigrid and data structures for edge-oriented FEM
  stabilization, in: Numerical Mathematics and Advanced Applications (ENUMATH 2005), Springer, 2006, 520--527, doi:10.1007/978-3-540-34288-5\_48.
\bibitem{RT92} R.~Rannacher, S.~Turek, Simple nonconforming quadrilateral Stokes element, Numer.\ Methods Partial
  Differential Equations 8 (1992) 97--111, doi:10.1002/num.1690080202.
\bibitem{ST96} M.~Sch\"afer, S.~Turek, F.~Durst, E.~Krause, R.~Rannacher, Benchmark computations of laminar flow around a cylinder,
  in: E.\,H.~Hirschel (Ed.), Flow Simulation with High-Performance Computers II, Notes Numer.\ Fluid Mech.\ 48, Vieweg, 1996, 547--566, doi:10.1007/978-3-322-89849-4\_39.
\bibitem{She68} D.~Shepard, A two-dimensional interpolation function for irregularly-spaced data, in: Proc.\ 23rd
  ACM National Conference, 1968, 517--524, doi:10.1145/800186.810616.
\bibitem{Tur99} S.~Turek, Efficient Solvers for Incompressible Flow Problems: An Algorithmic and Computational
  Approach, Lecture Notes in Computational Science and Engineering 6, Springer, Berlin, 1999, doi:10.1007/978-3-642-58393-3.
\bibitem{TB98} S.~Turek, Chr.~Becker, \featflow: Finite element software for the incompressible Navier--Stokes
  equations, User manual, Release 1.1, Heidelberg, 1998,
  \url{https://www.mathematik.tu-dortmund.de/~featflow}.
\bibitem{TO07} S.~Turek, A.~Ouazzi, Unified edge-oriented stabilization of nonconforming FEM for
  incompressible flow problems: numerical investigations, J.\ Numer.\ Math.\ 15 (2007) 299--322, doi:10.1515/jnum.2007.014.
\bibitem{VRK24} J.~Vedral, A.~Rupp, D.~Kuzmin, Strongly consistent low-dissipation WENO schemes for finite elements,   Appl.\ Numer.\ Math.\ 210 (2025) 64--81, doi:10.1016/j.apnum.2024.12.008.
\end{thebibliography}
\end{document}